\documentclass[11pt]{amsart}
\usepackage[T1]{fontenc}
\usepackage{lmodern}
\usepackage{amsmath,amssymb,amsthm,mathtools}
\usepackage[margin=1in]{geometry}
\usepackage[expansion=false]{microtype}
\usepackage{booktabs,array,enumitem,needspace}
\usepackage{xcolor}
\definecolor{paperlink}{RGB}{0,0,114}
\usepackage{hyperref}
\hypersetup{colorlinks=true,linkcolor=paperlink,citecolor=paperlink,urlcolor=paperlink,pdfstartview=Fit,pdftitle={The Nahm transform for charge-two periodic monopoles and ALG* gravitational instantons},pdfauthor={Shiyu Cao}}
\setlist{itemsep=.2em,topsep=.35em}
\numberwithin{equation}{section}
\newtheorem{maintheorem}{Theorem}

\newtheorem{theorem}{Theorem}[section]
\newtheorem{proposition}[theorem]{Proposition}
\newtheorem{lemma}[theorem]{Lemma}
\newtheorem{corollary}[theorem]{Corollary}
\theoremstyle{definition}
\newtheorem{definition}[theorem]{Definition}
\theoremstyle{remark}
\newtheorem{remark}[theorem]{Remark}
\newtheorem*{comparison}{Remark}
\DeclareMathOperator{\tr}{tr}
\DeclareMathOperator{\diag}{diag}
\DeclareMathOperator{\Id}{Id}
\DeclareMathOperator{\Rea}{Re}
\DeclareMathOperator{\Ima}{Im}
\DeclareMathOperator{\End}{End}
\DeclareMathOperator{\Pic}{Pic}
\DeclareMathOperator{\coker}{coker}
\DeclareMathOperator{\SU}{SU}
\DeclareMathOperator{\PU}{PU}
\newcommand{\C}{\mathbb C}
\newcommand{\R}{\mathbb R}
\newcommand{\Z}{\mathbb Z}
\newcommand{\PP}{\mathbb P}
\newcommand{\cO}{\mathcal O}
\newcommand{\cM}{\mathcal M}
\newcommand{\cH}{\mathcal H}
\newcommand{\cN}{\mathcal N}
\newcommand{\cV}{\mathcal V}
\newcommand{\dd}{\mathrm d}
\newcommand{\dbar}{\bar\partial}
\newcommand{\wh}{\widehat}
\newcommand{\spH}{\Phi_{\mathrm{sp}}}
\newcommand{\cpic}{\overline{\Pic}}
\newcommand{\arX}[1]{\href{https://arxiv.org/abs/#1}{\texttt{arXiv:#1}}}
\title[The Nahm transform for charge-two periodic monopoles]{The Nahm transform for charge-two periodic monopoles and ALG$^*$ gravitational instantons}
\author{Shiyu Cao}
\address{Chern Institute of Mathematics and LPMC, Nankai University, Tianjin 300071, China}
\email{shiyucao@126.com}
\date{20 December 2026}

\begin{document}
\raggedbottom

\begin{abstract}
We prove that the normalized forward Nahm transform for centered charge-two periodic monopoles of types $D_0,\ldots,D_3$ with admissible boundary data is a global hyperk\"ahler isometry onto the corresponding rank-two wild Hitchin moduli space on $\PP^1$ when the monopole $L^2$ metric is divided by $2\pi$. Transport along two arcs of each circle recovers the holomorphic bundle of adjoint Dirac kernels even when several Dirac singularities have the same planar projection. Estimates for the mixed curvature determine the horizontal differential, and a symplectic pairing on a smooth fiber fixes the metric factor. We compute the periods, construct a right inverse to the marked period map and deduce from the realization theorem for wild Hitchin moduli spaces that every smooth $\operatorname{ALG}^*$ gravitational instanton of index $1\le\nu\le4$ arises, up to homothety and hyperk\"ahler rotation, as a moduli space of periodic monopoles.
\end{abstract}
\maketitle
\tableofcontents

\section{Introduction}

Cherkis and Kapustin constructed the Nahm transform for periodic monopoles on~$\C\times S^1$~\cite{CK,CKsing}. They expected it to induce an isometry with a moduli space of solutions of Hitchin's equations on a cylinder~\cite[Section~4]{CKmetric}. For charge two they predicted completeness and computed large-separation asymptotics consistent with quadratic volume growth~\cite[Sections~1--3]{CKmetric}.

We prove the Cherkis--Kapustin isometry conjecture for admissible centered data in all four unbalanced charge-two families~$D_0,\ldots,D_3$. The normalized forward transform is a global hyperk\"ahler isometry when the monopole~$L^2$ metric is divided by~$2\pi$ (Theorem~\ref{thm:global}). In type~$D_n$ this metric is complete with an~$\operatorname{ALG}^*$ end of index~$\nu=4-n$ (Theorem~\ref{thm:periods}).

Theorem~\ref{thm:periods} also gives a converse. Using the realization theorem for wild Hitchin moduli spaces in~\cite{Cao}, we obtain every smooth~$\operatorname{ALG}^*$ gravitational instanton of index~$1\le\nu\le4$ as a periodic monopole moduli space, up to homothety and hyperk\"ahler rotation.

For two smooth periodic monopoles, Harland and Ward used the expected isometry in their study of monopole dynamics~\cite[after (14)]{HW}, and Maldonado and Ward compared the two metrics to leading order at large separation~\cite[Section~3]{MW}. The main analytic difficulty in differentiating the transform is already present without singularities, where the monopole Higgs field grows logarithmically and the norm of the Dirac Green operator on $L^2$ grows exponentially along the dual cylinder. In the presence of Dirac singularities, the factors contributed by opposite modifications at a common planar projection cancel in the scattering determinant, and the characteristic polynomial alone need not determine a parabolic flag. In type $D_3$ the summand of zero magnetic charge also produces a puncture in the interior of the cylinder.

The metric comparison for instantons on a flat four-torus goes back to Braam and van Baal~\cite[Theorem~3.4]{BvB}. Nakajima determined the metric up to scale for framed $\SU(2)$ monopoles on $\R^3$~\cite[Theorem~6.5]{Nakajima}. Biquard and Jardim proved an isometry theorem for doubly periodic instantons~\cite[Theorem~0.4 and Section~8]{BJ}. For doubly periodic instantons with square-integrable curvature, Mochizuki proved that the Nahm transforms to and from wild harmonic bundles on the dual torus are mutually inverse~\cite[Corollary~7.14]{MochDoubly}. Other metric comparisons include Szab\'o's Plancherel theorem for the Fourier--Laplace--Nahm transform of meromorphic connections on $\PP^1$~\cite[Theorem~1]{Szabo} and the work of Cherkis, Larra\'in-Hubach and Stern on multi-Taub--NUT instantons and bow representations~\cite[Theorem~36 and (194)--(195)]{CLS}.

For instantons on $\R\times T^3$, Charbonneau and Hurtubise related the Dirac construction to a holomorphic transform~\cite{CH}. For periodic monopoles, the circular order of the modifications is part of the holomorphic data. It is recorded by the parabolic $0$-difference module in Mochizuki's Kobayashi--Hitchin correspondence~\cite{Mochizuki}. We use this description together with Foscolo's weighted deformation theory~\cite{Foscolo}, developed in connection with his gluing construction~\cite{Gluing}. For monopole chains, Harland described the parabolic spectral data and discussed compatibility with the Nahm transform~\cite[Theorem~7 and subsequent discussion]{Harland}.

The metric factor determines the normalization of the periods in our realization theorem. Boalch's modularity conjecture relates gravitational instantons of quadratic volume growth to Hitchin moduli spaces~\cite[Conjecture~1.2]{FMSW}. The geometric background includes Hein's construction of complete metrics on complements of fibers in rational elliptic surfaces~\cite{Hein} and the work of Chen and Chen on gravitational instantons with faster than quadratic curvature decay~\cite{CC}. An~$\operatorname{ALG}^*$ gravitational instanton of index~$\nu$ has quadratic volume growth and, in its elliptic complex structure, compactifies to a rational elliptic surface by adding a fiber of type~$I_\nu^*$~\cite[Remark~1.4 and Theorem~A]{CV}. The Torelli theorem of Chen, Viaclovsky and Zhang~\cite[Theorem~1.10]{CVZ} and the description of the period domain by Lee and Lin~\cite[Theorem~3.13]{LL} reduce the realization problem to matching periods and asymptotic data.

On the Hitchin side, Chen and Li analyzed the ends of irregular moduli spaces~\cite[Theorem~1.1 and Section~6.3]{ChenLi}, and Li asked how the monopole parameters determine the metric~\cite[pp.~114--115]{Li}. Using the period formulas of~\cite{Cao}, we express the periods and the end parameter in terms of the monopole data. We then invert these formulas to construct monopole data for the Hitchin spaces in the realization theorem of~\cite{Cao}.

\subsection{The Nahm transform}
We use a circle of length $2\pi$ with coordinate $\chi$, and write $x=x_1+ix_2$ on $\C$. The data in type $D_n$ consist of $n$ labeled Dirac singularities $(x^{(j)},2\pi\theta_j)$, with $\theta_j\in\R/\Z$, and constants at infinity. The signs of the singularities and the ordered magnetic charges at infinity are
\[
\begin{array}{c|cccc}
 &D_0&D_1&D_2&D_3\\ \hline
 \text{signs}&\varnothing &+ &(+,-)&(+,+,-)\\
 (\ell_1,\ell_2)&(2,-2)&(2,-1)&(1,-1)&(1,0).
\end{array}
\]
Let~$V(x)$ denote transport around the circle for~$\nabla_\chi-\phi$. The logarithms of its eigenvalues have the form $\ell_i\log x+v_i+ib_i+O(1/x)$ at infinity. We write
\[
 a_*=e^{-v_1-ib_1},\qquad c_*=e^{v_2+ib_2},\qquad
 J_*=a_*c_*,\qquad \epsilon_3=\mathbf 1_{\{n=3\}} .
\]
The points $(x^{(j)},\theta_j)\in\C\times\R/\Z$ may have coincident planar projections. Admissibility requires that the points themselves be pairwise distinct and that no two sum to $(\epsilon_3J_*,0)$.

For centered data as in Definition~\ref{def:physical}, let~$\cM$ be the unframed monopole moduli space with fixed determinant (Definition~\ref{def:monspace}). In~$D_0$ we use the~$\SU(2)$ lift~\eqref{eq:liftzero}. We fix a lift of the circular center and do not identify monopoles by a half-period translation (Remark~\ref{rem:half}).

Put~$A(x)=\prod_{e_j=-1}(x-x^{(j)})$, where~$e_j$ is the sign of the~$j$th singularity. The trace formula~\eqref{eq:trace} defines the scattering coordinate~$B_*$ by~$a_*A(x)\tr V(x)=x^2+B_*$. On the rank-two Hitchin moduli space~$\cH$ of Definition~\ref{def:hitchin}, the base coordinate $u$ is affine in $B_*$ with derivative $-\beta^2$ by~\eqref{eq:D0}--\eqref{eq:D3}, where $\beta=-i/(4\pi)$.

On the dual cylinder $s=r+it\bmod i\Z$, we use $w=e^{2\pi s}$. The parameter surface $\wh X_n$ is $\C^*$ for $n<3$ and $\C^*\setminus\{c_*\}$ for $n=3$. With the Pauli matrices $\sigma_j$ and $\nabla_3=\nabla_\chi$, we take the graph closure of
\[
 D_s=\sum_{j=1}^3\sigma_j\nabla_j+it\sigma_3+r-\phi
\]
on smooth periodic spinors of compact support away from the singularities. The orthogonal projection $P_s$ onto $\wh E_s=\ker D_s^\dagger$ defines
\[
 \wh\nabla^{\mathrm{proj}}=P_s\dd,\qquad \Phi^{\mathrm{proj}}=\tfrac12(P_s x|_{\wh E_s})\,\dd s .
\]
The normalized transform $\cN$ takes the trace-free part of the Higgs field and in type $D_3$ tensors the connection by the flat unitary line bundle in~\eqref{eq:flatline}. Both metrics use the trace in the fundamental representation, with the monopole integral taken over the full circle. We order the complex structures as $(I_3,I_1,I_2)$ and $(I,J,K)$, where $I_3$ is the scattering complex structure and $I$ the Higgs bundle complex structure.

For a variation $M=\delta D_s$ we write $G_s=(D_s^\dagger D_s)^{-1}$ and
\begin{equation}\label{eq:singmixed}
 \mathfrak b_\ell(M)=P_s(MG_s\mathsf e_\ell^\dagger-\mathsf e_\ell G_s M^\dagger)P_s,\qquad
 (\mathsf e_1,\mathsf e_2,\mathsf e_3,\mathsf e_4)=(1,i\sigma_3,-i\sigma_1,-i\sigma_2).
\end{equation}
The inverse exists by the closed range and injectivity asserted below. The second term inside the parentheses is the adjoint of the first, with $M^\dagger$ taking values in the dual of the graph domain.

\begin{maintheorem}\label{thm:global}
For $0\le n\le3$ and admissible centered data of type $D_n$, the space $\cM$ is a nonempty smooth four-manifold. For every monopole and every $w\in\wh X_n$, the operator $D_s$ is injective with closed range and complex cokernel of dimension two. The normalized forward Nahm transform
\[
 \cN\colon(\cM,g_M/(2\pi))\longrightarrow(\cH,g_H)
\]
is a global hyperk\"ahler isometry. It is biholomorphic over the affine map $B_*\mapsto u$ for $I_3$ and $I$, and
\begin{equation}\label{eq:mainmetric}
 \cN^*g_H=\frac{g_M}{2\pi},\qquad
 \cN^*(\omega_I^H,\omega_J^H,\omega_K^H)
 =\frac{1}{2\pi}(\omega_3^M,\omega_1^M,\omega_2^M).
\end{equation}
For every horizontal monopole variation the horizontal representative of the differential is
\[
 (\delta\wh\nabla,\delta(\Phi+\Phi^\dagger))=
 \big(\mathfrak b_1\,\dd r+\mathfrak b_2\,\dd t,
                    -i\mathfrak b_3\,\dd r+i\mathfrak b_4\,\dd t\big),
\]
where $\mathfrak b_\ell=\mathfrak b_\ell(M)$ are the mixed curvature components in~\eqref{eq:singmixed}.
\end{maintheorem}

The holomorphic description of $\cN$ uses the transports $H$ and $G$ along oppositely directed arcs between the sections of Lemma~\ref{lem:cuts}. We denote the cokernel of the homogenized pencil $H-wG$ by $\mathcal T$ and the projection to $\PP^1_w$ by $p_w$. By Proposition~\ref{prop:singcircle}, for every monopole there is a holomorphic isomorphism
\[
 (\wh E,\dbar_{\wh\nabla^{\mathrm{proj}}},P_sx|_{\wh E_s})
 \simeq (p_{w*}\mathcal T,\dbar,x)\big|_{\wh X_n}.
\]
In type $D_0$ the compactified curve $\Sigma_B$ has equation $w+w^{-1}=ax^2+B$, where $a=a_*^{-1}$ and $B=aB_*$. The map on its compactified Picard varieties is
\[
 \cpic^2(\Sigma_B)\longrightarrow\cpic^0(\Sigma_B),\qquad
 L\longmapsto L(-P_0-P_\infty),
\]
where $P_0,P_\infty$ lie over the ends of the cylinder. At $B=\pm2$ the formula applies also to the rank-one torsion-free sheaf that fails to be locally free at the node. For $n>0$ we obtain a fixed divisor twist over the open set $\mathcal B^\circ$ of Definition~\ref{def:ordinary} (Proposition~\ref{prop:filtered}). The isometry extends over the remaining fibers, preserving the parabolic data even at a tame pole with zero residue matrix.

\subsection{Periods and realization}
For a smooth fiber of the scattering map with its $I_3$ orientation we denote the homology class by $F_{\mathrm{fib}}$. We write
\[
 \Lambda_n=\{\mathbf v\in\Z^n:\textstyle\sum_jv^{(j)}\in2\Z\},\qquad
 (\mathbf v,\mathbf v')=-\textstyle\sum_jv^{(j)}{v'}^{(j)},\qquad \Lambda_0=0 .
\]
A marking is an isometry $\Z\mathbf f\oplus\Lambda_n\to H_2(\cM;\Z)$ carrying the radical generator $\mathbf f$ to $F_{\mathrm{fib}}$. The normalized periods on a class $\Gamma$ are
\[
 (r_\Gamma,Q_\Gamma)=\frac{1}{8\pi^3}\int_\Gamma
 (\omega_3^M,\omega_1^M+i\omega_2^M).
\]
The $\operatorname{ALG}^*$ model has scale $L_{\mathrm{end}}$ and potential $V_{\mathrm{end}}=\kappa_0+(\nu/\pi)\log R_{\mathrm{end}}$ in radius $R_{\mathrm{end}}$.

\begin{maintheorem}\label{thm:periods}
Under the hypotheses of Theorem~\ref{thm:global}, the metric $g_M/(2\pi)$ is complete of type $\operatorname{ALG}^*$ with
\[
 L_{\mathrm{end}}=1,\qquad \nu=4-n,\qquad \kappa_0=\pi^{-1}\log(16/|J_*|).
\]
The space $\cM$ admits a marking as above and the periods of $F_{\mathrm{fib}}$ are $(1,0)$. For each $\kappa_0\in\R$, the period map on marked monopole moduli spaces has an explicit right inverse on the set of homomorphisms $\Z\mathbf f\oplus\Lambda_n\to\R\times\C$ taking $\mathbf f$ to $(1,0)$ and taking no class of square $-2$ to zero.

Every smooth $\operatorname{ALG}^*$ gravitational instanton of index $\nu\in\{1,2,3,4\}$ is, up to homothety and hyperk\"ahler rotation, isometric to a centered charge-two periodic monopole moduli space of type $D_{4-\nu}$.
\end{maintheorem}

There is a marking $\mathfrak m$ with coordinates indexed by the singularities for which the periods $(r(\mathbf v),Q(\mathbf v))=(r_{\mathfrak m(\mathbf v)},Q_{\mathfrak m(\mathbf v)})$ of $\mathbf v\in\Lambda_n$ satisfy
\[
 r(\mathbf v)\equiv\sum_jv^{(j)}\theta_j\pmod{\Z},\qquad
 Q(\mathbf v)=\frac{1}{2\pi}\sum_jv^{(j)}\big(x^{(j)}-\epsilon_3J_*/2\big).
\]
For the coordinate vectors $\mathbf u_i$ of $\Z^n$, the two conditions in~\eqref{eq:excluded} correspond to the roots $\mathbf u_i-\mathbf u_j$ and $\mathbf u_i+\mathbf u_j$ with $i\ne j$. Since $r_{F_{\mathrm{fib}}}=1$, some lift of a root $\mathbf v$ has zero periods precisely when $Q(\mathbf v)=0$ and $r(\mathbf v)\equiv0\pmod{\Z}$. For fixed $J_*$ and this labeled marking, these formulas recover the projections and, when $n>0$, the angles up to simultaneous translation by a half period.

\subsection{Outline of the proof}
The transport calculation in Sections~\ref{sec:scatter} and~\ref{sec:circle} determines the bundle on $\wh X_n$, but its extension across the punctures depends on norms. In type $D_0$, for example, two evaluations of a class differ after transport by a factor of $w$, a unit on the cylinder with a zero at one end and a pole at the other. We compute the filtration by estimating the minimum $L^2$ norm of a representative of the class. At $w=c_*$ in $D_3$ this requires a separate estimate when both residue eigenvalues vanish, since over $\mathcal B^\circ$ both roots in $x$ then tend to infinity (Section~\ref{sec:growth}).

The mixed curvature in~\eqref{eq:singmixed} depends on the composition $MG_s$. In type $D_0$ we find
\[
 \|G_s\|_{2\to2}\asymp e^{\pi(|r|-v)},\qquad
 \|MG_s\|_{2\to2}=O(|r|^{-3/2})
\]
for a fixed horizontal variation, with $v$ as in~\eqref{eq:liftzero}. Test spinors supported far out in the plane rule out the decay suggested after~\cite[(34)]{CK} for the full inverse. On the annuli supporting these spinors the $L^p_xL^2_\chi$ norm of $M$ decays for sufficiently large finite $p$. In the other types we obtain square integrability at both ends and, near the extra puncture~$s_*$ with~$e^{2\pi s_*}=c_*$ in~$D_3$, a bound of order $|s-s_*|^{-1+\gamma}$ for some $\gamma>0$ (Section~\ref{sec:green}).

To compare the mixed curvature with the differential on the moduli space, we differentiate parallel transport along compact paths. At each solution, finitely many holonomies and transported Higgs field values detect tangent vectors modulo gauge, so no frame at a puncture is needed. Quaternionic linearity in real dimension four forces the pullback metric to be a scalar multiple of the monopole metric. Closedness of the K\"ahler forms makes the factor constant, and injectivity ensures that it is positive.

We evaluate this constant on a smooth spectral curve using two cohomologous representatives of a single vertical class, each anti-invariant under the deck involution of the corresponding projection. Pairing with a variation of $B_*$ gives the ratio $2i\beta=1/(2\pi)$ of the holomorphic symplectic forms (Section~\ref{sec:metric}).

For $n>0$ the first comparison omits finitely many fibers. Removing them preserves intrinsic distances, so completeness on the Hitchin side extends the isometry to an isometric embedding. To prove surjectivity we approach each omitted point on the Hitchin side along an algebraic curve and apply stable reduction to the inverse scattering data with their flags. Comparing parallel transports at the limit recovers the forward Dirac transform (Section~\ref{sec:global}). In Section~\ref{sec:periods} we compute the periods and invert the parameter formulas. Proposition~\ref{prop:four-cycle} illustrates how the flags at three coincident projections produce the four components of a fiber of type $I_4$.

Our estimates at infinity use the positivity of $\ell_1-\ell_2=4-n$. In the balanced case of two positive and two negative singularities with $\ell_1=\ell_2=0$ and distinct limiting eigenvalues, the dual cylinder has two interior punctures~\cite[Section~5.5]{CKsing}. Together with the two ends they give the four tame poles of type $D_4$. For the Hitchin periods in this $\operatorname{ALG}$ case, which lies outside our theorems, we refer to~\cite[Theorems~1.3 and~4.1]{FMSW}.

\subsection*{Methodology}
This paper continues the author's work in~\cite{Cao}. The author developed the proof strategy himself and used ChatGPT~6~Pro to survey the literature and recent progress. ChatGPT~6 assisted with brainstorming, routine calculations and proofreading. The author also used Gemini~4~Neon for language editing in preparation for submission to arXiv. The author takes full responsibility for the contents of the paper.

\subsection*{Acknowledgment}
The author would like to express his gratitude to Professor Sergey Cherkis for his interest in this work.

\section{The two moduli problems}\label{sec:spaces}

\subsection{Periodic monopoles and admissible boundary data}
We use coordinates~$x=x_1+ix_2$ and~$\chi$ on~$\C\times(\R/2\pi\Z)$, with orientation~$\dd x_1\wedge\dd x_2\wedge\dd\chi$. Let~$X$ be the complement of~$n$ distinct labeled points~$(x^{(j)},2\pi\theta_j)$, where~$\theta_j\in\R/\Z$.

\begin{definition}[Periodic monopoles]\label{def:monopole}
A periodic monopole on a rank-two Hermitian bundle~$E_X\to X$ consists of a unitary connection~$\nabla$ and a Hermitian endomorphism~$\phi$ satisfying the Bogomolny equation
\begin{equation*}
 iF_\nabla=*\nabla\phi\,.
\end{equation*}
In a unitary frame we write~$\nabla=\dd-i\mathcal A_X$, with~$\mathcal A_X$ Hermitian. At the~$j$th point we prescribe a Dirac singularity of magnetic weights~$(e_j,0)$, where~$e_j=\pm1$. The local model is the direct sum of the Dirac monopole with potential~$-e_j/(2\rho_{\mathrm D})$ and the trivial pair, where~$\rho_{\mathrm D}$ is distance to the point. We specify the allowed perturbations of this model in~\eqref{eq:weight}.

Set~$T=\nabla_\chi-\phi$ and~$\nabla_{\bar x}=(\nabla_1+i\nabla_2)/2$. The two planar components of the Bogomolny equation give~$[\nabla_{\bar x},T]=0$. On a circle disjoint from the singularities, let~$U(x,\chi)$ be transport by~$T$ from~$0$ to~$\chi$. The scattering automorphism is~$V(x)=U(x,2\pi)$.
\end{definition}

We consider the four types~$D_n$ of nonabelian charge two with distinct magnetic charges~$\ell_1>\ell_2$ at infinity. Let~$n_+$ and~$n_-$ count the positive and negative singularities. Their projections, counted with multiplicities, determine the polynomials
\begin{equation*}
 A(x)=\prod_{e_j=-1}(x-x^{(j)})\,,\qquad C(x)=\prod_{e_j=1}(x-x^{(j)})\,.
\end{equation*}
We write~$y,z$ for the positive projections and~$d$ for the negative projection when present. These letters also index the corresponding angles, even when projections coincide.
\begin{equation*}
\begin{array}{c|cc|cc}
 & (n_+,n_-)&(\ell_1,\ell_2)&A(x)&C(x)\\ \hline
 D_0&(0,0)&(2,-2)&1&1\\
 D_1&(1,0)&(2,-1)&1&x-y\\
 D_2&(1,1)&(1,-1)&x-d&x-y\\
 D_3&(2,1)&(1,0)&x-d&(x-y)(x-z)
\end{array}
\end{equation*}
In each row~$\ell_1+\ell_2=n_+-n_-$ and~$(\ell_1-\ell_2+n)/2=2$. The constants~$v_i\in\R$ and~$b_i\in\R/2\pi\Z$ refer to a full period of the circle. We set
\[
 a_*=e^{-v_1-ib_1},\qquad c_*=e^{v_2+ib_2},\qquad J_*=a_*c_*,
 \qquad \epsilon_3=\begin{cases}1&n=3,\\0&n<3.\end{cases}
\]
At~$\chi=0$ the limiting angular holonomies are~$\exp(2\pi i A_i)$. We use real lifts~$A_i$ to specify the filtration at infinity.

Centering fixes the linear coefficient of~$a_*A\tr V$ and a lift of the center along the circle. We require the linear coefficient to vanish. Together with the determinant this fixes the coefficients~$\mu_i$ of~$1/x$ in the logarithms of the scattering eigenvalues. In~$D_3$ the eigenvalue of charge zero contributes~$J_*$ to the linear coefficient. The angular holonomies specify the circular lift in the fundamental representation.

\begin{definition}[Centered and admissible data]\label{def:physical}
The centered data $\mathfrak p$ comprise the labeled points, the boundary constants $v_i,b_i$ and the choices of lifts below. These choices, including the choice between $Y_1=0$ and $Y_1=1$ when both are allowed, remain fixed as the monopole varies. For $n=0$ we use the trivial determinant and the lift to $\SU(2)$ given by
\begin{equation}\label{eq:liftzero}
 v_1=-v_2=2\pi v,\quad b_1=-b_2=2\pi b,\quad A_1=A_2=0,
 \quad a=e^{2\pi(v+ib)},\quad a_*=c_*=a^{-1},
\end{equation}
where $v\in\R$ and $b\in\R/\Z$. The dipole coefficients in all four cases are
\begin{equation}\label{eq:dipoles}
 \mu_1=\sum_{e_j=-1} x^{(j)}-\epsilon_3J_*,
 \qquad \mu_2=\epsilon_3J_*-\sum_{e_j=1}x^{(j)} .
\end{equation}
In types $D_1$ and $D_2$, $\theta_y$ and, when present, $\theta_d$ denote chosen real lifts. We set $A_2=\theta_y+1/2$ in both cases, with $A_1=0$ in $D_1$ and $A_1=1/2-\theta_d$ in $D_2$. In type $D_3$ the labeling of the positive points and the real lifts are chosen so that
\[
 \theta_z\le\theta_y\le\theta_d\le\theta_z+1 .
\]
The remaining parameters satisfy
\begin{equation}\label{eq:angles}
\begin{aligned}
 Y_0&=\theta_y-\theta_z,&
 Y_1&\in[0,1],\qquad K_{\mathrm{ang}}=\theta_y+\theta_z+Y_1\in\Z,\\
 X_{\mathrm c}&=1+\theta_z-\theta_d,&
 (A_1,A_2)&=(1/2-\theta_d,-Y_1).
\end{aligned}
\end{equation}
When $\theta_y+\theta_z$ is integral we allow both $Y_1=0$ and $Y_1=1$. The data are \emph{admissible} if, for every pair of distinct labels $i,j$,
\begin{equation}\label{eq:excluded}
 (x^{(i)},\theta_i)\ne(x^{(j)},\theta_j),\qquad
 (x^{(i)}+x^{(j)},\theta_i+\theta_j)\ne(\epsilon_3J_*,0)
 \quad\text{in }\C\times\R/\Z .
\end{equation}
\end{definition}

Condition~\eqref{eq:excluded} is vacuous for $n=0,1$ and allows distinct singularities to have the same planar projection for $n=2,3$. In all four cases
\[
 H_{\mathrm{ctr}}=A_1+\sum_{e_j=-1}(\theta_j+1/2)-1=0\bmod\Z .
\]
We call the summands of charges $\ell_1$ and $\ell_2$ the leading and subleading summands, respectively. In a parallel splitting, after conversion of the negative singularities to positive ones, the sum of the normalized circular coordinates on the leading summand would have to equal $H_{\mathrm{ctr}}$. Specifying only twice this class would leave two possible lifts. Accordingly, we keep the half-period translation in $\chi$ separate from the gauge action.

In~$D_3$ the differences~$Y_0,X_{\mathrm c}$ record the circular order of the singularities, while~$Y_1,K_{\mathrm{ang}}$ specify lifts of the weights on the dual sphere. The two exclusions in~\eqref{eq:excluded} rule out collisions and parallel splittings. Proposition~\ref{prop:positions} identifies them with nonvanishing of the period pair on every class of square~$-2$, including all integral translates by the fiber class.

\subsection{The monopole moduli space}

Fix centered admissible data~$\mathfrak p$. We prescribe the determinant monopole on~$\det E_X$ by the signed Dirac points and the scattering function~$c_*C/(a_*A)$, including its constant factor. In~$D_0$ we also fix a parallel unit frame of the determinant. Choose real representatives of~$b_i$ and a local branch of~$\log x$. For large~$\rho=|x|$ the diagonal reference fields have entries
\begin{equation}\label{eq:endmodel}
 L_{i}^{\mathrm c}=\frac{v_i+ib_i+\ell_i\log x+\mu_i/x}{2\pi},\qquad
 \phi_i^{\mathrm c}=\Rea L_{i}^{\mathrm c},\qquad
 \nabla_i^{\mathrm c}=\dd-iA_i\dd\arg x-i\Ima L_{i}^{\mathrm c}\,\dd\chi .
\end{equation}
In~$D_0$ the first summand has~$\phi^{\mathrm c}_1=v+\pi^{-1}\log\rho$ and~$\nabla^{\mathrm c}_1=\dd-i(b+\arg x/\pi)\dd\chi$, and the second is its dual. Under an increase of~$2\pi$ in~$\arg x$ the frame changes by~$e^{-i\ell_i\chi}$. Both here and in the local Dirac models of Definition~\ref{def:monopole} we replace the scalar part by half the fixed determinant fields. The local bundles and determinant identifications extend over the compact core since the signed boundary degrees agree and~$\SU(2)$ is~$2$-connected. Write~$(\nabla^{\mathrm c},\phi^{\mathrm c})$ for the resulting background.

The affine configuration space consists of locally $W^{1,2}$ trace-free perturbations $\Xi$ of this background for which the following quantities belong to $L^2$.
\begin{equation}\label{eq:weight}
\begin{array}{c|ccc}
 \rho\gg1 & \rho^\delta\Xi&\rho^{1+\delta}\nabla^{\mathrm c}\Xi&\rho^{1+\delta}[\phi^{\mathrm c},\Xi]\\
 \rho_{\mathrm D}\ll1 &\rho_{\mathrm D}^{-1/2-\delta}\Xi&\rho_{\mathrm D}^{1/2-\delta}\nabla^{\mathrm c}\Xi&\rho_{\mathrm D}^{1/2-\delta}[\phi^{\mathrm c},\Xi].
\end{array}
\end{equation}
The second row applies at each singularity and is absent when~$n=0$. Choose~$0<\delta<\min\{1/2,-\delta_{\mathrm F}\}$ sufficiently small, where~$\delta_{\mathrm F}<0$ denotes Foscolo's lower bound~$\delta_0$ in~\cite[Proposition~6.12(i)]{Foscolo}. Since the exterior weight is~$-\delta$, the condition there is~$\delta_{\mathrm F}<-\delta<0$. We therefore read the upper bound in~\cite[Definition~7.1(ii)]{Foscolo} as~$-\delta_{\mathrm F}$.

The infinitesimal gauge domain is the extended domain of~\cite[Proposition~7.5]{Foscolo}, allowing independent constant diagonal limits at the points and at infinity. More precisely, write $\boldsymbol\delta=(\delta,-\delta)$ for the weights at the points and infinity, with $\boldsymbol\delta-m=(\delta-m,-\delta-m)$ as in~\cite[Definition~7.1]{Foscolo}. We use the finite-norm space $\widetilde W^{2,2}_{\boldsymbol\delta}$ obtained from $W^{2,2}_{\boldsymbol\delta}$ by adjoining a cutoff constant diagonal generator at each of the $n+1$ ends. This is the domain used in Step~3 of the proof of~\cite[Proposition~7.5]{Foscolo}. For $n=0$ only the exterior weight occurs, and the space is $\widetilde W^{2,2}_{\omega,-\delta}$ of~\cite[Remark~6.8(ii), Lemma~6.10]{Foscolo}, with $\omega=(1+\rho^2)^{1/2}$. The extension by constants permits the unframed quotient.

At infinity one can test preservation of the affine space on the reference pair alone. Indeed, write $m_R(\Xi)$ for the sum of the exterior norms in~\eqref{eq:weight} restricted to $R<\rho<2R$. For a sufficiently large dyadic integer~$R$, the map $(x,\chi)\mapsto(Rx,R\chi)$ covers the circle $R$ times. By Kato's inequality and Sobolev embedding on the unit annulus, we have
\[
 \|\Xi\|_{L^4(R<\rho<2R)}\le C R^{-1/2-\delta}m_R(\Xi),\qquad
 \|\rho^{1+\delta}|\Xi_1||\Xi_2|\|_{L^2(R<\rho<2R)}
 \le C R^{-\delta}m_R(\Xi_1)m_R(\Xi_2).
\]
For a unitary transformation taking the reference pair to an admissible perturbation, the second inequality controls the extra terms in the derivative and commutator of every conjugated perturbation. Summing over the dyadic annuli gives the required global bound.

\begin{definition}[The monopole moduli space]\label{def:monspace}
The unframed moduli space~$\cM=\cM(\mathfrak p)$ is the quotient of the solutions on~$E_X$ in the above affine space by the locally~$W^{2,2}$ determinant-one unitary automorphisms that preserve this space. A tangent representative is horizontal if it is orthogonal to all infinitesimal unitary gauge variations generated by elements of the extended domain. This is the Coulomb condition.

For horizontal variations~$h=(\alpha,\psi)=(\delta\mathcal A_X,\delta\phi)$ and~$k$, we set
\begin{equation}\label{eq:monmetric}
\begin{aligned}
 g_M(h,h)&=\int_X\tr\big(\textstyle\sum_{j=1}^3\alpha_j^2+\psi^2\big)\,\dd x_1\,\dd x_2\,\dd\chi,\\
 I_j h&=(\mathbf e_j\times\alpha+\psi\mathbf e_j,-\alpha_j),
 \qquad \omega_j^M(h,k)=g_M(I_j h,k).
\end{aligned}
\end{equation}
The vectors $\mathbf e_j$ form the oriented coordinate basis, and the integral in~\eqref{eq:monmetric} uses the trace in the fundamental representation over the full circle.
\end{definition}

\begin{comparison}
For the adjoint boundary conditions the charge at infinity is $4-n$ and the complex dipole is $\mu_1-\mu_2$. In the notation of~\cite[Section~4]{Foscolo} the planar center is $-(\mu_1-\mu_2)/(4-n)$. To compare the connections, multiply the $i$th frame by $e^{i\ell_i\chi\arg x/(2\pi)}$ and take the difference between the two diagonal entries. This gives the angular connection coefficient $A_1-A_2-(4-n)\chi/(2\pi)$ in Hermitian notation. At $\chi=0$ its value modulo $\Z$ is $-\sum_j\theta_j-(4-n)/2$. To express this relation in Foscolo's conventions, order the subleading summand first and use the skew-Hermitian Higgs field $-i\phi$ and the generator $\tfrac i2\diag(1,-1)$. The parameters of~\cite[Definition~4.1]{Foscolo} then satisfy
\[
 v_{\mathrm F}=\frac{v_1-v_2}{2\pi},\qquad b_{\mathrm F}=\frac{b_1-b_2}{2\pi}\bmod\Z,\qquad
 \frac{(4-n)(\alpha_{\mathrm F}+\pi)}{2\pi}\equiv A_1-A_2\pmod\Z .
\]
For $D_0$ these data are $v_{\mathrm F}=2v$, $b_{\mathrm F}=2b\bmod\Z$ and we take the representative $(0,-\pi)$ for the center. We keep the lifts of Definition~\ref{def:physical} in the fundamental representation. Once gauge lifting and irreducibility have been checked in Lemma~\ref{lem:lift-and-wall}, it follows from~\cite[Propositions~7.5, 7.7 and Theorems~7.12, 8.1]{Foscolo} that $\cM$ is smooth of real dimension four wherever nonempty. The hyperk\"ahler quotient construction of~\cite[Theorem~7.12]{Foscolo} then gives the forms~$\omega_j^M$ on~$\cM$. We order the complex structures as~$(I_3,I_1,I_2)$, with~$I_3$ the scattering complex structure.
\end{comparison}

\subsection{Wild Hitchin moduli spaces and spectral curves}
On the dual cylinder write~$s=r+it\bmod i\Z$ and~$w=e^{2\pi s}$. We orient the cylinder by~$\dd r\wedge\dd t$. The Dirac parameter~$w$ ranges over~$\wh X_n\subset\PP^1_w$. We use the coordinate~$\zeta=w$ for~$n<3$ and~$\zeta=w/c_*$ for~$n=3$, so the additional puncture in~$D_3$ is at~$\zeta=1$.

The table gives the polar divisor~$D_H$ on~$\PP^1_\zeta$, the weights of the chosen holomorphic extension~$E_H$, its degree and the end index~$\nu=4-n$. A pair lists both weights at a ramified wild pole. A single entry~$\alpha^H_i$ at a tame or unramified wild pole~$i$ denotes the ordered weights~$(\alpha^H_i,1-\alpha^H_i)$. A dash denotes a regular point.
\begin{center}
\small
\setlength{\tabcolsep}{4.5pt}
\begin{tabular}{@{}cccccccc@{}}
\toprule
Type & $\wh X_n$ & $D_H$ & $\zeta=0$ & $\zeta=1$ & $\zeta=\infty$ & $\deg E_H$ & $\nu$\\
\midrule
$D_0$ & $\C^*$ & $2[0]+2[\infty]$ & $(1/4,3/4)$ & --- & $(1/4,3/4)$ & $-2$ & $4$\\
$D_1$ & $\C^*$ & $2[0]+2[\infty]$ & $1+\theta_y$ & --- & $(1/4,3/4)$ & $-2$ & $3$\\
$D_2$ & $\C^*$ & $2[0]+2[\infty]$ & $1+\theta_y$ & --- & $1-\theta_d$ & $-2$ & $2$\\
$D_3$ & $\C^*\setminus\{c_*\}$ & $[0]+[1]+2[\infty]$ & $(1-Y_0)/2$ & $(1-Y_1)/2$ & $1-\theta_d+K_{\mathrm{ang}}/2$ & $-3$ & $1$\\
\bottomrule
\end{tabular}
\end{center}

\Needspace{5\baselineskip}
\begin{definition}\label{def:hitchin}
The space~$\cH=\cH(\mathfrak p)$ parametrizes unitary isomorphism classes of rank-two adapted harmonic bundles on~$\wh X_n$ with trivial flat parabolic determinant, the weights in the table and the polar data specified below. The unitary connection~$\wh\nabla$ and trace-free Higgs field~$\Phi$ satisfy Hitchin's equations
\begin{equation*}
 \dbar_{\wh\nabla}\Phi=0\,,\qquad F_{\wh\nabla}+[\Phi,\Phi^\dagger]=0\,.
\end{equation*}
We use the holomorphic~$(1,0)$-form~$\Phi$ in these equations, the spectral field~$\spH=-i\Phi$ for polar parts and residues, and the Hermitian one-form~$\Psi=\Phi+\Phi^\dagger$ for the metric.

In a local coordinate~$\upsilon$ a generator of weight~$\alpha$ has reference norm~$|\upsilon|^\alpha$. A holomorphic section on the punctured disk has growth order at least~$\alpha$ if its norm is~$O(|\upsilon|^{\alpha-\varepsilon})$ for every~$\varepsilon>0$. A Hermitian metric is adapted if, for each~$\alpha$, these germs form the prescribed filtration step of weight at least~$\alpha$.

A variation is horizontal if it is~$L^2$-orthogonal to the infinitesimal action of determinant-one unitary gauges in the domain of Appendix~\ref{sec:appendix}. The metric and complex structures on horizontal variations~$(\gamma,\dot\Psi)=(\delta\wh\nabla,\delta\Psi)$ are
\begin{equation}\label{eq:hmetric}
\begin{aligned}
 g_H((\gamma,\dot\Psi),(\gamma,\dot\Psi))&=\int_{\wh X_n}\tr(-\gamma\wedge *\gamma+\dot\Psi\wedge *\dot\Psi),\\
 I(\gamma,\dot\Psi)&=(*\gamma,-*\dot\Psi),\quad J(\gamma,\dot\Psi)=(i\dot\Psi,i\gamma),\quad K=IJ .
\end{aligned}
\end{equation}
We write~$\omega_I^H=g_H(I\,\cdot,\cdot)$ and similarly for~$J,K$. The pairing of one-forms is conformally invariant. On a local double cover we divide the integral by two to recover the integral downstairs.
\end{definition}

\smallskip
\noindent\textbf{Polar data.}
Set~$\beta=-i/(4\pi)$. The coefficients below are fixed by~$\mathfrak p$. We give their formulas together with the quadratic differentials in~\eqref{eq:D0}--\eqref{eq:D3}. At each unramified wild pole the first polar part corresponds to the unique unbounded root~$x$ of~\eqref{eq:F} and carries the first weight in the ordered pair. At zero it is~$(p\zeta^{-2}+m\zeta^{-1})\dd\zeta$, with subscripts~$0$ in~$D_2$. At infinity it is~$-(p\upsilon^{-2}+m\upsilon^{-1})\dd\upsilon$ with~$\upsilon=1/\zeta$ and subscripts~$\infty$ in~$D_2$. The second polar part has the opposite sign.

In~$D_0$ set~$q=w$ at zero and~$q=1/w$ at infinity. On the cover~$q=\tau^2$ the two eigenline bundles have weight $1/2$ and polar parts $\pm 2\beta a^{-1/2}\tau^{-2}\dd\tau$ up to exchange. For local generators exchanged by the deck involution, the sum and $\tau$ times the difference descend with weights $1/4,3/4$, respectively. In~$D_1$ the ramified pole is at infinity, with~$b_H=\beta^2a_*$ as in~\eqref{eq:D1}. On the cover $\tau^2=1/\zeta$ the deck involution exchanges the two eigenline bundles, which have weight $1/2$ and polar parts $\pm 2\sqrt{b_H}\tau^{-2}\dd\tau$.

At a tame point $i=0,1$ in $D_3$, the flag is a line of weight $1-\alpha^H_i$ preserved by the residue. By the \emph{graded residues} we mean the scalars induced by the residue on the quotient and the flag line, in that order. We prescribe the graded residues to be $c_i$ and $-c_i$, respectively. When~$c_i=0$, the residue annihilates the flag line and maps the fiber into that line, possibly by the zero map. In this case~\eqref{eq:excluded} forces $0<\alpha^H_i<1/2$, whereas for $c_i\ne0$ the weights may coincide modulo $\Z$. We retain both tame points in~$D_H$ even when a residue matrix vanishes.

The parabolic degree is the degree of the extension plus the sum of its weights, counted with multiplicities. For a saturated invariant line subbundle we use the induced filtration. Shifting a generator by an integral power of the local coordinate changes its weight and the degree of the extension by opposite integers. Each pole contributes a total weight of~$1$, so the degrees in the table give parabolic degree zero, as required by the trivial parabolic determinant.

Stability requires the parabolic degree of every proper invariant line subbundle to be negative, and semistability allows equality. Polystability means a direct sum of stable objects of the same parabolic slope.

\smallskip
\noindent\textbf{Spectral curves.}
The centering condition removes the linear term from the monic quadratic $a_*A(x)\tr V(x)$. We denote its constant term by $B_*$ and verify the trace formula in Section~\ref{sec:scatter}. Away from the projected singularities the spectral equation is~$\det(V-w\Id)=0$. Clearing denominators as in~\eqref{eq:trace} gives the polynomial
\begin{equation}\label{eq:F}
 F(x,w)=w(x^2+B_*)-a_*A(x)w^2-c_*C(x).
\end{equation}
We use the full curve~$F=0$, retaining all factors even when~$A$ and~$C$ share a root. For~$w\in\wh X_n$ the mean~$x_{\mathrm{av}}$ of the two roots in~$x$, counted with multiplicity, is independent of~$B_*$. In types~$D_0,D_1,D_2,D_3$ its values are, respectively,
\[
 0,\qquad\frac{c_*}{2w},\qquad\frac{a_*w+c_*/w}{2},\qquad
 \frac{J_*\zeta^2-y-z}{2(\zeta-1)} .
\]
For $D_0$ we also use the coordinate $B=aB_*$. The compactification $\Sigma_B$ in $\PP^1_x\times\PP^1_w$ has equation
\begin{equation}\label{eq:curve}
 w+w^{-1}=a x^2+B,\qquad Y=w-w^{-1},\qquad Y^2=(ax^2+B)^2-4 .
\end{equation}
We denote the two points over $x=\infty$ by $P_0,P_\infty$, according to the value of $w$. In the coordinate $\xi=1/x$ near either point we have
\begin{equation}\label{eq:ends}
 \xi^2=\frac{a q}{1-Bq+q^2},\qquad
 q=w\ \text{at }P_0,\quad q=1/w\ \text{at }P_\infty .
\end{equation}
The projections $p_x,p_w$ to the two factors both have degree two. The quartic in~\eqref{eq:curve} has four simple roots except at $B=\pm2$, when one root is double and the other two are simple. Thus the curves are integral of arithmetic genus one, with a single node for $B=\pm2$.

Subtracting~$x_{\mathrm{av}}$ centers the two roots at zero. The corresponding eigenvalue one-form of~$\spH$ is~$\lambda=\beta(x-x_{\mathrm{av}})\,\dd\log w$. Write~$\lambda^2=q_H(\zeta)\,\dd\zeta^2$. Completing the square in~\eqref{eq:F} gives the following equations.
\begin{align}
 D_0:\quad q_H&=p_0\zeta^{-3}+u\zeta^{-2}+p_\infty\zeta^{-1},\notag\\
 p_0=p_\infty&=\beta^2/a,\qquad u=-\beta^2 B_*.\label{eq:D0}\\[2pt]
 D_1:\quad q_H&=p^2\zeta^{-4}+2pm\zeta^{-3}+u\zeta^{-2}+b_H\zeta^{-1},\notag\\
 (p,m,b_H,u)&=(\beta c_*/2,-\beta y,\beta^2a_*,-\beta^2B_*).\label{eq:D1}\\[2pt]
 D_2:\quad q_H&=p_0^2\zeta^{-4}+2p_0m_0\zeta^{-3}+u\zeta^{-2}
                 +2p_\infty m_\infty\zeta^{-1}+p_\infty^2,\notag\\
 (p_0,p_\infty)&=\tfrac{\beta}2(c_*,a_*),\quad (m_0,m_\infty)=-\beta(y,d),\quad
 u=\beta^2(J_*/2-B_*).\label{eq:D2}
\end{align}
For $D_3$ the polynomial $F/c_*$ is
\[
 (\zeta-1)x^2+(y+z-J_*\zeta^2)x+B_*\zeta+J_*d\zeta^2-yz.
\]
Thus
\begin{equation}\label{eq:D3}
\begin{aligned}
 D_3:\quad q_H&=p^2+2pm/\zeta+u/(\zeta(\zeta-1))
              +c_0^2/\zeta^2+c_1^2/(\zeta-1)^2,\\
 (p,m)&=\beta(J_*/2,J_*/2-d),\qquad (c_0,c_1)=\tfrac{\beta}2(y-z,J_*-y-z),\\
 u&=\beta^2\big((J_*^2-y^2-z^2)/2-B_*-J_*d\big).
\end{aligned}
\end{equation}
In every case $\partial u/\partial B_*=-\beta^2$. We use this affine change of coordinate to identify the Hitchin base with the scattering base $\mathcal B=\C_{B_*}$.

\smallskip
\noindent\textbf{Adapted solutions in families.}
We use the quotient topology defined by the weighted spaces in Appendix~\ref{sec:appendix}. All families in the following lemma have the prescribed polar data and determinant.

\begin{lemma}\label{lem:family-target}
For admissible data as in Definition~\ref{def:physical}, every semistable filtered Higgs bundle of the prescribed type is stable and has a unique unitary equivalence class of adapted solutions. The quotient $\cH$ is a smooth finite-dimensional hyperk\"ahler manifold with metric~\eqref{eq:hmetric}. This metric is complete for $n=1,2,3$.

Every holomorphic family of these stable filtered Higgs bundles over a complex manifold admits smooth local representatives in a Coulomb slice through the central solution. If a smooth family of integrable Dolbeault pairs agrees with a solution at the central parameter and is unchanged outside a fixed compact subset of $\wh X_n$, then near that parameter bounded complex gauge transformations bring the family into such a slice of solutions. These transformations depend smoothly on the parameters and equal the identity at the central parameter.
\end{lemma}

We prove the lemma in Appendix~\ref{sec:appendix}. For $n>0$ we extend finite-length geodesics by a weighted estimate and Gronwall's inequality, using stability on the double cover in type $D_1$. In type $D_0$ the spectral equation splits on the cover $w=h^2$ at $B=\pm2$, so stability downstairs need not imply stability on that cover. We prove completeness in this case using properness of the relative compactified Jacobian and a Lipschitz bound for the local $L^2$ norm of the Higgs field (Corollary~\ref{cor:Hcomplete}).

\subsection{The forward Nahm transform}
Use the periodic spin structure with spinor bundle~$X\times\C^2$. In the standard spin frame the Pauli matrices are
\begin{equation*}
 \sigma_1=\begin{pmatrix}0&1\\1&0\end{pmatrix}\,,\qquad
 \sigma_2=\begin{pmatrix}0&-i\\i&0\end{pmatrix}\,,\qquad
 \sigma_3=\begin{pmatrix}1&0\\0&-1\end{pmatrix}\,.
\end{equation*}

\begin{definition}[The normalized forward Nahm transform]\label{def:nahm}
For a monopole representing a point of~$\cM$ and a lift~$s=r+it$ of~$w\in\wh X_n$, let~$D_s$ be the graph closure in~$L^2(X,\C^2\otimes E_X)$ of
\begin{equation*}
 D_s=\sum_{j=1}^3\sigma_j\nabla_j+it\sigma_3+r-\phi\,,\qquad \nabla_3=\nabla_\chi\,,
\end{equation*}
initially defined on smooth compactly supported spinors in~$X$. Write~$D_s^\dagger$ for the Hilbert adjoint and~$P_s$ for the orthogonal projection onto~$\wh E_s=\ker D_s^\dagger$. On the kernel bundle the projected connection and Higgs field are
\begin{equation*}
 \wh\nabla^{\mathrm{proj}}=P_s\dd\,,\qquad
 \Phi^{\mathrm{proj}}=\tfrac12(P_s x|_{\wh E_s})\,\dd s\,.
\end{equation*}
Here~$\dd$ differentiates in the parameter~$s$. The normalized Higgs field is
\begin{equation*}
 \Phi=\Phi^{\mathrm{proj}}-\tfrac12 x_{\mathrm{av}}\Id\,\dd s\,.
\end{equation*}
For~$n<3$ take~$\wh\nabla=\wh\nabla^{\mathrm{proj}}$. In~$D_3$ tensor the projected connection by the flat unitary line bundle with extension~$\cO(-1)$ and respective weights at~$\zeta=0,1,\infty$
\begin{equation}\label{eq:flatline}
 \big((1+\theta_y+\theta_z)/2,\ (1+Y_1)/2,\ -K_{\mathrm{ang}}/2\big).
\end{equation}
These weights sum to~$1$, so this flat parabolic line exists and is unique up to unitary isomorphism. The normalized forward Nahm transform~$\cN$ assigns to the monopole the class of~$(\wh\nabla,\Phi)$ with its growth filtration.
\end{definition}

Multiplication by~$e^{-i\chi}$ intertwines~$D_s$ and~$D_{s+i}$ on test spinors and hence on their graph closures. It therefore identifies the adjoint kernels unitarily. This identification is independent of~$s$ and commutes with multiplication by~$x$, so the projected pair descends to~$\wh X_n$.

A unitary gauge transformation on~$E_X$ is also independent of~$s$ and commutes with~$x$. A locally~$W^{2,2}$ gauge takes test spinors to compactly supported~$W^{1,2}$ spinors in~$X$. Smooth approximation on their compact support gives convergence in graph norm by local Sobolev embedding. Applying this to the gauge and its inverse shows that they identify the closed domains and intertwine the corresponding operators. The construction thus descends to the unframed quotient.

Lemma~\ref{lem:closedPauli} and Proposition~\ref{prop:singcircle} give a smooth rank-two kernel bundle. In the spectral description, multiplication by~$x$ has trace~$2x_{\mathrm{av}}$ because each root contributes its value times the length of its local module. Thus~$\Phi$ is trace free, including at a repeated root.

Corollary~\ref{cor:projected} gives Hitchin's equations on~$\wh X_n$. Section~\ref{sec:growth} determines the integer shifts of the growth orders and proves adaptedness over the full base in~$D_0$ and over~$\mathcal B^\circ$ of Definition~\ref{def:ordinary} for~$n>0$. Section~\ref{sec:global} treats the remaining fibers.

\begin{center}
\small
\begin{tabular}{@{}ll@{}}
\toprule
Notation & Geometric meaning\\
\midrule
$\rho,\rho_{\mathrm D}$ & Planar radius and distance to a Dirac singularity\\
$V,\ H,G$ & Circle transport and the two arc transports (Section~\ref{sec:circle})\\
$P_s,\ G_s$ & Adjoint kernel projection and Dirac Green operator (Section~\ref{sec:circle})\\
$B_*,B,u$ & Scattering coordinate, its rescaling in~$D_0$ and Hitchin coordinate\\
$F_{\mathrm{fib}},\mathbf f$ & Oriented fiber class and abstract radical generator (Section~\ref{sec:periods})\\
\bottomrule
\end{tabular}
\end{center}

\section{Scattering and stability}\label{sec:scatter}
\subsection{Boundary conditions and the growth filtration}
Mochizuki's correspondence~\cite[Theorem~9.1.2 and Corollary~9.1.4]{Mochizuki} relates periodic monopoles of generalized Cherkis--Kapustin type (GCK monopoles) to polystable parabolic $0$-difference modules of degree zero. At twistor parameter zero, the mini-holomorphic operators are $(\nabla_{\bar x},T)$, and scattering is forward transport for $T$~\cite[Sections~1.6.1 and~2.3.2]{Mochizuki}. Since the translation of the plane is the identity, scattering defines an automorphism over the function field. The remaining data are the successive holomorphic bundles across the Dirac singularities and the filtration at infinity. On the slice $\chi=0$, a holomorphic section near infinity belongs to filtration level $d$ if its norm is $O(\rho^{d+\epsilon})$ for every $\epsilon>0$. We say that a generator has \emph{growth exponent} $d$ if its norm is comparable to $\rho^d$. The GCK conditions at infinity require $|\phi|=O(\log\rho)$ and $|F_\nabla|\to0$.

\begin{lemma}\label{lem:source-boundary}
Among GCK monopoles with the prescribed determinant and Dirac types, the classes in $\cM$ are precisely those with scattering eigenvalues
\[
 w_i=e^{v_i+ib_i}x^{\ell_i}(1+\mu_i/x+O(x^{-2}))
\]
and filtration jumps $-A_i\bmod\Z$ on the respective eigenline bundles at $\chi=0$. For a generator $\mathfrak e_i(x,0)$ of growth exponent $d_i=-A_i$, the periodic frame vector
\begin{equation}\label{eq:periodic}
 \mathfrak e_i(x,\chi)=e^{-L_i(x)\chi} U(x,\chi)\mathfrak e_i(x,0),\qquad
 L_i=(2\pi)^{-1}\log w_i
\end{equation}
and the corresponding dual frame vector have norms comparable to $\rho^{d_i}$ and $\rho^{-d_i}$, respectively, uniformly in $\chi$. The relative orthogonality error and all its covariant derivatives decay faster than any inverse power of $\rho$. In a unitary frame at infinity the monopole differs from~\eqref{eq:endmodel} by $O(\rho^{-2})$ with first covariant derivatives $O(\rho^{-3})$.
\end{lemma}

\begin{proof}
We first check the determinant. In our conventions the Dirac line bundle of a positive singularity is dual to the line bundle with connection form and skew-Hermitian Higgs field in~\cite[Lemmas~3.6--3.7]{Foscolo}. The scattering function is a constant multiple of $x-x^{(j)}$ since it is holomorphic and the logarithm of its modulus is the circle integral of the periodic Green function. The connection restricts to a flat connection on the opposite section $\chi=2\pi\theta_j+\pi$. Integrating the flux on a large torus from this section to $\chi=0$ accounts for the half-period shift in the limiting angular holonomy $\exp(2\pi i(\theta_j+1/2))$. Products and duals of the Dirac line bundles, together with a constant mass and circle term, give the determinant line bundle. We use the normalized argument $(2\pi)^{-1}\arg h\in\R/\Z$ of a limiting angular holonomy $h$. Comparing these arguments and the dipole coefficients, we obtain
\[
 A_1+A_2\equiv\sum_j e_j(\theta_j+1/2)\pmod\Z,\qquad
 \mu_1+\mu_2=-\sum_j e_j x^{(j)} .
\]
In suitable frames at infinity the determinant model differs from the fixed determinant by $O(\rho^{-2})$ with first derivatives $O(\rho^{-3})$. This follows from the expansion of $\log(x-x^{(j)})$ through the dipole term and the exponentially small nonconstant modes in~\cite[Lemmas~3.4, 3.6]{Foscolo}.

We next verify the GCK conditions for every weighted solution. Away from the singularities, rescaling a small ball to unit radius makes the $W^{1,2}$ norm of the connection coefficients arbitrarily small by local $L^6$ control and square integrability of their derivatives. At the trivial connection the Coulomb gauge equation linearizes to the invertible Dirichlet Laplacian, so the implicit function theorem gives a local $W^{2,2}$ Coulomb gauge. On smaller balls the first-order elliptic system yields $W^{1,3}$ regularity, then $W^{1,p}$ for every finite $p$ and finally smoothness. The ensuing estimates on norms and parallel transport are gauge invariant.

Near a singularity,~\eqref{eq:weight} implies $\int_{\rho_{\mathrm D}\asymp r_0}|\Xi|^2=O(r_0^{1+2\delta})$, while the squared norm of the model Higgs field integrates to $O(r_0)$ on the same annulus. Applying the mean value inequality to $\Delta|\phi|^2=2|\nabla\phi|^2$ on balls of radius $\rho_{\mathrm D}/3$, we obtain $|\phi|=O(\rho_{\mathrm D}^{-1})$. The singularity is therefore of Dirac type by~\cite[Theorem~2.3.6]{Mochizuki}. An equivariant radial gauge on the smooth Hopf lift gives an $O(1)$ error relative to the Dirac pair, as in~\cite[Lemma~5.7]{Foscolo}. If the weights differed from the prescribed ones, some ordered Higgs eigenvalue would differ from the corresponding model eigenvalue by at least $c/r_0$ on the annulus for some $c>0$. This would contradict the integral bound on $|\Xi|^2$.

At infinity the mean value inequality on unit balls gives $|\phi|=O(\log\rho)$. Expanding $\nabla\phi$ about the background, we find $\|\nabla\phi\|_{L^2(B_1)}\to0$ by the weighted derivative and commutator bounds in~\eqref{eq:weight}, using Kato's inequality and the Sobolev inequality on the unit ball for the quadratic term. The curvature norm $b_{\mathrm{curv}}$ of the translation-invariant instanton with fourth component $-i\phi$ is a constant multiple of $|\nabla\phi|$ and is independent of the fourth coordinate. Applying the Yang--Mills curvature equation and Kato's inequality to $(b_{\mathrm{curv}}^2+\varepsilon^2)^{1/2}$ and letting $\varepsilon\downarrow0$, we obtain $-\Delta b_{\mathrm{curv}}\le C b_{\mathrm{curv}}^2$ weakly on the three-dimensional balls. Since the potential $C b_{\mathrm{curv}}$ belongs to $L^2$ and $2>3/2$, Moser iteration yields
\[
 \sup_{B_{1/2}}b_{\mathrm{curv}}\le C'\|b_{\mathrm{curv}}\|_{L^2(B_1)} .
\]
The constant $C'$ depends only on an upper bound for the $L^2(B_1)$ norm of the potential $C b_{\mathrm{curv}}$. This norm tends to zero as the center of the unit ball recedes to infinity, so $C'$ is uniform on the end and $|F_\nabla|\to0$.

To recover the scattering eigenvalues, we compare traces along a sequence of points tending to infinity. The scattering matrix is meromorphic at infinity by~\cite[Proposition~7.2.1, Theorem~7.3.1, Proposition~7.3.5 and Corollary~9.1.4]{Mochizuki}. Averaging $|\Xi|^2$ over $R<\rho<2R$, we can choose $x_R$ in each large annulus with $\|\Xi(x_R,\cdot)\|_{L^1_\chi}=O(R^{-1-\delta})$. For the diagonal model the propagator on a forward interval of length $h\le2\pi$ has norm at most $\exp(h\Rea L_{1}^{\mathrm c})$ up to a factor $1+O(\rho^{-2})$. Variation of constants on the full circle bounds the difference between the actual and model scattering traces at $x_R$ by $O(R^{\ell_1-1-\delta})$. Since the trace is meromorphic at infinity, this estimate fixes the coefficients of $x^{\ell_1}$ and $x^{\ell_1-1}$ in its Laurent expansion. With $\tau_V=\tr V$ and $\Delta_V=\det V$, the leading root is
\[
 w_1=\tau_V-\frac{\Delta_V}{\tau_V}
                +O\big(\Delta_V^2/\tau_V^3\big).
\]
Only for $\ell_1-\ell_2=1$ does $\Delta_V/\tau_V$ affect the dipole. Its leading term $e^{v_2+ib_2}x^{\ell_2}$, fixed by the determinant, then cancels the contribution of the subleading eigenvalue to $\tau_V$. This proves the expansion for $w_1$. The expansion for $w_2=\Delta_V/w_1$ follows from the formula for $\mu_1+\mu_2$. At each finite projection, the product of the elementary matrices in circular order bounds the pole order of the trace by the number of negative modifications there. Hence $a_*A(x)\tr V$ is a monic quadratic.

We next determine the growth of eigenvectors for any GCK monopole with these eigenvalue expansions, leaving the filtration jumps unspecified. The good formal filtration splits at infinity according to the distinct slopes~\cite[Definition~1.5.6 and Lemma~9.5.14]{Mochizuki}. In a basis of any lattice of this filtration, the convergent meromorphic projectors have no negative powers of $1/x$ in their Laurent expansions and hence preserve the analytic lattice. Transport by $T$ extends both summands over the end. The curvature tends to zero, and the meromorphic eigenvalues have orders and leading coefficients satisfying Conditions~6.2.1 and~6.2.2 of~\cite{Mochizuki} even when $\ell_2=0$. For $D_0$, for example, the two pairs of orders and leading coefficients are $(-2,a)$ and $(2,a^{-1})$, with relative errors $O(\rho^{-2})$.

By~\cite[Theorem~6.2.4 and Corollaries~6.2.6--6.2.7]{Mochizuki}, the metric, connection and Higgs field differ from those of the orthogonal direct sum by $O(\exp(-c\rho\log\rho))$ with all covariant derivatives, the metric error being measured relative to that sum. For meromorphic generators in~\eqref{eq:periodic} the functions $f_i=\log|\mathfrak e_i|^2$ are single-valued, since changing the logarithm multiplies the frame by a unitary factor. At $\chi=0$ the filtration bounds the norms of the two generators by powers of $\rho$. Their exterior product has finite order in the determinant line bundle, so the reciprocal of its norm in the fixed determinant metric is also polynomially bounded. The dual frame therefore has at most polynomial growth. Since $|\phi|+|\Rea L_i|=O(\log\rho)$, transport in~\eqref{eq:periodic} preserves polynomial bounds in both directions over a period. In particular $f_i=O(\log\rho)$ uniformly in $\chi$.

By the equations $\nabla_{\bar x}\mathfrak e_i=0$ and $T\mathfrak e_i=-L_i\mathfrak e_i$, the connection and Hermitian Higgs field on each summand in the associated unitary frame are
\[
 \dd+\tfrac12(\partial_\C f_i-\dbar_\C f_i)
       -i\Ima L_i\,\dd\chi,\qquad
 \Rea L_i+\tfrac12\partial_\chi f_i .
\]
The $12$ component of the curvature of the summand is $i\Delta_\C f_i/2$, where $\Delta_\C=\partial_1^2+\partial_2^2$. The Bogomolny equation therefore implies $(\Delta_\C+\partial_\chi^2)f_i=O(\exp(-c\rho\log\rho))$ with derivatives. After an interior cutoff, the growth bound ensures that each Fourier mode in $\chi$ is tempered. For frequency $k\ne0$ we invert $-\Delta_\C+k^2$ by convolution with
\[
  K_k(y')=\int_0^\infty e^{-k^2 l-|y'|^2/(4l)}\,\frac{\dd l}{4\pi l}.
\]
For $0<\epsilon<1/2$, the inequality $\epsilon|y'|\le |y'|^2/(8l)+2\epsilon^2l$ implies $\|e^{\epsilon|y'|}K_k\|_1\le C_\epsilon/k^2$. The Fourier coefficients of the right-hand side and their planar derivatives decay rapidly in $k$ with this exponential weight, so the nonconstant modes and their derivatives sum to $O(e^{-\epsilon\rho})$.

For the circle average we change coordinates to~$1/x$. Multiplying the right-hand side of its equation by~$|x|^4$ gives a function that extends smoothly across~$1/x=0$ with value zero. Subtracting a smooth Poisson solution leaves a harmonic function of at most logarithmic growth, so
\[
 f_i=2d_i\log\rho+H_i(1/x)+O(e^{-\epsilon\rho})
\]
with $H_i$ smooth and the same exponential bound on derivatives of the last term. Thus $|\mathfrak e_i|\asymp\rho^{d_i}$, so $d_i$ is the growth exponent of the generator. The dual estimate follows from asymptotic orthogonality. Accounting for the transition of~\eqref{eq:periodic} after one turn in $\arg x$, we obtain limiting angular holonomy $\exp(-2\pi i d_i-i\ell_i\chi)$ on the $i$th summand. The exponentially small error in the connection contributes $o(1)$ to transport around a circle of length $2\pi\rho$.

For a weighted solution, comparison with the model holonomy determines the filtration jumps in order of decreasing magnetic charge. Take $\chi_R\to0$ and $\rho_R\in[R,2R]$ with
\[
 \rho_R\int_{|x|=\rho_R,\ \chi=\chi_R}|\Xi|^2\,\dd l=o(1).
\]
These radii and angles exist by averaging over $|\chi|<R^{-\delta}$ and the radial interval. By Cauchy--Schwarz the unitary angular transports differ by $o(1)$, and we can choose a basepoint on each circle where the Higgs perturbation tends to zero. Since the separation of the two eigenvalues of $\phi$ grows like a positive multiple of $\log R$, the ordered eigenprojections of $\phi$ at this point approach both the model projections and those of the asymptotically orthogonal splitting. Taking the trace of the holonomy against each projection gives $d_i\equiv-A_i\pmod{\Z}$.

Conversely, given these jumps, we can arrange $d_i=-A_i$ by multiplying the generators by integer powers of $x$. The first two planar derivatives of $H_i(1/x)$ are $O(\rho^{-2})$ and $O(\rho^{-3})$, respectively, and the branches of the logarithms can be chosen so that $L_i-L_{i}^{\mathrm c}=O(\rho^{-2})$ is holomorphic at infinity. The off-diagonal errors decay rapidly, so even after orthonormalization the fields differ from~\eqref{eq:endmodel} by $O(\rho^{-2})$ with first covariant derivatives $O(\rho^{-3})$. To match the fixed determinant we adjust one frame vector by a unitary factor. Its logarithmic derivative is the difference of the determinant connections and satisfies the same bounds. In type $D_0$ both jumps are integers, so the generators at filtration level zero and their duals are uniformly bounded. The angular holonomy at $\chi=0$ has limiting trace two. The parallel quaternionic structure of the $\SU(2)$ bundle completes any local unit-norm section of the leading summand to a determinant-one unitary frame.

It remains to verify~\eqref{eq:weight} near the Dirac singularities. The equivariant radial gauge gives an $O(1)$ error with covariant derivative $O(\rho_{\mathrm D}^{-1})$. To see the derivative bound on $\rho_{\mathrm D}\asymp r_0$, pull back the lifted connection under dilation by $\sqrt{r_0}$. In radial gauge its rescaled coefficients are $O(r_0)$ in every $C^k$ norm on the unit annulus. Descending to the base and undoing the dilation yields the derivative bound and hence~\eqref{eq:weight}. The determinant-preserving identifications at the boundary extend over the compact core since $\pi_j(\SU(2))=0$ for $0\le j\le2$.
\end{proof}

\begin{lemma}\label{lem:lift-and-wall}
Every adjoint gauge transformation that preserves the affine boundary conditions lifts to a determinant-one gauge transformation, uniquely up to sign. Every monopole with admissible data is irreducible.
\end{lemma}

\begin{proof}
Removing finitely many points leaves the fundamental group of $\C\times S^1$ unchanged. If an adjoint gauge transformation failed to lift to $\SU(2)$, a lift along one circuit of $\{x\}\times S^1$ for $|x|$ large would end at the negative of its initial value, reversing the sign of the trace of the model transport. This trace has leading term $e^{v_1+ib_1}x^{\ell_1}$. If the transformed model satisfies~\eqref{eq:weight}, the averaging argument of Lemma~\ref{lem:source-boundary} bounds the change in trace by $O(R^{\ell_1-1-\delta})$ along a sequence $x_R$, excluding a sign change.

A unitary isomorphism between solutions with the same determinant connection has constant determinant, which we can normalize to $1$ by multiplying the isomorphism by a scalar of modulus $1$. Its gauge derivative at the background is a sum of products of the bounded isomorphism with the two perturbations. A further derivative or commutator with the background introduces their weighted derivatives or quadratic products. At infinity the product estimate in Section~\ref{sec:spaces} applies. Near a singularity let $m_{r_0}(\Xi)$ be the sum of the norms in the second row of~\eqref{eq:weight} on $\mathcal A_{r_0}=\{r_0<\rho_{\mathrm D}<2r_0\}$. Rescaling to unit radius and applying Kato's inequality, Sobolev embedding and H\"older's inequality, we obtain
\[
 \|\Xi\|_{L^4(\mathcal A_{r_0})}\le Cr_0^{-1/4+\delta}m_{r_0}(\Xi),\qquad
 \|\rho_{\mathrm D}^{1/2-\delta}|\Xi_1||\Xi_2|\|_{L^2(\mathcal A_{r_0})}
 \le Cr_0^\delta m_{r_0}(\Xi_1)m_{r_0}(\Xi_2),
\]
as in~\cite[Lemmas~5.18 and 6.10]{Foscolo}. Summing over dyadic annuli controls the quadratic terms.

More generally, suppose $\Xi_g=c^g-c$ lies in the perturbation space for the background $c$. The additional terms in the derivative and Higgs commutator of $g^{-1}\Xi g$ are bounded by $C|\Xi_g||\Xi|$. The preceding estimates bound their weighted norms on each annulus by the product of the two local perturbation norms times $CR^{-\delta}$ or $Cr_0^\delta$. Hence $g$ preserves the affine space, as does $g^{-1}$ since $c^{g^{-1}}-c=-g\Xi_g g^{-1}$. Thus the adjoint representation identifies our gauge group modulo $\{\pm\Id\}$ with the group in~\cite[Definition~7.1(iii)]{Foscolo}.

To prove irreducibility, we tensor the monopole by the positive Dirac line bundles at the negative singularities, making all modifications positive. In a parallel splitting the leading summand would then have charge two and each singularity would contribute one unit to precisely one summand. By the flux formula the leading summand must carry two distinct labels, which is impossible for $n=0,1$. For $n=2,3$ the leading summand has dipole $\mu_1-\sum_{e_j=-1} x^{(j)}=-\epsilon_3J_*$. Its limiting angular holonomy at $\chi=0$ has normalized argument $A_1+\sum_{e_j=-1}(\theta_j+1/2)$ modulo $\Z$.

An abelian monopole carrying these two singularities agrees with the tensor product of the corresponding positive Dirac monopoles up to a constant Higgs field and a flat circle connection. Subtracting the two Dirac potentials leaves a harmonic scalar with removable point singularities and at most logarithmic growth, hence a constant by the interior gradient estimate on the universal cover. The remaining connection is therefore flat. Comparing the dipoles and limiting angular holonomies, we find that the two points would have sum $(\epsilon_3J_*,H_{\mathrm{ctr}})$ in $\C\times\R/\Z$, contrary to~\eqref{eq:excluded}.
\end{proof}

By the expansion in Lemma~\ref{lem:source-boundary}, the coefficient of $x$ in $a_*A\tr V$ is $\mu_1-\sum_{e_j=-1}x^{(j)}+\epsilon_3J_*$. The last term comes from the subleading scattering root, which has order zero in type $D_3$. The linear coefficient vanishes by~\eqref{eq:dipoles}, so with the prescribed determinant we have
\begin{equation}\label{eq:trace}
 \tr V=\frac{x^2+B_*}{a_*A},\qquad
 \det V=\frac{c_* C}{a_* A},\qquad
 -a_* A\det(w\Id-V)=F(x,w).
\end{equation}
Conversely, these equations imply~\eqref{eq:dipoles} by comparison of coefficients.

\subsection{Scattering data with positive modifications}
Choose $\sigma_0\in\R$ so that the reference section $\chi=2\pi\sigma_0$ is disjoint from the singularities. The normalized angles measured from this section and the corresponding center are
\[
  \tilde\theta_j\in(0,1),\qquad
  \tilde\theta_j\equiv\theta_j-\sigma_0\pmod\Z,\qquad
  \widetilde H_{\mathrm{ctr}}\equiv H_{\mathrm{ctr}}-2\sigma_0\pmod\Z .
\]
By the frame transition in~\eqref{eq:endmodel}, the normalized arguments of the limiting angular holonomies on this section are $A_i-\ell_i\sigma_0$ modulo $\Z$. The center shifts by $-2\sigma_0$ because the leading charge after the twist below is two. On each circle disjoint from the singularities, the scattering operator based at~$\chi=2\pi\sigma_0$ is~$V_{\sigma_0}=U(x,2\pi\sigma_0)V(x)U(x,2\pi\sigma_0)^{-1}$. By~\eqref{eq:periodic}, transport from $0$ to $2\pi\sigma_0$ in the lifted circle coordinate changes the growth exponent of the $i$th generator from $d_i$ to $d_i+\ell_i\sigma_0$.

For the rest of the paper let~$P(x)=A(x)C(x)=\prod_j(x-x^{(j)})$. The twist in the following lemma makes all modifications positive and puts every projection, with its multiplicity, in the constant term of a single quadratic in~$W$.

\begin{lemma}\label{lem:positive}
We twist the monopole by the abelian monopole with scattering function $a_*A$ and one positive charge at each original negative singularity. The resulting scattering data consist of rank-one torsion-free sheaves $\mathcal L$ on
\begin{equation}\label{eq:positive}
 \mathcal Y_{B_*}=\{W^2-(x^2+B_*)W+J_*P(x)=0\}
 \subset \operatorname{Tot}\cO_{\PP^1_x}(2)
\end{equation}
with prescribed filtration levels at the two points over infinity and flags at the roots of $P$. For the projection $p_x\colon \mathcal Y_{B_*}\to\PP^1_x$, the direct image $E=p_{x*}\mathcal L$ carries the action of $W$ by spectral multiplication, with torsion quotient $\mathcal Q(E)=E/WE$ on $\C_x$. At each root $x_0$ of $P$ of multiplicity $m$, the stalk $\mathcal Q(E)_{x_0}$ has length $m$ and carries a full flag
\[
 0=F_0\subset F_1\subset\cdots\subset F_m=\mathcal Q(E)_{x_0},\qquad
 \dim F_i=i,\qquad (x-x_0)F_i\subset F_{i-1}.
\]
The steps correspond to the singularities over $x_0$ in increasing order of $\tilde\theta_j$. On the two branches at infinity, ordered by $(\ell_1^\sharp,\ell_2^\sharp)=(2,n-2)$, the generators of the chosen extension have growth exponents $d_i^\sharp$. For a saturated invariant subbundle $K\subset E$, including $E$ itself, the degree in the monopole correspondence is
\begin{equation}\label{eq:degree-positive}
 D(K)=\deg K-\sum_i(d_i^\sharp+\ell_i^\sharp/2)r_i(K)
     +\sum_j (1-\tilde\theta_j)\dim\operatorname{gr}_j\mathcal Q(K),
\end{equation}
where $r_i(K)$ is the generic rank along branch $i$ and~$\operatorname{gr}_j\mathcal Q(K)$ is the successive quotient at label $j$ for the flag on~$\mathcal Q(K)=K/WK$ over~$\C_x$ induced by intersection. The total degree is $D(E)=0$. Stability requires $D(K)<0$ for every proper nonzero saturated invariant subbundle, and semistability allows equality. For admissible data, semistability implies stability.
\end{lemma}

\begin{proof}
Tensoring as in~\cite[Definitions~1.5.4, 1.5.6 and Proposition~4.1.16]{Mochizuki} multiplies the successive lattices by those of the line bundle. At a negative Dirac singularity the elementary divisors $(-1,0)$ become $(0,1)$. Hence over each point of $\C_x$ the lattices increase from $E$ to $W^{-1}E$ with successive quotients of length one. The resulting operator~$W=a_*A V_{\sigma_0}$ has characteristic equation~\eqref{eq:positive}. To construct the twisting line bundle, we take the rank-one difference module with operator $a_*A$ and elementary lattices at its zeros, choosing the filtration level at infinity to make the degree zero. Tensoring by the dual line bundle recovers the original data and the order of the modifications. Since the twist shifts all slopes on each circle section by the same amount, the averaging formula~\cite[(15), Lemma~4.1.8 and (124)]{Mochizuki} shows that the twist preserves stability.

On the affine line $\C_x$ the operator $W$ is regular since $E\subset W^{-1}E$. Multiplication by $W$ carries the intermediate lattices modulo $E$ to the flags in $\mathcal Q(E)$, from which we recover all the lattices by taking inverse images. In the coordinate $1/x$, the characteristic equation for $W/x^2$ has roots $1,0$ at infinity. The good filtration splits there, so multiplication by $W$ gives a morphism $E\to E(2)$. Conversely, the eigenprojectors of $W/x^2$ preserve the extension near infinity, so the growth exponents of the generators on the two branches determine the good filtration.

The algebra of the finite double cover, isomorphic to $\cO\oplus\cO(-2)$ as a module, acts on $E$ through the twisted endomorphism $W$ subject to~\eqref{eq:positive}. The characteristic roots are generically distinct, so the corresponding sheaf has rank one on each component, and local freeness over the base excludes torsion on the curve. Conversely, every rank-one torsion-free sheaf has locally free direct image with the same characteristic polynomial. In particular $\deg E=\chi(\mathcal L)-2$. On $\PP^1$ this degree determines the determinant line bundle. Its operator and elementary jumps are fixed, as is the growth exponent of a local generator at infinity. Any two determinant identifications differ by a nonzero scalar, whose square root acts on $E$.

Intersecting a rational invariant subspace with $E$ defines a saturated subbundle $K$. Since $W$ is injective on the torsion-free quotient, $WE\cap K=WK$ on $\C_x$. Thus the flag on the subobject is induced by intersection and the flag on the quotient by taking images. On branch $i$, the exponent $\omega$ for which $x^\omega W$ has an invertible leading term is $-\ell_i^\sharp$, contributing $-\ell_i^\sharp/2$ per rank in the convention of~\cite[(7), (9), (11) and Definition~1.5.8]{Mochizuki}. The filtered degree of the initial lattice is $\deg K-\sum_i d_i^\sharp r_i(K)$. At the singularities the successive relative lengths are $\dim\operatorname{gr}_j\mathcal Q(K)$, with coefficients $1-\tilde\theta_j$ in the degree. Together these contributions yield~\eqref{eq:degree-positive}. The condition $D(E)=0$ required by~\cite[Corollary~9.1.4]{Mochizuki} determines the integer degree of the extension. The formula is additive for invariant subbundles and their locally free quotients.

If $D(K)=0$ for an invariant line subbundle, both eigenvalues are polynomials in $x$. The leading eigenvalue is a monic quadratic and acts on either the subbundle or its quotient. Its two zeros, counted with multiplicity, correspond to two distinct steps $i,j$ of the flags in the torsion quotient, which is impossible for $n=0,1$. For $n=2,3$ the other eigenvalue is $J_*$ times the complementary monic polynomial. Comparing the coefficient of $x$ in the trace gives $x^{(i)}+x^{(j)}=\epsilon_3J_*$. By additivity the line bundle carrying the leading eigenvalue has $D=0$ in either case, so~\eqref{eq:degree-positive} implies $\tilde\theta_i+\tilde\theta_j\equiv-d_1^\sharp\pmod\Z$. By the angular holonomy calculation after tensoring, the prescribed growth exponent on the leading branch satisfies $-d_1^\sharp\equiv\widetilde H_{\mathrm{ctr}}\pmod\Z$. We conclude that $\theta_i+\theta_j\equiv H_{\mathrm{ctr}}\equiv0\pmod\Z$. Together with the sum of the projections this contradicts~\eqref{eq:excluded}.
\end{proof}

Solving $D(E)=0$ in~\eqref{eq:degree-positive} gives $\deg E=\sum_i d_i^\sharp-n/2+\sum_j\tilde\theta_j$, an integer by the calculation of the determinant holonomy in Lemma~\ref{lem:source-boundary}. By~\cite[Theorem~9.1.2 and Corollary~9.1.4]{Mochizuki}, the stable objects of degree zero in Lemma~\ref{lem:positive} correspond bijectively to the monopoles of $\cM$. The comparison at infinity and the lifting of gauge transformations ensure that this is the unframed quotient of Section~\ref{sec:spaces}.

\begin{corollary}\label{cor:scattering}
In type $D_0$, for every $B\in\C$ the scattering data define a bijection between the monopoles in $\cM$ over $B_*=B/a$ and the compactified Jacobian $\cpic^{\,2}(\Sigma_B)$ of rank-one torsion-free sheaves of degree two. The spectral sheaf $L$ is the cokernel of $V-w$ on the affine curve, with the level-zero extension at $P_0,P_\infty$.
\end{corollary}

\begin{proof}
In type $D_0$ there are no flags, and we take $\sigma_0=0$. The scalar twist has constant scattering function $1/a$ and growth exponent zero, so $W=w/a$. The two curves in~\eqref{eq:curve} and~\eqref{eq:positive} agree under this change of variable on the affine chart, and the isomorphism extends at infinity by regularity of the two branches. Since $\Sigma_B$ is integral even for $B=\pm2$, as shown after~\eqref{eq:ends}, the scattering data are stable for all $B$.

By Lemma~\ref{lem:source-boundary}, both generators of the extension at filtration level zero have growth exponent zero. Since $\ell_1^\sharp+\ell_2^\sharp=0$,~\eqref{eq:degree-positive} becomes $\deg E=0$, or $\deg L=2$ by equality of Euler characteristics. This agrees with the filtration at $\chi=0$ and the spectral description for a fixed characteristic polynomial in~\cite[Section~4.1.4.2, (123), Proposition~9.5.4, Lemma~9.5.10 and Proposition~9.5.13]{Mochizuki}. On the affine chart the spectral algebra acts on the slice bundle by $w\mapsto V$. Reduction modulo $V-w$ recovers this module even over the local ring at a node. Conversely, every rank-one torsion-free sheaf of degree two has filtered direct image of degree zero with the prescribed filtration levels and hence determines a monopole. In particular $\cO(P_0+P_\infty)$ gives a point in every fiber.
\end{proof}

\begin{remark}\label{rem:half}
By~\eqref{eq:periodic}, moving the scattering section by $\pi$ in type $D_0$ changes the growth exponents of the transported generators at $P_\infty$ and $P_0$ by $1$ and $-1$, respectively. Returning to filtration level zero tensors $L$ by $\cO(P_0-P_\infty)$. The square of this line bundle is trivial since $\operatorname{div}(w)=2P_0-2P_\infty$. On a smooth fiber the half-period translation acts nontrivially, since a function with divisor $P_0-P_\infty$ would have degree one on a genus-one curve.
\end{remark}

\begin{definition}\label{def:ordinary}
The open set $\mathcal B^\circ\subset\mathcal B$ consists of the values of $B_*$ for which the quartic $(x^2+B_*)^2-4J_*P(x)$ has four distinct zeros and $B_*\ne-(x^{(j)})^2$ for every label $j$. We use the same notation in the corresponding base coordinates $u$ and, for $D_0$, $B$.
\end{definition}
The complement of $\mathcal B^\circ$ is finite. A repeated root satisfies $4x^2P=J_*(P')^2$, a nontrivial equation since $n+2>2n-2$, and each such $x$ determines only finitely many $B_*$. The exclusions at the marked projections may also remove values for which the quartic has simple roots.

For $B_*\in\mathcal B^\circ$ the curve $\mathcal Y_{B_*}$ is a smooth connected double cover of genus one. The substitution $W=a_*A w$ relates it birationally to the closure of $F=0$ in $\PP^1_x\times\PP^1_w$. The second condition of Definition~\ref{def:ordinary} excludes vertical components over $\C_x$, and the leading terms in~\eqref{eq:F} exclude them over infinity. The closure is therefore integral of bidegree $(2,2)$ and arithmetic genus one. The Hitchin spectral curve in $\Omega^1_{\PP^1}(D_H)\simeq\cO(2)$ is also integral of arithmetic genus one, with the same function field by the formula for $\lambda$. Since the normalization of each curve already has genus one, both are smooth and isomorphic to $\mathcal Y_{B_*}$. Every line bundle of the required degree on $\mathcal Y_{B_*}$ is stable by integrality, and the stalks of $\mathcal Q(E)$ are cyclic with unique flags. In particular $\cM$ is nonempty.

\subsection{Dependence on scattering data}
\begin{lemma}\label{lem:family-source}
For a holomorphic family of stable filtered scattering data over a complex manifold with $\mathfrak p$ fixed, the associated monopoles admit smooth local lifts to the affine configuration space in Coulomb gauge relative to the central solution. The induced map to $(\cM,I_3)$ is holomorphic. For positive modifications it suffices to specify a holomorphic family of rank-two bundles on $\PP^1_x$ with operator $W$ and flags in $\mathcal Q(E)$ as in Lemma~\ref{lem:positive}. The steps of each flag must be subbundles over the parameter space, and the successive quotients must be line bundles on the sections $x=x^{(j)}$ in the prescribed order.
\end{lemma}

\begin{proof}
Starting from a reference section disjoint from the singularities, we recover the lattices between $E$ and $W^{-1}E$ on $\C_x$ by taking inverse images of the flags under multiplication by $W$. Each downward elementary modification in the family is locally free. Indeed, in suitable holomorphic frames the kernel of a surjection from a rank-two bundle to a line bundle on $x=x^{(j)}$ has local basis $((x-x^{(j)})e_1,e_2)$. The same construction applies successively when several projections coincide.

Tensoring by the inverse of the fixed abelian monopole recovers the bundles on the circle sections with successive meromorphic identifications of the prescribed types and the final identification at the reference section. We pull the bundles back with trivial transport along arcs disjoint from the singularities and glue near each singularity away from $x=x^{(j)}$. This defines commuting operators $(\nabla_{\bar x},T)$ on the punctured manifold. In suitable holomorphic frames before and after the singularity, the identification takes the form $\diag((x-x^{(j)})^{e_j},1)$. Indeed, either the identification or its inverse is holomorphic with a nonvanishing entry at $x^{(j)}$ and determinant equal to $x-x^{(j)}$ times a holomorphic unit. The construction uses disjoint balls in $\C\times S^1$, so the frames at the two ends of each intervening arc can be chosen independently.

The determinant is constant as a family of filtered line bundles with scattering automorphisms, up to tensoring by a line bundle from the parameter space. On the reference section the determinant line bundle has fixed degree on $\PP^1$. After shrinking the parameter space, we obtain a holomorphic identification by pushing forward the relative Hom line bundle from the central determinant and applying the evaluation map. Since the determinant scattering function and all elementary determinant factors are fixed, the identification extends over the arcs and the modifications. In the local diagonal forms at each singularity, the two charts have the same determinant discrepancy, a holomorphic unit at $x^{(j)}$. Correcting the unchanged summand by this unit gives determinant-preserving identifications with the central mini-holomorphic bundle on all these balls, equal to the identity at the central parameter.

Choose local coordinates $\mathbf t$ on the parameter space centered at $0$. By~\cite[Theorem~9.1.2 and Corollary~9.1.4]{Mochizuki}, there is a monopole at $\mathbf t=0$ whose commuting operators represent the central scattering data. Near infinity the distinct limiting eigenvalues $1,0$ of $x^{-2}W$ allow us to choose eigenframes in the fixed lattices holomorphically in $1/x$ and $\mathbf t$ across $1/x=0$. After undoing the abelian twist, we normalize their exterior product by the fixed determinant identification. The periodic frames in~\eqref{eq:periodic} at $\mathbf t$ and $0$ have identical transitions, and choosing the logarithms continuously from $\mathbf t=0$ ensures that $\sum_i L_i(\mathbf t)=\sum_i L_i(0)$. Matching these frames preserves the determinant and leaves $\nabla_{\bar x}$ unchanged. The difference of the circle operators is
\[
 -\sum_i\big(L_i(\mathbf t)-L_i(0)\big)\Pi_i ,
\]
where the projections $\Pi_i$ onto the scattering summands at $\mathbf t=0$ are parallel for the direct sum connection. The coefficients are independent of $\chi$ and holomorphic in $1/x$ and $\mathbf t$. They vanish to order at least two at $1/x=0$ since the leading constants and dipoles are fixed by Lemma~\ref{lem:source-boundary}. Their planar derivatives are $O(\rho^{-3})$, and these estimates persist under parameter differentiation on smaller neighborhoods.

On the compact core a partition of unity yields a smooth connection in the parameter directions inducing the prescribed determinant connection and agreeing with the product connection in the chosen identifications near each end. Parallel transport along parameter segments extends the identifications to the whole bundle. On each planar slice we take the Chern connection determined by $\nabla_{\bar x}$ and the Hermitian metric of the central solution on this fixed bundle. In a unitary frame the skew-Hermitian and Hermitian parts of the zeroth-order coefficient of $T$ determine the circle connection and $-\phi$, respectively. The resulting pair $\mathfrak c(\mathbf t)$ has the fixed determinant, satisfies the complex equation and agrees with $\mathfrak c(0)$ near every singularity.

In the unitary frame at infinity of Lemma~\ref{lem:source-boundary} the $\Pi_i$ agree with the diagonal projections up to errors that decay rapidly with all covariant derivatives. Hence $\mathfrak c(\mathbf t)-\mathfrak c(0)$ and its parameter derivatives are $O(\rho^{-2})$ with covariant derivatives $O(\rho^{-3})$. Their commutators with the model Higgs field decay rapidly. These estimates with respect to the central harmonic metric imply smooth dependence in the perturbation space $W^{1,2}_{\boldsymbol\delta-1}$ of~\cite[Definition~7.1]{Foscolo}.

Let $\upsilon,f$ be trace-free Hermitian endomorphisms in the extended gauge domain $\widetilde W^{2,2}_{\boldsymbol\delta}$. We conjugate the commuting operators by $g=e^\upsilon e^{-if}$, acting as $Q\mapsto g^{-1}Qg$, and write $\mathfrak c(\mathbf t,g)$ for the fields reconstructed with the fixed metric. The map
\[
 (\mathbf t,\upsilon,f)\longmapsto
 \big(iF_{\nabla,12}-\nabla_\chi\phi,\
       d_{1,0}^*(\mathfrak c(\mathbf t,g)-\mathfrak c(0))\big)
\]
with first component evaluated at $\mathfrak c(\mathbf t,g)$ is smooth into two copies of $L^2_{\boldsymbol\delta-2}$. The first commutator of a complex operator with a generator is in the variation space, and the subsequent products obey the complexified estimates of~\cite[Lemmas~5.18 and 6.10]{Foscolo}. The exponential series and all its parameter derivatives converge on bounded sets. At the central solution the unitary gauge generator $-if$ acts infinitesimally by $d_{1,0}f=(\nabla f,-i[\phi,f])$, and the Hermitian generator $\upsilon$ acts by $I_3 d_{1,0}\upsilon$. The derivative of the real equation vanishes in the unitary direction and equals $\sum_j\nabla_j^2\upsilon-[\phi,[\phi,\upsilon]]$ in the Hermitian direction. The derivative of the map in $(\upsilon,f)$ is therefore lower triangular with diagonal entries $-d_{1,0}^*d_{1,0}$ and $d_{1,0}^*d_{1,0}$. By irreducibility and~\cite[Lemma~2.8 and Proposition~7.5]{Foscolo}, both are isomorphisms onto $L^2_{\boldsymbol\delta-2}$ on the extended gauge domain used in the proof of that proposition, with independent cutoff diagonal generators at the singularities and at infinity.

The implicit function theorem now produces a smooth family in the Coulomb slice, and ellipticity in this gauge ensures regularity away from the singularities. The resulting gauges are bounded with bounded inverses by~\cite[Lemmas~5.16 and 6.10]{Foscolo}, so the filtration at infinity is unchanged. On circle sections disjoint from the singularities, the complex gauges intertwine the meromorphic transports. The identities of holomorphic bundle maps away from the projected points extend meromorphically across them, so the gauges also intertwine the ordered elementary modifications. Since the weighted solutions have Dirac singularities by Lemma~\ref{lem:source-boundary}, uniqueness in the correspondence shows that they represent the prescribed monopoles.

Finally, in local holomorphic frames the logarithmic derivatives of the identifying matrices in antiholomorphic parameter directions generate the infinitesimal complex gauge variation of $(\nabla_{\bar x},T)$. The generators agree on overlaps because the transitions are holomorphic in $\mathbf t$. They vanish near the singularities and infinity by the holomorphic identifications there. The Coulomb gauge correction adds only generators in the extended complex gauge domain. Let $d_{1,\mathbf t}$ denote the infinitesimal unitary action at the solution. The Coulomb and linearized moment map equations imply that horizontal projection annihilates both $d_{1,\mathbf t} f$ and $I_3d_{1,\mathbf t} f$. Since $I_3$ acts by $i$ on the complex operators, the induced map to the quotient is holomorphic.
\end{proof}

\section{The Dirac complex and the spectral sheaf}\label{sec:circle}

When Dirac singularities of opposite signs share a planar projection, their factors cancel in the determinant of the scattering map around the circle. To retain both modifications, we transport from an initial section to a terminal section along the two arcs of the circle, one in each direction. The cokernel of the resulting pencil $H-wG$ recovers the holomorphic bundle of adjoint Dirac kernels for every $B_*$, as we show by comparing local primitives near the singularities.

\subsection{Two sections of the circle fibration}

On a smooth graph $\chi=\chi_0(x)$ disjoint from the Dirac singularities, the restrictions of mini-holomorphic frames define a holomorphic bundle. Its Dolbeault operator acts on smooth extensions of sections off the graph by
\[
 \big(\nabla_{\bar x}+(\partial_{\bar x}\chi_0)T\big)\,\dd\bar x,\qquad T=\nabla_\chi-\phi.
\]
The result is independent of the extension. Along intervals disjoint from the singularities, $T$-transport between two such graphs defines a holomorphic bundle map.

For the initial graph $\chi=2\pi\sigma(x)$, let $\theta_j^\sigma$ denote the lift of the angle at the $j$th singularity to $(\sigma(x^{(j)}),\sigma(x^{(j)})+1)$. We prescribe $\theta_j^\sigma=\theta_j$ except at the negative point in type $D_2$, where $\theta_d^\sigma=\theta_d+k_d$. If $y\ne d$ we take $k_d=0$, while if $y=d$ we choose the unique integer $k_d$ satisfying $\theta_y<\theta_d+k_d<\theta_y+1$.

\begin{lemma}\label{lem:cuts}
There are smooth real functions $\sigma,\sigma_+$ on the plane satisfying $\sigma<\sigma_+<\sigma+1$, constant near each projected point and equal to $0,1/2$, respectively, near infinity. At the projection of a positive point they satisfy $\sigma<\theta_j^\sigma<\sigma_+$, and at that of a negative point they satisfy $\sigma_+<\theta_j^\sigma<\sigma+1$. The initial holomorphic bundle $E_0$ on the graph of $2\pi\sigma$, extended at infinity by the scattering eigenframes with norms comparable to $|x|^{-A_i}$, has degree
\begin{equation}\label{eq:cutdegree}
 d_0=-A_1-A_2+\sum_j e_j(\theta_j^\sigma-1/2)
 =
 \begin{cases}
 0 & D_0,\\
 -1 & D_1,\\
 -1-k_d & D_2,\\
 K_{\mathrm{ang}}-1 & D_3 .
 \end{cases}
\end{equation}
\end{lemma}

\begin{proof}
In type $D_0$ we take $\sigma=0$ and $\sigma_+=1/2$. Since the angles at a common projection are distinct modulo $\Z$, the ordering $\theta_z\le\theta_y\le\theta_d\le\theta_z+1$ in type $D_3$ ensures that the lifts at that projection lie in an interval of length strictly less than $1$, with the positive points first. In type $D_2$ the choice of $k_d$ ensures the same property. We can therefore choose constant heights satisfying the strict inequalities near each projection and interpolate convexly to the heights at infinity.

For a constant section $\chi=2\pi\sigma_0$ disjoint from the singularities, define
\[
 \mathfrak f(\sigma_0)=\frac1{2\pi}\int_{\C\times\{2\pi\sigma_0\}}i\tr F_\nabla .
\]
We take the integral as a limit over disks. By the trace of the Bogomolny equation, the integrand is $\partial_\chi\tr\phi$ times the planar area form, so $\mathfrak f$ has mean zero. Its distributional derivative on $\R/\Z$ is
\[
 \mathfrak f'(\sigma_0)=\sum_j e_j(\delta_{\theta_j}-1).
\]
Indeed, on a disk containing all the projections, each Dirac term in the three-dimensional Laplacian $\Delta\tr\phi$ contributes $2\pi e_j$, while the planar boundary flux tends to $\ell_1+\ell_2=\sum_j e_j$ as the disk expands. The mean-zero primitive is $\mathfrak f(\sigma_0)=\sum_j e_j(\theta_j^{\sigma_0}-\sigma_0-1/2)$, where $\theta_j^{\sigma_0}\in(\sigma_0,\sigma_0+1)$.

The exterior frames transported to the constant graph have norms comparable to $|x|^{-A_i+\ell_i\sigma_0}$. By the Chern formula for the determinant, the extended bundle has degree $\mathfrak f(\sigma_0)-\sum_i(A_i-\ell_i\sigma_0)$. To compute the boundary term, compare the determinant norm with a smooth reference norm on the extension. The circular mean of the logarithm of their ratio is $-(\sum_i(A_i-\ell_i\sigma_0))\log|x|+O(1)$. The flux formula ensures that the derivative of this mean with respect to $\log|x|$ has a limit, which must equal the coefficient of $\log|x|$.

Transport from the constant graph to the chosen graph along lifted intervals identifies the lattices at infinity. Crossing the $j$th singularity in the forward or backward direction induces an elementary modification of degree $e_j$ or $-e_j$, respectively. The degree therefore changes by $\sum_j e_j(\theta_j^\sigma-\theta_j^{\sigma_0})$, yielding~\eqref{eq:cutdegree} upon substitution of the $A_i$ from Definition~\ref{def:physical}.
\end{proof}

\subsection{The pencil of transport maps}

Let $H$ denote forward $T$-transport from $2\pi\sigma$ to $2\pi\sigma_+$ and $G$ backward transport from $2\pi(\sigma+1)$ to $2\pi\sigma_+$. Since every modification in these directions is positive~\cite[Lemma~2.2.5]{Mochizuki}, both maps are holomorphic injections of sheaves from $E_0$ to the bundle $E_+$ on the second graph over $\C_x$. Away from the projections of the singularities, transport $R_\sigma=U(x,2\pi\sigma(x))$ from the reference section $\chi=0$ conjugates $V$ to $G^{-1}H=R_\sigma V R_\sigma^{-1}$. We extend $E_+$ at infinity by taking
\[
 x^{\ell_1}G\mathfrak e_1,\qquad G\mathfrak e_2
\]
as generators, where $\mathfrak e_i$ form the scattering eigenframe of $E_0$ near infinity. With homogeneous coordinates $[\mathsf w_0:\mathsf w_1]$ and $w=\mathsf w_1/\mathsf w_0$, the pencil on $\PP^1_x\times\PP^1_w$ defines a sheaf $\mathcal T$ by
\begin{equation}\label{eq:pencil}
 0\longrightarrow E_0\boxtimes\cO_w(-1)
 \xrightarrow{\,\mathsf w_0 H-\mathsf w_1 G\,}
 E_+\boxtimes\cO_w\longrightarrow \mathcal T\longrightarrow0,
 \qquad \cO_w=\cO_{\PP^1_w}.
\end{equation}
We write $p_x,p_w$ for the projections and $D_x,D_w$ for the pullbacks of $\infty_x,\infty_w$.

\begin{lemma}\label{lem:sl-pic}
For any monopole the determinant in~\eqref{eq:pencil} cuts out the curve $\Sigma$ of bidegree $(2,2)$ defined by~\eqref{eq:F}, with all multiplicities. For $B_*\in\mathcal B^\circ$, $\mathcal T$ is a line bundle on $\Sigma$, and the bundles
\[
 L_{\mathrm{sl}}=\mathcal T(-D_w),\qquad E'=p_{w*}\big(\mathcal T(-D_x)\big)
\]
satisfy $p_{x*}L_{\mathrm{sl}}=E_0$ and $\deg E'=d_0$. Multiplication by $w$ on $p_{x*}L_{\mathrm{sl}}$ is the meromorphic endomorphism $G^{-1}H$. In the description with only positive modifications, the spectral line bundle differs from $L_{\mathrm{sl}}$ by a fixed twist.
\end{lemma}

\begin{proof}
In the frames at infinity $G$ and $H$ are diagonal with entries $x^{-\ell_1},1$ and $x^{-\ell_1}w_1(x),w_2(x)$, respectively, where $w_i(x)$ are the scattering eigenvalues. Both matrices extend holomorphically across infinity, where the first entry of $H$ is nonzero. Since the zeros of $\det G$ on $\C_x$ are the projections of the negative points counted with multiplicity, $\deg E_+=d_0+n_-+\ell_1=d_0+2$. The determinant of the pencil thus has bidegree $(2,2)$. The identity $\det(H-wG)=\det G\det(V-w)$ shows that this determinant agrees up to a holomorphic unit with the cleared characteristic polynomial~\eqref{eq:F}, even when both signs occur at one projection.

Suppose now that $B_*\in\mathcal B^\circ$. The pencil has rank one at every point of the smooth curve $\Sigma$, since at a matrix of rank zero the derivative of the determinant would vanish. Its cokernel is therefore locally free of rank one on $\Sigma$.

After twisting~\eqref{eq:pencil} by $\cO_w(-1)$ and pushing forward to $\PP^1_x$, we obtain $p_{x*}L_{\mathrm{sl}}=E_0$ since $H^1(\cO_w(-2))=\C$ and both cohomology groups of $\cO_w(-1)$ vanish. Over the function field, the map into $\mathcal T(-D_w)$ is represented by $G$ on the finite $w$-chart and by $H$ in the other trivialization, since $H=wG$ in the quotient. By Riemann--Roch on the genus-one curve, $\deg\mathcal T=d_0+4$ and $\deg E'=d_0$.

The substitution $W=a_*A(x)w$ induces an isomorphism over $\PP^1_x$ between the smooth projective curves~\eqref{eq:F} and~\eqref{eq:positive}. Under this isomorphism, changing the signs and the initial graph amounts to twisting $L_{\mathrm{sl}}$ by fixed line bundles. Let $I_{\mathrm{tw}}$ be the extension of the twisting monopole line bundle on the initial graph. If its generator at infinity has growth exponent~$d_{\mathrm{tw}}$, we use the transported extensions on the reference section, so~$d_i^\sharp=-A_i+d_{\mathrm{tw}}+\ell_i^\sharp\sigma_0$ by Section~\ref{sec:scatter}. On the initial graph, the spectral line bundle for the positive modifications is $L_{\mathrm{sl}}\otimes p_x^* I_{\mathrm{tw}}$. Its direct image is the twisted bundle, and the two actions of $W$ agree meromorphically, hence on their common domain of definition.

When the initial graph changes, transport preserves the generators at infinity. At each forward crossing of a singularity the initial lattice is contained in the next one with quotient of length one. In the common meromorphic bundle the latter lattice is contained in $W^{-1}$ times the former, since all remaining modifications in the period are positive. The quotient is therefore annihilated by $W$. Since $B_*\ne-(x^{(j)})^2$ at each projection of a singularity, there is a unique point over that projection with $W=0$. Each forward crossing contributes one copy of this point, even when several singularities have the same projection, and each backward crossing subtracts one copy.
\end{proof}

\subsection{The closed Dirac complex}

In the spin frame of Definition~\ref{def:nahm} we have~$\sigma_j\sigma_k=\delta_{jk}\Id+i\sum_a\epsilon_{jka}\sigma_a$. To write the Dirac operator in terms of the commuting operators on the monopole, recall that~$\nabla_3=\nabla_\chi$ and~$s=r+it$ on the universal cover. We use
\begin{equation}\label{eq:transform}
 D_s=\sum_{j=1}^3 \sigma_j\nabla_j+it\sigma_3+r-\phi,\qquad
 d_x=2\nabla_{\bar x},\qquad T_s=T+s .
\end{equation}
We use the closed realization, Hilbert adjoint~$D_s^\dagger$ and orthogonal projection~$P_s$ of Definition~\ref{def:nahm}.

\begin{lemma}\label{lem:closedPauli}
For $w=e^{2\pi s}\in\wh X_n$, $D_s$ is injective with closed range. Locally on the product of a monopole Coulomb slice and the lifted parameter space, the domain of $D_s$ is a fixed Hilbert space $\cV$ with equivalent graph norms. We have
\begin{equation}\label{eq:closedPauli}
 G_s=(D_s^\dagger D_s)^{-1}\colon\cV^*\longrightarrow\cV,\qquad
 P_s=1-D_sG_sD_s^\dagger .
\end{equation}
In these formulas $\cV^*$ denotes the conjugate dual of $\cV$, $G_s$ is the inverse defined by the quadratic form, and the last factor in the projection formula is the bounded adjoint $D_s^\dagger\colon L^2\to\cV^*$. The projection $P_s$ depends smoothly in operator norm on the monopole and on $s$. For compactly supported $f\in L^2$, all polynomial multiples of $P_sf$ in $x_1,x_2$ depend smoothly on these parameters in $L^2$. In type $D_0$ the domains of $D_s$ and its Hilbert adjoint both equal
\[
 \cV=\{f\in L^2\mid \nabla^{\mathrm c} f,\ \log(2+\rho)f\in L^2\}.
\]
\end{lemma}

\begin{proof}
We work in smooth local gauges on the punctured space, since interior Sobolev approximation shows that the graph closures agree under local $W^{2,2}$ changes of gauge. Write $\nabla^{(t)}=\nabla+it\,\dd\chi$. On test spinors, the Bogomolny equation and the Pauli relations give
\begin{equation}\label{eq:posPauli}
 Q_s(f)=\|D_sf\|_2^2=\|\nabla^{(t)}f\|_2^2+\|(\phi-r)f\|_2^2 .
\end{equation}
The form is scalar in the spin factor, and $\cV$ is the completion of the test spinors in the norm $(\|f\|_2^2+Q_s(f))^{1/2}$. The Hilbert adjoint has maximal domain, so its kernel is the distributional $L^2$ kernel on $X$.

Perturbations in the monopole Coulomb slice embed continuously into $L^3$. On the annulus $\mathcal A_{h,j}=\{h<\rho_{\mathrm D}<2h\}$ about the $j$th singularity, we rescale to unit size and apply Kato's inequality to obtain
\[
 \|\Xi\|_{L^3(\mathcal A_{h,j})}
 \le C h^\delta\big(
 \|\rho_{\mathrm D}^{-1/2-\delta}\Xi\|_{L^2(\mathcal A_{h,j})}
 +\|\rho_{\mathrm D}^{1/2-\delta}\nabla^{\mathrm c}\Xi\|_{L^2(\mathcal A_{h,j})}\big).
\]
Summing over dyadic annuli proves the local $L^3$ estimate by~\eqref{eq:weight}, while at infinity the weighted norm controls the covariant $W^{1,2}$ norm. For test spinors, Kato's inequality and the inhomogeneous Sobolev inequality on $\C\times S^1$ yield
\[
 \|f\|_6\le C\big(\|f\|_2+\|\nabla^{(t)} f\|_2\big).
\]
Thus multiplication by an $L^3$ coefficient is bounded from $\cV$ to $L^2$. Applying this estimate with each of two connections shows that the corresponding graph norms are equivalent. With the singular part fixed, $D_s\colon\cV\to L^2$ then depends smoothly on the parameters.

In type $D_0$ the Pauli relations also give
\[
 D_sD_s^\dagger=D_s^\dagger D_s-2\sum_{j=1}^3\sigma_j\nabla_j\phi
\]
on test spinors. Since $\nabla\phi$ is bounded and both slopes are nonzero, Lemma~\ref{lem:source-boundary} and~\eqref{eq:posPauli} imply that both graph norms are equivalent to the indicated weighted norm. The commutator with a cutoff at radius $N$ whose gradient is bounded by $C/N$ tends to zero in $L^2$. Local mollification then approximates each spinor in the maximal domain by test spinors in graph norm. The logarithmic weight and interior compactness also imply that the inclusion $\cV\subset L^2$ is compact.

For $s$ in a small compact neighborhood of any allowed parameter, $T_s$ has a uniformly bounded inverse on the circles outside a large cylinder. In periodic model frames the operator is diagonal up to a zeroth-order error tending uniformly to zero. If $\ell_i\ne0$, the real part of the corresponding diagonal coefficient tends to infinity in absolute value. If $\ell_2=0$, the constant model on the second summand has eigenvalues $s-s_*+ij$, $j\in\Z$, where $e^{2\pi s_*}=c_*$. Since $w\ne c_*$ in this case, the inverse bound persists under the perturbation. For sufficiently large $R$,
\[
 \|f\|_{L^2(\rho>R)}\le C\|T_sf\|_2\le C\sqrt{2 Q_s(f)} .
\]
For spinors bounded in graph norm, the $L^6$ estimate makes the $L^2$ mass uniformly small on sufficiently small balls about the singularities. Rellich's theorem away from these balls then implies compactness in $L^2$ on each compact cylinder. If coercivity failed, we could choose a sequence of spinors of $L^2$ norm one with $Q_s$ tending to zero. By compactness and the exterior bound, a subsequence would converge in $L^2$ to a spinor of norm one parallel for $\nabla^{(t)}$, contradicting the infinite volume of $X$.

Inverting the coercive form proves~\eqref{eq:closedPauli}, since $D_sG_sD_s^\dagger$ is self-adjoint, has image in the closed range of $D_s$, and is the identity on that range. Since inversion is smooth on bounded isomorphisms, both $G_s$ and $P_s$ depend smoothly on the parameters. For $\boldsymbol\upsilon=(\upsilon_1,\upsilon_2)\in\R^2$ and $\mathsf U_{\boldsymbol\upsilon}=\exp(i(\upsilon_1x_1+\upsilon_2x_2))$ the conjugated operator
\[
 \mathsf U_{\boldsymbol\upsilon}D_s\mathsf U_{\boldsymbol\upsilon}^{-1}
 =D_s-i(\upsilon_1\sigma_1+\upsilon_2\sigma_2)
\]
has the same domain as $D_s$. By bounded inversion, the conjugated projection $\mathsf U_{\boldsymbol\upsilon}P_s\mathsf U_{\boldsymbol\upsilon}^{-1}$ depends smoothly also on $\boldsymbol\upsilon$. For compactly supported $f$, applying this projection to $\mathsf U_{\boldsymbol\upsilon}f$ gives the smooth $L^2$-valued function $\mathsf U_{\boldsymbol\upsilon}P_sf$. Differentiation in distributions at $\boldsymbol\upsilon=0$ proves smooth dependence of the polynomial multiples. Once $\ker D_s^\dagger$ is known to be finite dimensional, the projections of compactly supported test spinors span it by density. Orthonormalizing a local basis of such projections gives a smooth frame.
\end{proof}

Since $[d_x,T_s]=0$, these operators define a complex with differentials
\[
  \delta_0f=(d_x f,T_sf),\qquad
  \delta_1(a,b)=d_x b-T_s a .
\]
With $\mathcal S(a,b)=(b,a)$, the identity
\[
 D_s(f,g)=\mathcal S(\delta_0f-\delta_1^\dagger g)=(T_s f-d_x^\dagger g,\ d_x f+T_s^\dagger g)
\]
first holds on test spinors. We also write $\cV$ for the form domain of a single spin component. By~\eqref{eq:posPauli} and coercivity, $\delta_0$ and $\delta_1^\dagger$ extend from test sections to operators on $\cV$ with closed, mutually orthogonal ranges. Since test sections are dense in $\cV$, an $L^2$ pair $(a,b)$ is orthogonal to $\delta_1^\dagger\cV$ precisely when $\delta_1(a,b)=0$ in distributions on $X$. Thus the identification
\begin{equation}\label{eq:closedquot}
 \frac{\{(a,b)\in L^2:\delta_1(a,b)=0\}}{\delta_0\cV}
 \simeq\ker D_s^\dagger
\end{equation}
is isometric for the quotient norm, with $\mathcal S$ interchanging the components. In the ordering of pairs we write $P_s$ also for $\mathcal S^{-1}P_s\mathcal S$, but for curvature calculations we always return to the spin frame of~\eqref{eq:transform}. By interior elliptic regularity, each class has a representative smooth off the singularities.

\begin{lemma}\label{lem:Hopfprimitive}
Near a Dirac singularity, a distributionally closed $L^2$ pair has a primitive under $\delta_0$ on a smaller ball. The primitive belongs locally to the minimal graph domain, in the sense that its product with any smooth cutoff compactly supported in the smaller ball belongs to $\cV$. It is unique up to addition of a mini-holomorphic section for $(d_x,T_s)$ whose restrictions to the two adjacent constant sections of the circle fibration are holomorphic at the projected point.
\end{lemma}

\begin{proof}
Locally write $\chi'=\chi-2\pi\theta_j$ and translate the projection of the singularity to the origin of the plane. The Hopf map
\[
 \pi(u,v)=(x=2uv,\ \chi'=|u|^2-|v|^2),\qquad
 \rho_{\mathrm D}=(|x|^2+|\chi'|^2)^{1/2}=|u|^2+|v|^2
\]
gives a smooth lifted bundle, metric and holomorphic structure at the origin by the Dirac condition~\cite[Sections~2.2.6 and~2.3.3]{Mochizuki}. Adding $s$ to $T$ changes the lifted Dolbeault operator by $s\dbar\chi'$, a smooth scalar term. On a pulled-back section $f$ the two Dolbeault derivatives are $\bar v d_x f+uT_s f$ and $\bar u d_x f-vT_s f$. Suppressing pullbacks, we define the invariant one-form
\[
 \alpha=(\bar v a+u b)\,\dd\bar u+(\bar u a-v b)\,\dd\bar v .
\]
Its squared coefficient norm is $\rho_{\mathrm D}(|a|^2+|b|^2)$. Since $\pi_*\dd V_4$ is a constant multiple of $\rho_{\mathrm D}^{-1}\dd V_3$, we have $\alpha\in L^2$. Away from the origin $\pi$ is a submersion, and in distributions the coefficient of $\dd\bar u\wedge\dd\bar v$ in $\dbar\alpha$ is $\rho_{\mathrm D}(T_s a-d_x b)=0$. Closedness extends across the origin because a radial cutoff on a four-dimensional annulus of radii $\varepsilon,2\varepsilon$ has gradient of $L^2$ norm $O(\varepsilon)$.

In a holomorphic frame let $\widetilde\alpha$ be a compactly supported cutoff of $\alpha$ agreeing with it on a smaller ball. Using the Euclidean fundamental solution coefficientwise on forms, we have
\[
 \dbar\big(\dbar^*\Delta_{\dbar}^{-1}\widetilde\alpha\big)
 =\widetilde\alpha-\dbar^*\Delta_{\dbar}^{-1}(\dbar\widetilde\alpha).
\]
The last term is smooth on the smaller ball since $\dbar\widetilde\alpha$ is supported outside it, and is $\dbar$-closed there by the identity. Adding a smooth local primitive of this term to $\dbar^*\Delta_{\dbar}^{-1}\widetilde\alpha$ yields a $W^{1,2}$ primitive of $\alpha$. Averaging over the lifted Hopf circle action gives an invariant primitive $\widetilde f$. Off the origin it descends to $f$ with $\delta_0 f=(a,b)$, since the coefficient matrix relating the two Dolbeault derivatives to $d_x,T_s$ has determinant $-\rho_{\mathrm D}$.

The section $f$ is locally in $L^2$ by the volume formula. For a base cutoff $\chi_\epsilon$ vanishing at $\rho_{\mathrm D}\le\epsilon$ and equal to $1$ at $\rho_{\mathrm D}\ge2\epsilon$, with $|\dd\chi_\epsilon|\le C/\epsilon$, we have
\[
 \|(\dd\chi_\epsilon) f\|_2^2
 \le C\int_{\epsilon<|u|^2+|v|^2<2\epsilon}
                 \frac{|\widetilde f|^2}{|u|^2+|v|^2}\,\dd V_4
 \longrightarrow 0 .
\]
Local integrability follows from the four-dimensional Hardy inequality applied after an outer cutoff. For any smooth cutoff supported in the smaller base ball, the estimate above and interior approximation show that the product of $f$ with the cutoff belongs to the minimal graph domain $\cV$ of $\delta_0$. A solution of the homogeneous equations is smooth off the singularity by elliptic regularity. Its restrictions to the two adjacent constant sections of the circle fibration are holomorphic at $x=0$ and are related by $T_s$-transport for $x\ne0$. Conversely, any such pair defines a mini-holomorphic section on the punctured ball. Its lift extends across the origin by Hartogs' theorem in a holomorphic frame, so the same cutoff argument applies.
\end{proof}

\subsection{The Dirac cokernel and the spectral sheaf}

We restrict~\eqref{eq:pencil} to $\C_x\times\wh X_n$, where $\mathcal T=\coker(H-wG)$. The deck transformation $s\mapsto s+i$ acts on spinors by multiplication by $e^{-i\chi}$.

\begin{proposition}\label{prop:singcircle}
For every monopole of type $D_n$, $0\le n\le 3$, there is an isomorphism of holomorphic bundles with endomorphism
\[
  (\wh E,\dbar_{\wh\nabla^{\mathrm{proj}}},P_sx|_{\wh E_s})
       \simeq (p_{w*}\mathcal T,\dbar,x).
\]
The projected connection is $\wh\nabla^{\mathrm{proj}}=P_s\dd$. In particular, $\dim\ker D_s^\dagger=2$ and $\operatorname{ind}D_s=-2$ on $\wh X_n$.
\end{proposition}

\begin{proof}
We first compute the fiber lengths. By Lemma~\ref{lem:sl-pic}, the determinant of the pencil agrees with $F$ up to a holomorphic unit. The support of $\mathcal T$ is finite over $\wh X_n$ since the coefficient of $x^2$ in $F$ is $w$ in types $D_0,D_1,D_2$ and $w-c_*$ in type $D_3$. Elementary divisors over the local rings in $x$ show that the lengths of the fiber modules sum to two. Finite pushforward commutes with restriction to a fiber, so $p_{w*}\mathcal T$ is locally free of rank two on the smooth base curve, as any torsion would increase the dimension of a special fiber.

To construct the map from~\eqref{eq:closedquot}, first work on a small disk in $x$ with constant sections at $\chi_-=2\pi\sigma$ and $\chi_+=2\pi\sigma_+$. For a representative $(a,b)$ smooth off the singularities, we solve $d_x f=a$ at $\chi_-$ in a holomorphic frame and use the same initial value at $\chi_-+2\pi$. On the portions of the two arcs disjoint from the singularities, continuing~$f$ via~$T_sf=b$ preserves~$d_x f=a$ because~$(a,b)$ is closed.

At a positive point on the forward arc, subtract the local primitive of Lemma~\ref{lem:Hopfprimitive} on the incoming interval. The difference solves the homogeneous equations, so the positive modification carries its holomorphic incoming value to a holomorphic outgoing value. After shrinking the disk, we can take the incoming and outgoing sections inside the ball of the lemma. The last part of the lemma then allows us to continue the difference past the singularity. On the backward arc the inverse modification at a negative point is positive, so the same argument applies even if the two projections coincide.

Write $f_+,f_-$ for the primitives obtained along the forward and backward arcs. Since their difference on the terminal overlap solves both homogeneous equations, we obtain the class
\begin{equation}\label{eq:twoarc}
 \mathfrak k_s(a,b)=\frac{e^{s\chi_+}}{2\pi}
          \big(f_+(\chi_+)-f_-(\chi_+)\big)\pmod{(H-wG)E_0}.
\end{equation}
Changing the initial value by a holomorphic section $v$ changes the representative by $e^{s\chi_-}(H-wG)v/(2\pi)$. When the terminal section moves along an arc disjoint from the singularities, the representative in~\eqref{eq:twoarc} varies by $T$-transport. If the initial section moves along such an arc, the same primitives continue to that section with matching values one period apart. Local comparison therefore extends the construction to variable graphs. The class is also invariant under $s\mapsto s+i$, since the factor $e^{-i\chi}$ on the pair and its primitives cancels the change of exponential factor.

Away from the projections of the singularities, set $F_s(\chi)=e^{-s\chi}U_x(\chi,\chi_-)$, where $U_x(\chi,\chi_-)=U(x,\chi)U(x,\chi_-)^{-1}$ denotes $T$-transport from $\chi_-$ to $\chi$. If a periodic section $f$ satisfies $d_x f=a$, variation of constants on the two arcs gives
\begin{equation}\label{eq:Hj}
 \mathfrak k_s(a,b)=
 \left[\frac H{2\pi}\int_{\chi_-}^{\chi_-+2\pi}
                    F_s(\chi)^{-1}(b-T_s f)\,\dd\chi\right].
\end{equation}
The coefficients $H$ on the forward arc and $wG$ on the backward arc agree in the quotient. To obtain $f$ locally, we solve $d_x f=a$ on a disk with $\chi$ as a parameter, using planar holomorphic frames on short arcs. We then combine the solutions by a partition of unity depending only on $\chi$. If a closed pair $(0,b)$ is supported in a portion of the forward arc that avoids the singularities,~\eqref{eq:twoarc} involves only the remaining forward transport to the terminal section. This description also holds over a projected singularity, since the homogeneous solutions continue through the remaining positive modifications.

We next identify the kernel of this construction. By elliptic regularity for $\delta_0$, the global primitive of a smooth exact pair is smooth on $X$. Its restrictions serve as both local primitives, so the pair has zero class. Conversely, a class vanishing as a germ at every root vanishes everywhere since the cokernel is supported at the roots. We can then adjust the initial value locally to make the two primitives agree. The resulting periodic primitives coincide on overlaps away from the roots and the projections of the singularities by invertibility of $T_s$ on the circle, hence everywhere in $L^2_{\mathrm{loc}}$. By the exterior inverse estimate of Lemma~\ref{lem:closedPauli}, the global primitive lies in $L^2$ at infinity. Cutting off at radius $N$ with gradient $O(N^{-1})$ and applying Lemma~\ref{lem:Hopfprimitive} at each singularity, we can approximate the primitive by test sections in the graph norm of $\delta_0$. Thus it belongs to $\cV$, proving injectivity.

For surjectivity, choose disjoint disks about the distinct roots, with transition annuli free of all roots and projections of singularities. On a sufficiently small disk each desired class is represented by a holomorphic section $v$ of $E_+$. We extend $v$ by $T$-transport along a short arc about the terminal section that avoids all singularities. On this arc we choose a smooth function $\gamma$ of compact support and integral $2\pi$. For a planar cutoff $\chi_{\mathrm{cut}}$ supported on the disk and equal to $1$ near the root, set
\[
 b=\chi_{\mathrm{cut}}\,\gamma(\chi)e^{-s\chi}v,\qquad
 a=T_s^{-1}d_x b
\]
where the second formula holds on the transition annulus, with $T_s^{-1}$ acting on the whole circle, and $a$ is zero elsewhere. The pair is closed, and integration on the two sides of the terminal section in~\eqref{eq:twoarc} recovers $v$ near the root. The sum of these representatives realizes the chosen classes with their full local multiplicities.

It remains to check holomorphicity and the action of~$x$. For~$s$ near a fixed value we use the same disks and cutoffs, with all moving roots inside the regions where the cutoffs equal $1$. By the presentation, a holomorphic section of the finite pushforward lifts near each point of the central fiber to a holomorphic section $v(x,s)$. These neighborhoods cover the moving roots after we shrink the parameter disk. The periodic ordinary differential equation on each transition annulus gives holomorphic dependence of $T_s^{-1}$ on $s$, so the resulting compactly supported closed representatives $u(s)$ are holomorphic with values in $L^2$. In the ordering of pairs we have
\[
  u-P_su=\delta_0 f,\qquad f=G_s\delta_0^\dagger u ,
  \qquad
  P_s\partial_{\bar s}(P_su)=-P_s\delta_0\partial_{\bar s}f=0 .
\]
Here $G_s$ acts on one spin component and $f$ depends smoothly on $s$ with values in $\cV$ by Lemma~\ref{lem:closedPauli}. The last identity uses the holomorphic dependence of $\delta_0$ on $s$ and proves that the projected sections are holomorphic for $\dbar_{\wh\nabla^{\mathrm{proj}}}$. By the same lemma, projections of compactly supported sections span each kernel and have all polynomial moments. For every harmonic representative $h$, the pair $xh$ is therefore closed and in $L^2$. Multiplying each local primitive by $x$ shows that $\mathfrak k_s(P_sxh)=\mathfrak k_s(xh)=x\mathfrak k_s(h)$.
\end{proof}

\Needspace{5\baselineskip}
\begin{corollary}\label{prop:quotient}
In type $D_0$, we write $L$ for the scattering sheaf of Corollary~\ref{cor:scattering}. For every $B$ there is a holomorphic isomorphism
\[
 (\wh E,\dbar_{\wh\nabla^{\mathrm{proj}}},P_s x|_{\wh E_s})
 \simeq \big((p_{w*}L)|_{\C^*_w},\dbar,x\big)
\]
given by evaluation in the initial bundle $E_0$.
\end{corollary}

\begin{proof}
For $\sigma=0$ and $\sigma_+=1/2$ the map $G$ is an isomorphism over $\C_x$ and $H-wG=G(V-w)$. Hence $G$ induces an isomorphism from the local cokernel of $V-w$ to that of the pencil. To specify the isomorphism used for the metric, take a smooth closed pair $(u_1,u_2)$ and set $F_s(\chi)=e^{-s\chi}U(x,\chi)$, so $F_s(2\pi)=w^{-1}V$. To solve $d_x f=u_1$ with $f$ periodic near each root in the $x$-plane, observe that $U(x,\chi)\exp(-\chi\log V/(2\pi))$ extends a holomorphic frame of the initial slice to a periodic $d_x$-holomorphic frame. Local holomorphic functional calculus provides $\log V$ even at a Jordan block, and the planar Cauchy integral in this frame gives $f$ on a smaller disk.

The section $u_2-T_s f$ is $d_x$-holomorphic by closedness. We set
\begin{equation}\label{eq:evaluation}
 \mathfrak j_s(u_1,u_2)=
 \left[\frac1{2\pi}\int_0^{2\pi}F_s(\chi)^{-1}(u_2-T_s f)\,\dd\chi\right]
 \pmod{(V-w)E_0}.
\end{equation}
If we add a periodic $d_x$-holomorphic section $h$ to $f$, the integral before division by $2\pi$ changes by $-(wV^{-1}-1)h(0)$, which lies in $(V-w)E_0$. By~\eqref{eq:Hj} the two evaluations satisfy
\[
 \mathfrak k_s=H\mathfrak j_s=wG\mathfrak j_s .
\]
Since $w$ is nowhere vanishing on $\C^*_w$, the corollary follows from Proposition~\ref{prop:singcircle}. The factor $w$ has a zero and a pole on the compactified base, so we retain the normalization~\eqref{eq:evaluation} when computing the growth of $L$.
\end{proof}

\begin{remark}
At $B=2\varepsilon$ and $w=\varepsilon$ with $\varepsilon=\pm1$, the equation $ax^2=(w-\varepsilon)^2/w$ gives a node. If $L$ is locally free there, the fiber of $p_{w*}L$ is $\C[x]/(x^2)$ with $x$ acting by a nonzero nilpotent. If $L$ is the direct image of a line bundle on the normalization, the fiber is $\C\oplus\C$ with $x=0$, since $w-\varepsilon$ vanishes simply at both preimages of the node.
\end{remark}

\begin{corollary}\label{cor:projected}
The projected pair~$(\wh\nabla^{\mathrm{proj}},\Phi^{\mathrm{proj}})$ of Definition~\ref{def:nahm} satisfies Hitchin's equations on $\wh X_n$. In a monopole direction $M=\dot D_s$, the four mixed curvature components are given by~\eqref{eq:singmixed}.
\end{corollary}

\begin{proof}
In the original spin ordering, write $D=\mathsf U_{\boldsymbol\upsilon}D_s\mathsf U_{\boldsymbol\upsilon}^{-1}$, $\widetilde P=\mathsf U_{\boldsymbol\upsilon}P_s\mathsf U_{\boldsymbol\upsilon}^{-1}$ and $\mathcal G=(D^\dagger D)^{-1}$. The identity $\dot{\mathcal G}=-\mathcal G(M^\dagger D+D^\dagger M)\mathcal G$ holds from $\cV^*$ to $\cV$, with $M^\dagger$ the bounded adjoint into $\cV^*$. Differentiating the conjugated projection formula~\eqref{eq:closedPauli} on $L^2$ yields
\[
 \dot{\widetilde P}=-\widetilde P M\mathcal G D^\dagger-D\mathcal G M^\dagger \widetilde P .
\]
The derivative in the $\ell$th direction of $(r,t,\upsilon_1,\upsilon_2)$ has the same formula with $M$ replaced by $\mathsf e_\ell$. Substituting both derivatives into $\widetilde P[\dot{\widetilde P},\partial_\ell\widetilde P]\widetilde P$ at $\boldsymbol\upsilon=0$ gives~\eqref{eq:singmixed} since $G_sD_s^\dagger D_sG_s=G_s$. In a frame transported by $\mathsf U_{\boldsymbol\upsilon}$, the four connection operators are
\[
 \big(\wh\nabla^{\mathrm{proj}}_r,\wh\nabla^{\mathrm{proj}}_t,\partial_{\upsilon_1}+iX_1^{\mathrm{proj}},\partial_{\upsilon_2}+iX_2^{\mathrm{proj}}\big),
 \qquad X_j^{\mathrm{proj}}=P_s x_j|_{\wh E_s}.
\]
For $M=\mathsf e_k$, the Pauli relations and the commutation of $G_s$ with the spin matrices yield $F_{12}+F_{34}=F_{13}-F_{24}=F_{14}+F_{23}=0$. Since the coefficients are independent of $\boldsymbol\upsilon$, these identities reduce to $F_{rt}=[X_1^{\mathrm{proj}},X_2^{\mathrm{proj}}]$ and $\wh\nabla^{\mathrm{proj}}_{\bar s}(X_1^{\mathrm{proj}}+iX_2^{\mathrm{proj}})=0$, as required.
\end{proof}

\section{The growth filtration}\label{sec:growth}

The quotient norm in~\eqref{eq:closedquot} determines which sections of the bundle of adjoint Dirac kernels extend across a puncture. We compute the resulting filtration over the entire base in type $D_0$ and over $\mathcal B^\circ$ of Definition~\ref{def:ordinary} in types $D_1,D_2,D_3$.

\subsection{The ramified ends in type \texorpdfstring{$D_0$}{D0}}
Both ends are ramified. Using a local frame of the scattering sheaf $L$ at each end, we estimate the evaluation map $\mathfrak j_s$ of~\eqref{eq:evaluation} on both sheets.

\begin{lemma}\label{lem:values}
For a monopole of type $D_0$ and $|r|$ large, the roots $x_+,x_-$ of $ax^2+B=w+w^{-1}$ have common modulus $R_s\sim e^{\pi(|r|-v)}$. With respect to local generators of the extension of $L$ at filtration level zero, the harmonic representative $h_s$ of prescribed values $J_+,J_-$ of $\mathfrak j_s$ satisfies
\begin{equation}\label{eq:values}
 \|h_s\|_2^2\asymp R_s\big(|J_+|^2+|J_-|^2\big).
\end{equation}
The constants may depend on the monopole and the generators but are uniform in $s$ on both ends and in the prescribed values $J_+,J_-$.
\end{lemma}

\begin{proof}
Take $i=1$ for $r>0$ and $i=2$ for $r<0$. Near each root $x_\pm$ we choose the logarithm $L_i=(2\pi)^{-1}\log w_i$ with $L_i(x_\pm)=s$ and use the periodic frame $e=\mathfrak e_i(x,\chi)$ of Lemma~\ref{lem:source-boundary}. The initial value of this frame generates $L$ at the end. Changing this generator multiplies the coordinates of the prescribed values by a holomorphic unit. On the disk $|x-x_\pm|\le 2r_s$ with $r_s=\sqrt{R_s}$, the expansion of $w_i$ implies $L_i'=\ell_i/(2\pi x)+O(R_s^{-3})$ and $L_i''=O(R_s^{-2})$. It follows by Taylor expansion that
\[
 |s-L_i(x)|\asymp |x-x_\pm|/R_s .
\]
For a smooth closed pair $(u_1,u_2)$, let $u_{1,0},u_{2,0}$ denote the circle averages of the components along $e$ in the scattering eigenframe. These averages satisfy
\[
 2\partial_{\bar x}u_{2,0}=(s-L_i)u_{1,0},\qquad J_\pm=u_{2,0}(x_\pm).
\]
Indeed, the coefficient of $T_s f$ has average zero at the root for every periodic $f$, since $T_s$ acts on this summand as $\partial_\chi+s-L_i$. At the root, the transport in~\eqref{eq:evaluation} takes the initial generator to $e$.

Choose a cutoff $\chi_{\mathrm{cut}}$ supported on the disk, equal to $1$ on the concentric disk of radius $r_s$ and with $|\dd\chi_{\mathrm{cut}}|\le C/r_s$. Applying the Cauchy integral formula with the $\dbar$ term to $\chi_{\mathrm{cut}} u_{2,0}$, we obtain
\[
 |J_\pm|\le C\big(r_s^{-1}\|u_2\|_2+(r_s/R_s)\|u_1\|_2\big).
\]
The product of the Cauchy kernel and $\partial_{\bar x}\chi_{\mathrm{cut}}$ has $L^2$ norm $O(r_s^{-1})$. In the other term, $s-L_i$ cancels the denominator of the kernel, leaving a factor bounded by $C/R_s$. Both dual frame vectors are bounded by Lemma~\ref{lem:source-boundary} since $A_1=A_2=0$.

Conversely, the closed pair
\begin{equation}\label{eq:slopepair}
 u_1=(s-L_i)^{-1}(2\partial_{\bar x}\chi_{\mathrm{cut}})eJ_\pm,\qquad
 u_2=\chi_{\mathrm{cut}} eJ_\pm
\end{equation}
represents $J_\pm$ on this disk, with $u_1$ extended by zero off the transition annulus. Its norm is at most $C(r_s+R_s/r_s)|J_\pm|$. Since the disks are disjoint, the sum of the pairs realizes both values, and the minimizing property of the harmonic representative proves~\eqref{eq:values}.
\end{proof}

\begin{proposition}\label{prop:lattice}
In type $D_0$ the projected solution belongs to $\cH$, and $\cN\colon\cM\to\cH$ is a bijection. On every fiber, including the nodal fibers at $B=\pm2$, the transform acts on spectral data by
\begin{equation}\label{eq:dictionary}
 u=-\beta^2 B_*,\qquad L_H=L(-P_0-P_\infty),\qquad
 \cpic^{\,2}(\Sigma_B)\longrightarrow\cpic^{\,0}(\Sigma_B).
\end{equation}
The notation $\cpic^{\,d}$ denotes the compactified Jacobian of rank-one torsion-free sheaves of degree $d$.
\end{proposition}

\begin{proof}
On the affine curve we have $\lambda=\beta x\,\dd\log w$ by Corollary~\ref{prop:quotient}. Squaring this identity and using~\eqref{eq:curve}, we recover~\eqref{eq:D0}. Write $\xi=1/x$ and take $q=w$ at $P_0$, $q=1/w$ at $P_\infty$. For a local generator $e_0$ of $L$, the section $\gamma_1\mathfrak v_1+\gamma_2\mathfrak v_2$ with $\mathfrak v_1=\xi e_0$ and $\mathfrak v_2=\xi^2e_0$ has coordinates $\pm \gamma_1\xi+\gamma_2\xi^2$ on the two sheets. By~\eqref{eq:ends} and Lemma~\ref{lem:values},
\begin{equation}\label{eq:polar}
 |\gamma_1\mathfrak v_1+\gamma_2\mathfrak v_2|^2\asymp |q|^{1/2}|\gamma_1|^2+|q|^{3/2}|\gamma_2|^2.
\end{equation}
For a holomorphic section of at most polynomial growth,~\eqref{eq:polar} implies that both coefficients are meromorphic at $q=0$. If the section is nonzero, its growth order is the exponent of $|q|$ in the two-sided estimate for its norm. The Laurent expansions show that this exponent is the smaller of $\operatorname{ord}_q\gamma_1+1/4$ and $\operatorname{ord}_q\gamma_2+3/4$. Thus $\mathfrak v_1,\mathfrak v_2$ generate the extension with parabolic weights $1/4,3/4$ in $[0,1)$. On the spectral curve the local module is $\xi L$ at each pole, with weight $1/2$ in the coordinate $\xi$. The spectral sheaf $L_H$ has degree zero and parabolic degree $1$, in agreement with~\cite[Theorem~7]{Harland} for rank two.

Equality of Euler characteristics implies $\deg(p_{w*}L_H)=-2$. By the uniform bounds in~\eqref{eq:polar}, the Gram matrix lies between two positive constant multiples of $\diag(|q|^{1/2},|q|^{3/2})$, so $|\mathfrak v_1\wedge\mathfrak v_2|^2\asymp |q|^2$. Dividing the determinant generator by $q$ at each pole yields a frame of $\det(p_{w*}L_H)([0]+[\infty])$ with norm bounded above and away from zero. Since this line bundle has degree zero on $\PP^1$, it admits a global holomorphic frame. By the trace of Hitchin's equations, the logarithm of the norm of this frame is harmonic off the poles. Its two singularities are removable by the bounds above, so the frame has constant norm.

In the basis $\mathfrak v_1,\mathfrak v_2$ the matrix of $\spH$ is
\begin{equation}\label{eq:polarfield}
 \epsilon_q\beta
 \begin{pmatrix}0&1\\ (1-Bq+q^2)/(aq)&0\end{pmatrix}\frac{\dd q}{q},
 \qquad
 \epsilon_w=1,\quad\epsilon_{w^{-1}}=-1 .
\end{equation}
On the cover $q=\tau^2$, set $f_0=\sqrt{1-B\tau^2+\tau^4}/\sqrt a$, fixing a square root of $a$ and choosing the branch of the numerator equal to $1$ at $\tau=0$. The deck involution exchanges the eigenvectors $\mathfrak v_1\pm(f_0/\tau)\mathfrak v_2$. By~\eqref{eq:polar}, the squared norm in this frame is comparable to $|\tau|$ times the squared Euclidean norm. The eigenvalue one-forms
\begin{equation}\label{eq:eigen}
 \pm 2\epsilon_q\beta f_0\,\frac{\dd\tau}{\tau^2}
\end{equation}
have the prescribed polar parts. By Corollary~\ref{cor:projected} the projected metric solves Hitchin's equations, and~\eqref{eq:polar} shows that it is adapted. Rescaling the projected metric by a positive constant makes the induced determinant metric agree with the prescribed one, so uniqueness in Lemma~\ref{lem:family-target} applies.

Conversely, for any point of $\cH$ the endomorphism $2\Phi/\dd s$ on $\C^*$ defines the action of $x$ in the spectral algebra. The bound on the pole order of $\Phi$ ensures that $qx$ acts holomorphically on the extension near either pole. Since $(qx)^2=q(1-Bq+q^2)/a$, the spectral algebra is regular there with uniformizer $qx$. The associated sheaf is torsion free, as any torsion would push forward to torsion on the base. It has generic rank one by integrality of $\Sigma_B$ and is locally free at both poles. If $h_+,h_-$ are generators of weight $1/2$ exchanged by the deck involution, the invariant generators downstairs are $h_++h_-$ and $\tau(h_+-h_-)$. Multiplication by $qx$ takes the first to $f_0$ times the second and the second to $q f_0$ times the first. At $q=0$ the image of this multiplication map is exactly the line of higher weight, so the spectral sheaf determines the flag.

The spectral sheaf has degree zero by equality of Euler characteristics. Conversely, every rank-one torsion-free sheaf of degree zero induces the prescribed polar form, and the absence of a meromorphic eigenvalue on the base implies stability. Tensoring by $\cO(P_0+P_\infty)$ and applying Corollary~\ref{cor:scattering} proves bijectivity even for sheaves that fail to be locally free at a node.
\end{proof}

\subsection{Properness and completeness in type \texorpdfstring{$D_0$}{D0}}

For $n=1,2,3$ we prove completeness in Appendix~\ref{app:complete} by controlling the weighted norms along geodesics. In type $D_0$, stability can fail on the rational cover $w=h^2$ at $B=\pm2$. We use a direct description of the compactified Jacobians downstairs to establish properness over the entire $B$-plane. Properness implies completeness by the estimate below and will also enter the proof of continuity of the transform in Section~\ref{sec:metric}.

\begin{lemma}\label{lem:proper}
In type $D_0$ the gauge quotient $\cH$ is homeomorphic over the $B$-plane to the total space of the family $\Sigma_B$. In particular, $\cH$ is connected of real dimension four, and its projection to the $B$-plane is proper.
\end{lemma}

\begin{proof}
Let $S$ be the total space of the family $\Sigma_B$. On the affine chart the derivative of $w+w^{-1}-ax^2-B$ with respect to $B$ is $-1$, and at the poles we have smooth charts by~\eqref{eq:ends}. The projection is projective and flat since the fibers are divisors of bidegree $(2,2)$ in a fixed product of projective lines. As every fiber is connected and meets the section $P_0$, the surface $S$ is connected.

For a rank-one torsion-free sheaf $L'$ of degree zero on $\Sigma_B$, Serre duality and adjunction give
\[
 \dim\operatorname{Hom}(L',\cO(P_0))=h^1(L'(-P_0))=1.
\]
Indeed, the dualizing sheaf is trivial and $L'(-P_0)$ has Euler characteristic $-1$. Since the curve is integral and this sheaf has negative degree, it has no nonzero sections. A nonzero map to $\cO(P_0)$ is injective with cokernel of length one, whence $L'\simeq\mathcal I_p(P_0)$ for a unique point $p$ of the curve, possibly the node.

On $S\times_{\C_B}S$ we tensor the ideal sheaf of the diagonal by the pullback of $\cO(P_0)$ from the first factor. Since the structure sheaves of the fiber product over $\C_B$ and of the diagonal are flat over the second factor, the ideal sequence implies that the resulting family is flat over that factor. The finite direct image to $\PP^1_w\times S$ is flat over $S$ with locally free fibers of rank two on $\PP^1_w$. To see that the direct image is locally free, we lift a basis and apply flatness and Nakayama's lemma to the kernel of the resulting surjection. Near either polar section the same argument proves local freeness of the spectral sheaves in the family, even when $p$ lies on that section.

The action of the spectral algebra defines a holomorphic family of Higgs fields. At each pole the image of multiplication by $qx$ on the fiber at $q=0$ in~\eqref{eq:polarfield} varies holomorphically and defines the flag.

Twisting the determinant of the direct image by $[0]+[\infty]$ yields a line bundle that is trivial on every fiber $\PP^1_w$. By base change and evaluation, we obtain a holomorphic trivialization locally in the parameters. We equip the twisted determinant with the standard flat metric in this trivialization, so the corresponding holomorphic frame $\Delta$ has norm $1$. Rescaling the local spectral generator by a square root of a nowhere-vanishing holomorphic function, we may arrange that $\mathfrak v_1\wedge\mathfrak v_2=-q\Delta/(2f_0)$. The eigenvectors exchanged by the deck involution then have exterior product $\tau\Delta$, and the polar parts of the eigenvalue one-forms in~\eqref{eq:eigen} are independent of the parameter. By Lemma~\ref{lem:family-target}, the family admits smooth local representatives in Coulomb slices throughout $S$, even at the nodes.

By Proposition~\ref{prop:lattice} and the description of $L'$, the resulting continuous map $S\to\cH$ is bijective. Evaluating the characteristic polynomial at an interior point shows that the projection from $\cH$ to the base is continuous. Since $S$ is proper over the base and $\cH$ is Hausdorff, the bijection is proper and hence a homeomorphism. The dimension assertion follows by invariance of dimension.
\end{proof}

\begin{corollary}\label{cor:Hcomplete}
The metric $g_H$ is complete in type $D_0$.
\end{corollary}

\begin{proof}
For a compact subcylinder $K_0$ of positive area, the function $N=\|\Psi\|_{L^2(K_0)}$ is gauge invariant and $1$-Lipschitz for $g_H$. The derivative of $(N^2+\varepsilon)^{1/2}$ along a curve is bounded by the norm of the horizontal velocity, and the Lipschitz bound persists as $\varepsilon\downarrow0$. In~\eqref{eq:D0} the coefficient of $(\dd\log w)^2$ differs from $u$ by a bounded function on $K_0$. Since $\dd\log w=2\pi\dd s$ and $|\tr(Z^2)|\le\tr(ZZ^\dagger)$ for $Z=2\Phi/\dd s$, we have $N^2\ge c_{K_0}|u|-C_{K_0}$ with $c_{K_0}>0$. The base values of any Cauchy sequence are therefore bounded, so the sequence lies in a compact set by Lemma~\ref{lem:proper}.
\end{proof}

\subsection{The cylinder ends for singular monopoles}
For the rest of this section we take $n=1,2,3$ and $B_*\in\mathcal B^\circ$ unless stated otherwise. On the compactified spectral curve $\Sigma$ the divisor $D_x$ lies over the deleted points of $\PP^1_w$, so
\[
 E'=p_{w*}\big(\mathcal T(-D_x)\big)
\]
extends the bundle of adjoint Dirac kernels by Proposition~\ref{prop:singcircle}. After normalization, the determinant metric is flat. We will use this fact to recover the filtration at the cylinder ends from upper bounds alone.

\begin{lemma}\label{lem:endweights}
Near $w=0,\infty$ the bundle $E'$ admits local holomorphic frames satisfying
\[
 \|v\|\le C_\epsilon |q|^{\alpha-\epsilon}\qquad(\epsilon>0)
\]
for each frame vector $v$, where $q=w$ at zero and $q=1/w$ at infinity. At points with finite $x$, the exponents in these bounds are $-\theta_j^\sigma$ at zero for the positive singularities and $\theta_d^\sigma$ at infinity for the negative singularity, if present. If $y=z$, the cover ramifies over zero and the earlier positive modification determines the line of higher weight. At the points with $x=\infty$ the exponents are $A_2-1/2$ over zero when $\ell_2=-1$, and
\[
 \frac{A_1+1/2+j}{\ell_1},\qquad 0\le j<\ell_1,
\]
over infinity.
\end{lemma}

\begin{proof}
Around the projection $p\in\C_x$ of a singularity, choose a small closed disk on which $\sigma$ and $\sigma_+$ are constant and which contains no other projection. We label the positive modifications $H_1,\ldots,H_m$ in order of increasing $\theta_j^\sigma$ and use $T$-transport to obtain holomorphic frames on the intervening intervals. At the $j$th step choose a local holomorphic section $\mathfrak v_j$ of the outgoing bundle whose image spans the cokernel of $H_j$. Write $\mathfrak v_j(x,\chi)$ for its $T$-transport along the nonsingular interval immediately following this modification. On the lifted arc we take
\[
 b=\chi_{\mathrm{cut}}(x)\gamma(\chi)e^{-s\chi}\mathfrak v_j(x,\chi),
\]
where $\chi_{\mathrm{cut}}$ is a planar cutoff equal to $1$ on a smaller disk and $\gamma$ has integral $2\pi$ and is supported between this modification and the next one or the terminal section. We choose its support within $2\pi\epsilon$ of the singularity, keeping the same transported section for all $\epsilon$. On the transition annulus of $\chi_{\mathrm{cut}}$ set $a=T_s^{-1}(2\nabla_{\bar x}b)$ and extend $a$ by zero elsewhere. The annulus is disjoint from all projections of singularities and, for sufficiently large $|r|$, from all spectral roots. On each circle over the annulus we have $|\Rea\langle T_s u,u\rangle|\ge (|r|-\|\phi\|_\infty)\|u\|_2^2$, and the same estimate for $T_s^\dagger$ yields $\|T_s^{-1}\|\le C/|r|$. The resulting closed pair $(a,b)$ has norm $O_\epsilon(|w|^{-\theta_j^\sigma-\epsilon})$ as $w\to0$.

By~\eqref{eq:twoarc} the class of $(a,b)$ on the terminal section is represented by $H_m\cdots H_{j+1}\mathfrak v_j$, where we identify the bundles by transport along nonsingular intervals. Over the inner disk, the formula follows by transporting the first primitive forward through the subsequent positive modifications. Since transport starts on the support of $\gamma$, neither an inverse of $H_j$ nor a factor of $w$ occurs. Moving the support closer to the singularity changes only the constant in the bound.

Over $w=0$ the finite part of the direct image fiber is the cokernel of $H$. The images of the partial products define the increasing filtration
\[
 0\subset H_m\cdots H_2 E_1/HE_0\subset\cdots\subset E_+/HE_0 .
\]
We denote by $E_j$ the local bundle after the first $j$ positive modifications. The classes constructed above give bases of the successive quotients, so their holomorphic lifts form a frame over the $w$-disk by finite flatness and Nakayama's lemma. If $p=y=z$, then $m=2$ and smoothness of the spectral curve forces $H(p)$ to have rank one. In $\coker H\simeq\C\{x-p\}/(x-p)^2$, the first step is the unique submodule of length one. It is both the image and the kernel of multiplication by $x-p$. The exponent in the estimate for this line is $-\theta_z>-\theta_y$, so the image and kernel of the residue of $\spH$ coincide with the line of higher weight.

If there is a negative singularity, we use the interval between the terminal section and the negative modification. We transport the outgoing vector of the backward modification $G$ along this interval and use the same formula for $(a,b)$. Subtracting the backward primitive and multiplying the difference by $e^{2\pi s\sigma_+}/(2\pi)$, we recover this vector at the terminal section. Its nonzero image in $\coker G$ gives the frame with bound $O_\epsilon(|w|^{-\theta_d^\sigma+\epsilon})$ as $w\to\infty$, even when a positive point has the same planar projection. In both constructions the closed pairs $(a,b)$ are supported away from the Dirac singularities.

On every branch at $x=\infty$ over a cylinder end, the corresponding slope $\ell_i$ is nonzero. In the exterior region, where $\sigma=0$, write $\xi=1/x$. On the disk of radius $2\sqrt R$ about a root $x_*$ of modulus $R$, choose $L_i=(2\pi)^{-1}\log w_i$ with $L_i(x_*)=s$. Then $L_i'=\ell_i/(2\pi x)+O(R^{-2})$ and $L_i''=O(R^{-2})$. In~\eqref{eq:slopepair} we now take $e=\mathfrak e_i(x,\chi)$ with $|e|\asymp R^{-A_i}$ and a cutoff equal to $1$ on the concentric disk of radius $\sqrt R$ with $|\dd\chi_{\mathrm{cut}}|\le C R^{-1/2}$. On the transition annulus $|s-L_i|\asymp R^{-1/2}$, so the pair representing an initial value $J$ has norm at most $C R^{1/2-A_i}|J|$. The disks for distinct roots tending to infinity are disjoint.

By~\eqref{eq:Hj} the value in the terminal frame is $J$ times the corresponding diagonal entry of $H$. On the branch of slope $\ell_1$ this entry is a holomorphic unit, and the twist by $-D_x$ contributes a factor $\xi$. Since $1/w$ has a zero of order $\ell_1$ in $\xi$, the powers $\xi^{1+j}$, $0\le j<\ell_1$, times a generator of $\mathcal T$ form a basis of this summand of $E'$. Summing the representatives on the separate disks yields bounds $C R^{-1/2-A_1-j}$ with $R\asymp |w|^{1/\ell_1}$. On the branch of slope $-1$ over zero, the corresponding entry $w_2(x)$ of $H$ has a simple zero. Thus division by this entry cancels the factor $\xi$ from the twist. The bound becomes $C R^{1/2-A_2}$ with $R\asymp |w|^{-1}$.
\end{proof}

\subsection{The growth filtration at \texorpdfstring{$w=c_*$}{w = c*} in type \texorpdfstring{$D_3$}{D3}}

\begin{lemma}\label{lem:threshold-filtration}
In type $D_3$, for $B_*\in\mathcal B^\circ$ and any lift $s_*$ with $e^{2\pi s_*}=c_*$, the parabolic weights of $E'$ at $s_*$ are $(A_2,0)$, with the following residue data.
\begin{enumerate}
\item[\textup{(i)}] If $c_1\ne0$, the first summand corresponds to the branch tending to $x=\infty$ and has trace-free spectral residue $c_1$.
\item[\textup{(ii)}] If $c_1=0$, then $A_2=-Y_1$ with $0<Y_1<1$, and the residue is a nonzero nilpotent endomorphism whose image is the line of weight zero.
\end{enumerate}
\end{lemma}

\begin{proof}
Set $\xi=1/x$, $\Delta=s-s_*$ and $\varepsilon=|\Delta|$. On the summand of slope zero, we choose the branch $s_2=L_2=(2\pi)^{-1}\log w_2$ for which $s_2(\infty)=s_*$. With $e_0=\mathfrak e_2(x,0)$ and $v=\mathfrak e_2(x,\chi)$ as in~\eqref{eq:periodic}, the estimates at infinity imply
\[
 d_xv=0,\qquad T_sv=gv,\qquad g=s-s_2,\qquad
 |v|\asymp |x|^{-A_2},\qquad |v^\vee|\asymp |x|^{A_2},
\]
where $v^\vee$ is the dual vector taking the value $1$ on $v$ and annihilating the complementary scattering eigenline bundle. Since the slope is zero, the frame is single-valued throughout the exterior region. For a closed pair $(u_1,u_2)$ smooth off the singularities, let $a_i$ denote the circle average of $v^\vee(u_i)$. The commuting operators preserve the splitting, so
\[
 2\partial_{\bar x}a_2=g a_1.
\]
At a simple root of $g$, the average of the coefficient of $T_s f$ in the periodic frame vanishes for every periodic $f$. By~\eqref{eq:Hj}, the coordinate in the initial frame is therefore the value of $a_2$ at the root. In the pencil presentation the same scalar is the coefficient of $He_0$. This generator is nonzero at $\xi=0$ on the branch with $\ell_2=0$, since the modification of $G$ at infinity occurs on the other branch and $H=w_2G$ on this one. Thus the corresponding local generator of $\mathcal T(-D_x)$ has coordinate $\xi$ in the frame on the initial graph.

\smallskip
\noindent\textit{(i) Nonzero graded residue.}\enspace Suppose $\mu_2=2c_1/\beta\ne0$. Writing $m_*=\mu_2/(2\pi)$, we have $\Delta=m_*\xi+O(\xi^2)$ on the branch tending to infinity. The corresponding root $x_s$ has modulus $R\asymp\varepsilon^{-1}$. For a sufficiently small fixed $r_0>0$, the disk $|x-x_s|<2r_0R$ lies in the exterior region, and the analytic expansion in $\xi$ implies $|g|\asymp |x-x_s|/R^2$ on this disk. Take a cutoff $\chi_{\mathrm{cut}}$ supported in this disk and equal to $1$ on the disk of half the radius, with $|\dd \chi_{\mathrm{cut}}|\le C/R$. A representative for the scalar value $J$ there is
\[
 \left(\frac{2\partial_{\bar x}\chi_{\mathrm{cut}}}{g}\,Jv,\ \chi_{\mathrm{cut}}Jv\right)
\]
with the first entry extended by zero off the transition annulus. The pair has norm at most $CR^{1-A_2}|J|$. For the reverse bound, we apply the Cauchy integral formula with the $\dbar$ term to $\chi_{\mathrm{cut}}a_2$ at $x_s$. The product of the kernel and $\partial_{\bar x} \chi_{\mathrm{cut}}$ has $L^2$ norm $O(R^{-1})$, as does $\chi_{\mathrm{cut}}g/(x-x_s)$. It follows that $|J|\le CR^{A_2-1}\|(u_1,u_2)\|_2$ for the harmonic representative. The lattice generator evaluates to $\xi(x_s)$, so its norm is comparable to $\varepsilon^{A_2}$.

The bounded root at $\zeta=w/c_*=1$ is $x_b=(B_*+J_*d-yz)/\mu_2$. Since $\partial_x(F/c_*)=-\mu_2\ne0$ there, the bounded branch is a graph over $s$ and the pencil has rank one on the graph. Both conclusions hold even if $x_b$ is the projection of a singularity or if the projection of the curve to $x$ ramifies there.

On a fixed small disk about $x_b$, choose a local section of $E_+$ generating the quotient on the bounded branch. If $x_b$ is the projection of a singularity, both heights are constant on a sufficiently small disk by Lemma~\ref{lem:cuts}. Otherwise we may pass to constant heights by local transport. We can choose a transition annulus disjoint from all projections and all roots for $s$ near $s_*$, including $s=s_*$. On this annulus the periodic ordinary differential equation yields a uniformly bounded inverse for $T_s$. As in the proof of surjectivity in Proposition~\ref{prop:singcircle}, we thus obtain a representative of bounded norm whose second component is supported near the terminal section.

For the reverse bound, let $h_s$ be the harmonic representative of any linear combination of the two generators. The disk on the initial section and the circles over its boundary lie in compact sets disjoint from the singularities. Interior estimates for $D_s^\dagger$ bound the suprema of the components of $h_s$ there by $C\|h_s\|_2$, uniformly in $s$. In a holomorphic frame on a slightly larger initial disk, the planar Cauchy right inverse gives initial values with the same bound because its kernel is locally integrable. Solving the two inhomogeneous circle equations over the boundary of the disk, we bound the representative in~\eqref{eq:twoarc} there by $C'\|h_s\|_2$. By Lemma~\ref{lem:Hopfprimitive} and transport through the modifications, the difference of the primitives is holomorphic on the full disk. The maximum principle therefore bounds the difference at the bounded root for each $s$. By the rank-one condition, evaluation in the quotient is a bounded row vector in the chosen terminal frame. Thus the coefficient of the generator on the bounded branch satisfies $|J_b|\le C''\|h_s\|_2$. Combining the estimates at both roots with the two choices of representatives, we obtain
\[
 \|h_s\|_2\asymp\varepsilon^{A_2}|J_\infty|+|J_b|,
\]
where $J_\infty$ is the coefficient of the generator that evaluates to $\xi(x_s)$. Since $x_s=m_*/\Delta+O(1)$ and $\dd\log w=2\pi\dd\Delta$, the residue of $\beta(x_s-x_{\mathrm{av}})\,\dd\log w$ is $\beta\mu_2/2=c_1$.

\smallskip
\noindent\textit{(ii) Vanishing graded residue.}\enspace If $c_1=0$, then $y+z=J_*$, so~\eqref{eq:excluded} and~\eqref{eq:angles} imply $0<Y_1<1$. For $B_*\in\mathcal B^\circ$ we have
\[
 s_2-s_*=\kappa_2\xi^2+O(\xi^3),\qquad
 \kappa_2=-\frac{B_*+J_*d-yz}{2\pi}=\frac{u}{2\pi\beta^2}\ne0 .
\]
To obtain the expansion, we multiply the equation in $\zeta=w/c_*$ by $\xi^2$. At $\zeta=1$ the coefficient of $\xi$ vanishes, whereas the coefficient of $\xi^2$ is $B_*+J_*d-yz$. The latter cannot vanish, since then $\zeta=1$ would be an entire component of the spectral curve. The ring $\C\{\xi\}$ is therefore free over $\C\{\Delta\}$ with basis $1,\xi$. In the frame on the initial graph the lattice is $\xi\C\{\xi\}$, so $\xi,\xi^2$ give a holomorphic basis of $E'$. For $0<\varepsilon\ll1$ there are two simple exterior roots with $|x|\asymp\varepsilon^{-1/2}$.

For a sufficiently large fixed $R_0$ and $R_\varepsilon=\varepsilon^{-1}$, take a cutoff $\chi_{\mathrm{cut}}$ supported in $R_0<|x|<2R_\varepsilon$ and equal to $1$ for $2R_0\le|x|\le R_\varepsilon$. The gradient of the cutoff is bounded by $C/R_0$ and $C/R_\varepsilon$ on the two transition annuli, respectively. After shrinking the punctured disk, we have $|g|\ge c(R_0)>0$ on the inner annulus and $|g|\ge\varepsilon/2$ on the outer one. For $j=1,2$ the compactly supported closed pair
\[
 \left(\frac{2\partial_{\bar x}\chi_{\mathrm{cut}}}{g}\xi^j v,\ \chi_{\mathrm{cut}}\xi^j v\right)
\]
represents the $j$th basis vector. Since $|v|\asymp |x|^{Y_1}$ and $|\dd \chi_{\mathrm{cut}}/g|$ is bounded on both annuli, the squared $L^2$ norm of this pair is bounded by $C(1+\int_{R_0}^{2R_\varepsilon}l^{2Y_1-2j+1}\dd l)$. In particular, the norms of the two pairs are $O(\varepsilon^{-Y_1})$ and $O(1)$, respectively.

For a lower bound valid for arbitrary coefficients, we take the smooth harmonic representative of $\gamma_1\xi+\gamma_2\xi^2$. For $p=1,\xi$ set
\[
 \mathcal R_p=\sum_{g(\mathfrak a)=0}
       \frac{p(\mathfrak a)a_2(\mathfrak a)}{g'(\mathfrak a)},
\]
where the sum is over the two exterior roots. Applying Stokes' theorem to $\chi_{\mathrm{cut}}p a_2\,\dd x/g$ outside small disks around the roots and using $2\partial_{\bar x}a_2=g a_1$, we obtain
\[
 |\mathcal R_p|
 \le C\left(\|\chi_{\mathrm{cut}}p|x|^{-Y_1}\|_{L^2_x}+
       \left\|\frac{(\partial_{\bar x} \chi_{\mathrm{cut}})p}{g}|x|^{-Y_1}\right\|_{L^2_x}\right)
       \|(u_1,u_2)\|_2 .
\]
We have used the estimate for the dual frame and the Cauchy--Schwarz inequality on the circle to control the coefficients. For $p=1,\xi$, the factors multiplying the norm of the pair are bounded by $C\varepsilon^{Y_1-1}$ and $C$, respectively. For $k=1,2,3$, the sum of the two residues of $\xi^k\dd x/g$ equals the difference of its contour integrals on the outer and inner circles, both taken counterclockwise and divided by $2\pi i$. By expansion at infinity with $\Delta\ne0$ fixed, the outer integral equals $\Delta^{-1}$ for $k=1$ and zero otherwise. The inner integral is analytic in $\Delta$, and for $k=3$ its value at zero is $-1/\kappa_2$. It follows that
\[
 \begin{pmatrix}\mathcal R_1\\\mathcal R_\xi\end{pmatrix}
 =
 \begin{pmatrix}\Delta^{-1}+O(1)&O(1)\\O(1)&\kappa_2^{-1}+O(\Delta)\end{pmatrix}
 \begin{pmatrix}\gamma_1\\\gamma_2\end{pmatrix}.
\]
After multiplying the first row by $\varepsilon^{1-Y_1}$ and the first column by $\varepsilon^{Y_1}$, we obtain a uniformly invertible matrix. Together with the upper bounds, this proves the two-sided estimate
\[
 \|(u_1,u_2)\|_2\asymp \varepsilon^{-Y_1}|\gamma_1|+|\gamma_2|.
\]
In the fiber of $\xi\C\{\xi\}$ modulo $\Delta$, multiplication by $\Delta x$ sends $\xi$ to $\kappa_2\xi^2$ and annihilates $\xi^2$. The trace of multiplication by $x$ is regular since the numerator of the root sum vanishes at $\zeta=1$. The residue of the trace-free spectral differential is therefore this nilpotent endomorphism multiplied by $2\pi\beta$, with image spanned by the second basis vector. In both cases, the Laurent expansions of the coefficients and the two-sided estimates determine the full growth filtration.
\end{proof}

\subsection{The normalized extension}

In types $D_1,D_2$ we denote the point with $x=\infty$ over $w=0$ by $P_{\mathrm{low}}$ and, in type $D_2$, the finite point over $w=\infty$ by $P_d$. In type $D_3$ we write $P_{\mathrm{high}}$ for the point with $x=\infty$ over $w=\infty$.

\begin{proposition}\label{prop:filtered}
Over $\mathcal B^\circ$ in types $D_1,D_2,D_3$ the normalized projected solution belongs to $\cH$. Its spectral line bundle on $\Sigma$ is
\begin{equation}\label{eq:filteredtwist}
 L_H=
 \begin{cases}
 L_{\mathrm{sl}}(D_w-D_x-P_{\mathrm{low}}) & D_1,\\
 L_{\mathrm{sl}}(D_w-D_x-P_{\mathrm{low}}+k_d P_d) & D_2,\\
 L_{\mathrm{sl}}(-D_x-K_{\mathrm{ang}}P_{\mathrm{high}}) & D_3 .
 \end{cases}
\end{equation}
The growth filtration in these extensions agrees with the parabolic filtration of Section~\ref{sec:spaces}.
\end{proposition}

\begin{proof}
The projected fields satisfy Hitchin's equations by Corollary~\ref{cor:projected}. Subtracting half the trace of the Higgs field times the identity preserves these equations, and the trace-free spectral differential is $\beta(x-x_{\mathrm{av}})\,\dd\log w$. The spectral line bundle of $E'$ before normalization is $L_{\mathrm{sl}}(D_w-D_x)$.

To determine the labels at the unramified wild poles, we expand the roots of~\eqref{eq:F}. In types $D_1,D_2$ the root tending to infinity at $w=0$ satisfies $x=c_*/w-y+O(w)$. At $\zeta=\infty$ the unbounded root satisfies
\[
 x=\begin{cases}
 a_* \zeta-d+O(\zeta^{-1}) & D_2,\\
 J_* \zeta+J_*-d+O(\zeta^{-1}) & D_3 .
 \end{cases}
\]
These expansions follow from~\eqref{eq:F} by subtracting the bounded root from $2x_{\mathrm{av}}$. In each case the unbounded root corresponds to the first polar part specified in Section~\ref{sec:spaces}.

At zero in types $D_1,D_2$, the exponents in the bounds of Lemma~\ref{lem:endweights} are $(A_2-1/2,-\theta_y)=(\theta_y,-\theta_y)$. Multiplying the first frame vector by $w$ raises its exponent to $1+\theta_y$ and subtracts $P_{\mathrm{low}}$ from the spectral divisor.

At infinity in type $D_2$, the corresponding exponents are $(1-\theta_d,\theta_d^\sigma)$, where $\theta_d^\sigma=\theta_d+k_d$ even when $y=d$. Multiplying the generator at $P_d$ by $(1/w)^{-k_d}$ restores the exponent $\theta_d$ and adds $k_dP_d$ to the divisor. By~\eqref{eq:cutdegree} and Lemma~\ref{lem:sl-pic}, $\deg E'=-1-k_d$, so $\deg E_H=(-1-k_d)-1+k_d=-2$.

In type $D_1$ the bounds at infinity already have exponents $1/4,3/4$. On the cover $\tau^2=1/w$ we may use $\tau$ as a uniformizer on the spectral curve. Since $\tau/\xi$ is a holomorphic unit, the same estimates hold for generators $\mathfrak v_1,\mathfrak v_2$ represented by $\tau,\tau^2$ times a local frame of $\mathcal T$. The eigenvectors $\mathfrak v_1\pm\tau^{-1}\mathfrak v_2$ have norms bounded by $C_\epsilon|\tau|^{1/2-\epsilon}$ for every $\epsilon>0$. By~\eqref{eq:D1} the corresponding eigenvalue one-forms have polar parts $\pm2\sqrt{b_H}\tau^{-2}\dd\tau$ up to exchange. In this case $\deg E_H=\deg E'-1=-2$, so $\deg L_H=\deg E_H+2=0$ in both types.

In type $D_3$, the exponents in the bounds of Lemmas~\ref{lem:endweights} and~\ref{lem:threshold-filtration} at $0,c_*,\infty$ are, respectively,
\[
 (-\theta_y,-\theta_z),\quad(-Y_1,0),\quad(1-\theta_d,\theta_d).
\]
We tensor by the flat parabolic line bundle of~\eqref{eq:flatline}, with underlying bundle $\cO_w(-1)$, and multiply the generator on the branch of slope $\ell_1$ at infinity by $(1/w)^{K_{\mathrm{ang}}}$. The resulting pairs of exponents are $(\alpha^H_j,1-\alpha^H_j)$ with
\[
 \alpha^H_0=(1-Y_0)/2,\qquad \alpha^H_1=(1-Y_1)/2,\qquad
 \alpha^H_\infty=1-\theta_d+K_{\mathrm{ang}}/2 .
\]
In particular, $\alpha^H_\infty-(Y_0+Y_1)/2=1+\theta_z-\theta_d=X_{\mathrm c}$. At zero the graded line labeled by $y$ is the quotient by the flag and has residue $\beta(y-z)/2=c_0$ and prescribed weight $\alpha^H_0$. Over $c_*$ the first generator in Lemma~\ref{lem:threshold-filtration} has prescribed weight $\alpha^H_1$. If the graded residues at a tame point vanish, the image of the residue is the line of higher weight by Lemmas~\ref{lem:endweights} and~\ref{lem:threshold-filtration}. For nonzero graded residues the eigenvalues determine the labels even when the weights coincide. Tensoring by the flat parabolic line bundle subtracts $D_w$ from the spectral divisor, and the additional factor at infinity subtracts $K_{\mathrm{ang}}P_{\mathrm{high}}$. Hence $\deg E_H=(K_{\mathrm{ang}}-1)-2-K_{\mathrm{ang}}=-3$ and $\deg L_H=-1$, as required in~\eqref{eq:filteredtwist}.

In a local coordinate $q$ at any puncture, each normalized generator satisfies $\|v\|\le C_\epsilon |q|^{\alpha-\epsilon}$ for every $\epsilon>0$, where $\alpha$ is its prescribed weight. The determinant metric is flat by the trace equation. Since the two weights sum to $1$, dividing the local determinant generator by $q$ at each puncture defines a line bundle of degree zero on $\PP^1$. The logarithm of the norm of a global holomorphic frame is harmonic off the punctures and bounded above by $C_\epsilon+2\epsilon\log(1/|q|)$ near each of them. For any $\delta'>0$, subtract $\delta'\log(r_0/|q|)$ from this logarithm on a punctured disk of radius $r_0$. Taking $2\epsilon<\delta'$, we see that the difference tends to $-\infty$ at the center. Applying the maximum principle on annuli and letting $\delta'\downarrow0$, we obtain a local upper bound independent of $q$. Thus the logarithm extends subharmonically across the punctures and is constant by compactness.

We express the frame vectors in a unitary frame after rescaling each by the corresponding factor $|q|^{-\alpha}$. The determinant of the resulting matrix is bounded above and away from zero in modulus. By the cofactor formula, the norm of the inverse matrix is at most $C_\epsilon |q|^{-\epsilon}$. These estimates recover the parabolic filtration of Section~\ref{sec:spaces} from growth, even in the nondiagonal frame at a nilpotent residue. For the ramified pair in type $D_1$, the same comparison holds on the cover, since the change from $|\tau|^{-1/2}\mathfrak v_1,|\tau|^{-3/2}\mathfrak v_2$ to $|\tau|^{-1/2}(\mathfrak v_1\pm\tau^{-1}\mathfrak v_2)$ has bounded entries and determinant of absolute value $2$.

The filtered Higgs bundle is stable since an invariant meromorphic line subbundle would split the irreducible spectral equation. The estimates show that the projected metric is adapted, and rescaling it by a positive constant makes its determinant metric agree with the prescribed one. By uniqueness in Lemma~\ref{lem:family-target}, $\cN$ represents the point of $\cH$ determined by~\eqref{eq:filteredtwist}.
\end{proof}

\subsection{The transform over \texorpdfstring{$\mathcal B^\circ$}{the open base}}
\begin{proposition}\label{prop:ordinary}
In types $D_1,D_2,D_3$ the normalized transform acts between the two relative Picard varieties over $\mathcal B^\circ$ by tensoring with a fixed line bundle on each fiber. The restrictions of $\cM$ and $\cH$ to this base are connected smooth real four-manifolds, and the transform is a homeomorphism for their analytic quotient topologies.
\end{proposition}
\begin{proof}
By Lemma~\ref{lem:positive}, every line bundle on $\mathcal Y_{B_*}$ of the degree determined by~\eqref{eq:degree-positive} arises from scattering data with positive modifications. The flag at a projection of multiplicity $m$ is unique, since the quotient of a free spectral module by $W$ is cyclic of length $m$. By Lemma~\ref{lem:sl-pic}, changing the initial graph and tensoring by the abelian monopole amount to fixed divisor twists, so the line bundle $L_{\mathrm{sl}}$ on $\Sigma$ parametrizes the scattering data.

On the Hitchin side, the spectral algebra for $\spH$ acts on $E_H$ and defines a line bundle of degree $\deg E_H+2$ on the same curve. Away from the poles the change $x\mapsto\beta(x-x_{\mathrm{av}})\dd\log w$ is affine with invertible linear part, and the induced birational map extends to an isomorphism of the two smooth models. Distinct eigenvalues determine the labeled summands. At a tame pole, a smooth ramification point forces a nonzero nilpotent residue with a unique flag, while at a ramified wild pole the module is cyclic. Conversely, the direct image of any line bundle of that degree carries the required filtered Higgs bundle structure. Irreducibility implies stability on both sides, and the determinant is fixed by the local data and rationality of the base curve. This proves bijectivity in~\eqref{eq:filteredtwist}. Since each twist is defined by marked points or a full inverse image, the twists are algebraic over $\mathcal B^\circ$. They pull back to the generic point of an algebraic arc meeting this open set, after a finite base change if needed to label the points.

The function $B_*$ is smooth on all of $\cM$. Indeed, for any fixed $w\in\wh X_n$ we recover $B_*$ from the characteristic polynomial of $P_s x|_{\wh E_s}$ by~\eqref{eq:F}, Lemma~\ref{lem:closedPauli} and Proposition~\ref{prop:singcircle}. On $\cH$ we recover $u$ by evaluating the quadratic differential. In each relative Picard variety we parametrize the tori by adding a fixed multiple of a section at infinity to the divisor of a moving point. This parametrization is bijective because every line bundle of degree $1$ on a smooth genus-one curve has a unique effective divisor. By Lemmas~\ref{lem:family-source} and~\ref{lem:family-target}, the resulting maps to the analytic quotients have smooth local representatives. Since the family of curves is proper over $\mathcal B^\circ$ and the quotients are Hausdorff, these continuous bijections are proper and hence homeomorphisms. Properness of the projections and connectedness of the base and fibers imply that the total spaces are connected. The dimension on $\cH$ follows by invariance of dimension.
\end{proof}

We write $\mathcal U=\cM$ and $\mathcal U_H=\cH$ in type $D_0$. For $n=1,2,3$ let $\mathcal U,\mathcal U_H$ denote the restrictions of $\cM,\cH$ to $\mathcal B^\circ$. In all four cases $\cN\colon\mathcal U\to\mathcal U_H$ is a bijection onto a connected smooth four-manifold.

\section{Green operator estimates}\label{sec:green}

By~\eqref{eq:singmixed}, the mixed curvature is controlled by the product $MG_s$ on $L^2$ spinors. Here $G_s$ acts via the inclusions $\cV\subset L^2\subset\cV^*$ and a horizontal monopole variation $h=(\alpha,\psi)$ defines the multiplier
\[
 M=M(h)=\delta_h D_s=-\psi-i\sum_{j=1}^3\sigma_j\alpha_j .
\]
We work at an arbitrary monopole over any $B_*$, allowing the constants to depend on the monopole and on $h$.

\subsection{Multiplication by a variation}
For $S$ sufficiently large we write $\mathcal A_S=\{S<|x|<2S\}\times S^1$. We use $\delta$ from~\eqref{eq:weight} and $\nabla^{(t)}=\nabla+it\,\dd\chi$.

\begin{lemma}\label{lem:green-products}
For every finite $p>\max(4,2/\delta)$, with $q'=2p/(p-2)$, the bounds
\begin{align*}
 \|M\|_{L^p_xL^2_\chi(|x|>S)}&\le C S^{-1-\delta+2/p},\\
 \|\varphi\|_{L^{q'}_xL^\infty_\chi}&\le C(\|\varphi\|_2+\|\nabla^{(t)}\varphi\|_2)
\end{align*}
hold for $\varphi\in\cV$. On each annulus with dyadic $S$,
\begin{equation}\label{eq:green1}
 \|M\varphi\|_{L^2(\mathcal A_S)}
 \le C S^{-\delta}\big(S^{-1}\|\varphi\|_{L^2(\mathcal A_S)}+\|\nabla^{(t)}\varphi\|_{L^2(\mathcal A_S)}\big).
\end{equation}
The constants are independent of $t$. Moreover, $M\in L^3(X)$ in all four cases and $M\in L^6(X)$ in type $D_0$.
\end{lemma}

\begin{proof}
The inclusion in Lemma~\ref{lem:closedPauli} gives $M\in L^3(X)$. In type $D_0$,~\eqref{eq:weight} and Kato's inequality imply $|M|\in W^{1,2}(\C\times S^1)\subset L^6$.

For the first estimate, the function $S_M(x)=\|M(x,\cdot)\|_{L^2_\chi}$ satisfies
\[
 \|S_M(S\,\cdot)\|_{H^1(1<|x|<2)}\le C S^{-1-\delta}.
\]
The rescaled $L^2$ norm is $S^{-1}\|M\|_{L^2(\mathcal A_S)}$ and Kato's inequality bounds the derivative norm by $\|\nabla^{\mathrm c} M\|_{L^2(\mathcal A_S)}$. Applying the planar Sobolev inequality, rescaling and summing over the exterior annuli proves the first bound. For the second, write
\[
 S_1(x)=\|\varphi(x,\cdot)\|_{L^2_\chi},\qquad
 S_2(x)=\|\partial_\chi |\varphi|(x,\cdot)\|_{L^2_\chi}.
\]
The one-dimensional inequality $\sup_\chi|\varphi|\le C\sqrt{S_1(S_1+S_2)}$ and H\"older's inequality for $2<q'<4$ yield
\[
 \|\varphi\|_{L^{q'}_xL^\infty_\chi}
 \le C\|S_1\|_{2q'/(4-q')}^{1/2}\|S_1+S_2\|_2^{1/2}
 \le C'(\|\varphi\|_2+\|\nabla^{(t)}\varphi\|_2),
\]
where we used the planar Sobolev inequality for $S_1$.

For~\eqref{eq:green1} we pull back $|M|$ and $|\varphi|$ to $\mathcal A_1$ by $(x,\chi)\mapsto(Sx,S\chi)$. Since $S$ is a large dyadic integer, the covering of the circle preserves its integral under pullback of functions. Only the planar variables contribute to the volume factor. By~\eqref{eq:weight} the pullback of $|M|$ has $H^1$ norm $O(S^{-1-\delta})$. Sobolev embedding and rescaling yield
\[
 \|M\|_{L^4(\mathcal A_S)}\le CS^{-1/2-\delta},\qquad
 \|\varphi\|_{L^4(\mathcal A_S)}\le C S^{1/2}
 \big(S^{-1}\|\varphi\|_{L^2(\mathcal A_S)}+\|\nabla^{(t)}\varphi\|_{L^2(\mathcal A_S)}\big).
\]
Multiplying the bounds proves~\eqref{eq:green1}. The estimates extend from test spinors to the form domain by completion.
\end{proof}

\subsection{The ends of the cylinder}

\begin{proposition}\label{prop:green-infinite}
As $|r|\to\infty$, uniformly in $t$ modulo $\Z$,
\[
 \|MG_s\|_{2\to2}\le C|r|^{-1}.
\]
On an end with $\ell_i r>0$, the inverse satisfies $\|G_s\|_{2\to2}\le CR$ for $R=\exp((2\pi r-v_i)/\ell_i)$. In type $D_0$ the sharper bounds on both ends are
\begin{equation}\label{eq:green}
 \|G_s\|_{2\to2}\asymp R,\qquad
 \|MG_s\|_{2\to2}\le C|r|^{-3/2},\qquad R=e^{\pi(|r|-v)} .
\end{equation}
On the negative end in type $D_3$, $\|G_s\|_{2\to2}\le C|r|^{-2}$.
\end{proposition}

\begin{proof}
Near each Dirac singularity $|\phi|\le C/\rho_{\mathrm D}$ by Lemma~\ref{lem:source-boundary}. For $f$ supported in a small ball there, Kato's inequality, the three-dimensional Hardy inequality and~\eqref{eq:posPauli} yield
\[
 |r|\|f\|_2\le\|(\phi-r)f\|_2+C\|\rho_{\mathrm D}^{-1}f\|_2
 \le C'Q_s(f)^{1/2}.
\]
Inserting a cutoff equal to $1$ on a smaller ball bounds $r^2$ times the integral of $|f|^2$ on that ball by $C Q_s(f)$ plus a constant times the integral of $|f|^2$ on the transition annulus. Since $\phi$ is bounded on this fixed annulus, the latter integral is at most $C|r|^{-2}Q_s(f)$ for large $|r|$. Thus a positive constant lower bound or a lower bound $cr^2$ for $(\phi-r)^2$ off the smaller balls extends, up to a constant, to a form bound on the whole region.

For $\|f\|_2=1$ write $f_s=G_s f$, so $Q_s(f_s)=\langle f,f_s\rangle$. On the negative end in type $D_3$ both eigenvalues of $\phi$ are bounded below outside the balls. Consequently $Q_s\ge cr^2\|\cdot\|_2^2$ and $\|f_s\|_2\le C|r|^{-2}$. The inhomogeneous Sobolev inequality of Lemma~\ref{lem:closedPauli} gives
\[
 \|Mf_s\|_2\le\|M\|_3\|f_s\|_6
 \le C\|M\|_3\big(\|f_s\|_2+\|\nabla^{(t)}f_s\|_2\big)
 \le C'|r|^{-1}.
\]

On every other end exactly one index satisfies $\ell_i r>0$. In the annulus $R/2<\rho<2R$, where $\rho=|x|$, we have
\[
 (\phi-r)^2\ge c(\rho-R)^2/R^2-C/R^2
\]
by the eigenvalue expansion $\phi_i=(v_i+\ell_i\log\rho)/(2\pi)+O(\rho^{-1})$ of Lemma~\ref{lem:source-boundary}. Outside $3R/4<\rho<3R/2$ and the smaller balls the potential has a fixed positive lower bound. For $f\in\cV$ we split $Q_s(f)$ using two smooth cutoffs whose squares sum to $1$ and whose gradients are $O(R^{-1})$. The first is supported in the larger annulus and equals $1$ on the smaller one. The product rule bounds the error by $CR^{-2}\|f\|_2^2$.

Write $\varphi$ for the product of $f$ with the first cutoff. On the larger annulus Kato's inequality bounds $\bigl|\partial_\rho|\varphi|\bigr|$ by $|\nabla_\rho\varphi|$. For $g=\sqrt{\rho}\,|\varphi|$ we have
\begin{align*}
 \int\bigl|\partial_\rho |\varphi|\bigr|^2\rho\,\dd\rho
 &=\int\left(|g'|^2-\frac{|g|^2}{4\rho^2}\right)\dd\rho,\\
 \int\left(|g'|^2+\frac{c(\rho-R)^2}{R^2}|g|^2\right)\dd\rho
 &\ge\frac{\sqrt c}{R}\int|g|^2\,\dd\rho .
\end{align*}
The first identity follows by integration by parts and the inequality by completing the square for $g'+\sqrt c\,(\rho-R)g/R$. Integrating in angle and $\chi$ and absorbing the errors of order $R^{-2}$ yields $Q_s(f)\ge c'R^{-1}\|f\|_2^2$.

In type $D_0$ the model potential vanishes at $\rho=R$ on the summand with $\ell_i r>0$. Choose $\vartheta$ so that $t-(b_i+\ell_i\vartheta)/(2\pi)\in\Z$, making a Fourier mode parallel for the twisted model derivative along the circle over $Re^{i\vartheta}$. In the local frame of~\eqref{eq:endmodel} we multiply this mode by a fixed smooth bump rescaled to the disk of radius $\sqrt R$ about $Re^{i\vartheta}$. The planar derivatives contribute $O(R^{-1})$ to the Rayleigh quotient. On the disk the circle coefficient and model Higgs field vary by $O(R^{-1/2})$, with smaller errors in the unitary frame of Lemma~\ref{lem:source-boundary}. The quotient is therefore at most $C/R$ uniformly in $t$, proving the reverse bound $\|G_s\|_{2\to2}\ge cR$.

On any end with $\ell_i r>0$ we have now shown that $\|f_s\|_2\le CR$ and $\|\nabla^{(t)}f_s\|_2\le C\sqrt R$. For any bounded real Lipschitz function $\chi_{\mathrm{cut}}$, testing the weak equation against $\chi_{\mathrm{cut}}^2 f_s$ gives
\begin{equation}\label{eq:green2}
 Q_s(\chi_{\mathrm{cut}} f_s)=\Rea\langle f,\chi_{\mathrm{cut}}^2 f_s\rangle+\|(\dd\chi_{\mathrm{cut}}) f_s\|_2^2 .
\end{equation}
Choose $0\le\chi_1\le1$ equal to $1$ for $\rho\le R/2$ and zero for $\rho\ge3R/4$, with derivative $O(R^{-1})$. Since the error term in~\eqref{eq:green2} is bounded, the constant lower bound for the form on this region implies $\|\chi_1 f_s\|_2+\|\nabla^{(t)}(\chi_1 f_s)\|_2\le C$. A second cutoff $0\le\chi_2\le1$ equals $1$ for $\rho\le\sqrt R$ and vanishes for $\rho\ge2\sqrt R$, with derivative $O(R^{-1/2})$. For large $R$, $\chi_1=1$ on the support of $\dd\chi_2$, whence
\[
 \|(\dd\chi_2) f_s\|_2^2\le CR^{-1}\|\chi_1 f_s\|_2^2\le C/R.
\]
On the support of $\chi_2$ the form has lower bound $cr^2$ by the inequality $\log\rho\le(\log R)/2+\log 2$ in the exterior and the preceding estimates on the compact region. Solving $cr^2\|\chi_2 f_s\|_2^2\le \|\chi_2 f_s\|_2+C/R$ and using~\eqref{eq:green2} again, we obtain
\[
 \|\chi_2 f_s\|_2\le C|r|^{-2},\qquad
 \|\nabla^{(t)}(\chi_2 f_s)\|_2\le C|r|^{-1}.
\]

Apply the mixed norm estimates of Lemma~\ref{lem:green-products} to $(M,\chi_1 f_s)$ on $\sqrt R<\rho\le R/2$ and $(M,f_s)$ on $\rho>R/2$. With $\delta_p=\delta-2/p>0$, the contributions to $\|Mf_s\|_2$ are bounded by $C R^{-(1+\delta_p)/2}$ and $C R^{-\delta_p}$, respectively, both exponentially small in $|r|$. On $\rho\le\sqrt R$ the inhomogeneous Sobolev inequality yields $\|M\|_3\|\chi_2 f_s\|_6\le C|r|^{-1}$ in all types. In type $D_0$ we have the stronger estimate
\[
 \|M\chi_2 f_s\|_2\le\|M\|_6\|\chi_2 f_s\|_2^{1/2}\|\chi_2 f_s\|_6^{1/2}
 \le C|r|^{-3/2}.
\]
This proves~\eqref{eq:green}.
\end{proof}

\begin{remark}
In the discussion following~\cite[(34), p.~22]{CK}, Cherkis and Kapustin state an $O(|r|^{-3/2})$ bound for the norm of $(D_s^\dagger D_s)^{-1}$. In type $D_0$ the test spinors near $\rho=R$ rule out this bound on the full $L^2$ space, where~\eqref{eq:green} shows exponential growth. Their curvature formula~\cite[(15)]{CK} involves the compression $P_sG_s\sigma_3P_s$ to $\ker D_s^\dagger$, to which the lower bound need not pass. For the mixed curvature~\eqref{eq:singmixed}, the mixed norm estimates of Lemma~\ref{lem:green-products} and the $L^6$ bound in type $D_0$ yield $\|MG_s\|_{2\to2}=O(|r|^{-3/2})$ even before projection.
\end{remark}

\subsection{Green operator estimates near \texorpdfstring{$w=c_*$}{w = c*} in type \texorpdfstring{$D_3$}{D3}}
With a real lift of $b_2$ we write $s_*=(v_2+ib_2)/(2\pi)$, so $e^{2\pi s_*}=c_*$. We use $\Delta=s-s_*$, $\varepsilon=|\Delta|$ and $h_\varepsilon=\varepsilon+\langle x\rangle^{-1}$, where $\langle x\rangle=(1+|x|^2)^{1/2}$.

\begin{proposition}\label{prop:green-puncture}
For every monopole of type $D_3$ and every horizontal variation $h$ there are constants $c,C,\gamma>0$ independent of $s$ such that for sufficiently small $\varepsilon>0$,
\[
 Q_s(\varphi)\ge c\bigl(\|\nabla^{(t)}\varphi\|_2^2+
                         \|h_\varepsilon\varphi\|_2^2\bigr),\qquad
 \|M(h)G_s\|_{2\to2}\le C\varepsilon^{-1+\gamma}
 \qquad(\varphi\in\cV).
\]
\end{proposition}

\begin{proof}
We first estimate the angular derivative, circle derivative and potential on each torus of fixed large radius $\rho$, with $\vartheta=\arg x$. On the summand of charge $\ell_2=0$ the periodic scattering frame yields a single-valued unitary frame. The three model operators in Lemma~\ref{lem:source-boundary} are
\[
 \rho^{-1}(\partial_\vartheta-iA_2),\qquad
 \partial_\chi+it-i\Ima\big(s_*+\rho^{-1}m_*e^{-i\vartheta}\big),
 \qquad r-\Rea\big(s_*+\rho^{-1}m_*e^{-i\vartheta}\big),
 \qquad m_*=\mu_2/(2\pi).
\]
All errors in the two unit tangent directions and in the potential, including the off-diagonal terms, are $o(\rho^{-1})$, while the growing potential controls the summand of charge $\ell_1$. For $\rho$ large and $\varepsilon$ small, the chosen lift of $s_*$ ensures a uniform spectral gap for all nonconstant Fourier modes in $\chi$ on the summand of charge zero. On its constant mode, the sum of the squared norms of the three operators applied to a section, multiplied by $\rho^2$, is the quadratic form of
\[
 H_{\mathfrak z}=(-i\partial_\vartheta-A_2)^2+
                |m_*e^{-i\vartheta}-\mathfrak z|^2,\qquad \mathfrak z=\rho\Delta .
\]
For $|\mathfrak z|\ge 2|m_*|+1$ the potential bounds $H_{\mathfrak z}$ below by $c(1+|\mathfrak z|^2)$. On the complementary closed disk the lowest eigenvalue is continuous by bounded perturbation. A zero eigenvector would be parallel and annihilated by the potential. Its constant positive modulus would force $m_*=\mathfrak z=0$, and periodicity would require $A_2\in\Z$. Yet $\mu_2=0$ implies $y+z=J_*$ and $c_1=0$, so~\eqref{eq:excluded} forces $\theta_y+\theta_z\notin\Z$. By~\eqref{eq:angles}, this gives~$0<Y_1<1$ and hence~$A_2=-Y_1\notin\Z$, a contradiction.

After decreasing $c$ we thus have $H_{\mathfrak z}\ge c(1+|\mathfrak z|^2)$ for all $\mathfrak z$. The bound depends only on the angular holonomy and dipole of the summand of charge zero, so it applies for every $B_*$. Dividing by $\rho^2$ controls $h_\varepsilon^2$ on the end, and enlarging the starting radius for the given monopole absorbs the $o(\rho^{-1})$ errors.

On a connected solid torus with an open annular region~$U$ near its boundary, the inequality
\[
 \|g\|_{L^2}\le C(\|\dd g\|_{L^2}+\|g\|_{L^2(U)})
\]
follows by subtracting the mean. With $U$ in the exterior region already controlled, apply the inequality to $g=|\varphi|$ and use Kato's inequality, first for test sections vanishing near the singularities and then by completion. Since $h_\varepsilon$ is bounded on the fixed solid torus and uniformly bounded below by a positive constant on $U$, the exterior estimate and $Q_s(\varphi)\ge\|\nabla^{(t)}\varphi\|_2^2$ imply the global form bound.

Choose $0<\gamma<\min(1,\delta,\sqrt{c/2})$ and $W_\gamma=\langle x\rangle^{-\gamma}$. Then $|\dd W_\gamma|\le\gamma h_\varepsilon W_\gamma$ and $\|W_\gamma/h_\varepsilon\|_\infty\le C\varepsilon^{-1+\gamma}$, by splitting at $\langle x\rangle=\varepsilon^{-1}$. For $\|f\|_2=1$ and $f_s=G_s f$ we apply~\eqref{eq:green2} with $W_\gamma$. Setting $\varphi=W_\gamma f_s$ and absorbing the derivative error, we obtain
\[
 \|\nabla^{(t)}\varphi\|_2+\|h_\varepsilon \varphi\|_2
   \le C\|W_\gamma/h_\varepsilon\|_\infty .
\]
On a fixed solid torus $W_\gamma^{-1}$ and $h_\varepsilon^{-1}$ are bounded uniformly in $\varepsilon$, so $M\in L^3$ and the local $L^6$ estimate for $\varphi$ control $Mf_s$ there by the same right-hand side. On $\mathcal A_S$, $W_\gamma^{-1}\le C S^\gamma$ and $S^{-1}\le C h_\varepsilon$. By~\eqref{eq:green1},
\[
 \|Mf_s\|_{L^2(\mathcal A_S)}
 \le C S^{\gamma-\delta}
 \left(\|h_\varepsilon \varphi\|_{L^2(\mathcal A_S)}
             +\|\nabla^{(t)}\varphi\|_{L^2(\mathcal A_S)}\right).
\]
Since $\gamma<\delta$, squaring and summing over the dyadic annuli yields $\|Mf_s\|_2\le C\varepsilon^{-1+\gamma}$.
\end{proof}

\begin{corollary}\label{cor:mixed-green}
For every monopole of type $D_n$, $0\le n\le3$, and every horizontal variation, the four mixed curvature components are square integrable on $\wh X_n$.
\end{corollary}
\begin{proof}
The two terms in~\eqref{eq:singmixed} are adjoints up to sign by duality between $\cV$ and $\cV^*$. Their Hilbert--Schmidt norms are bounded by $C\|MG_s\|_{2\to2}$ since $P_s$ has rank two and the spin matrices are constant. The components are smooth on compact subsets of $\wh X_n$ and square integrable at both ends by Proposition~\ref{prop:green-infinite}. At the additional puncture of type $D_3$, Proposition~\ref{prop:green-puncture} bounds the integral of their squared norms on $0<|s-s_*|<r_0$ by $C\int_0^{r_0}\varepsilon^{-1+2\gamma}\dd\varepsilon<\infty$ for sufficiently small $r_0$.
\end{proof}

\section{The differential and the metric}\label{sec:metric}

\subsection{Parallel transport and horizontal variations}
In all four types we write $X_1+iX_2=2\Phi/\dd s$ with $X_1,X_2$ Hermitian. For a fixed basepoint $w_0\in\wh X_n$, we consider finite tuples of loop holonomies at $w_0$ and values of $iX_j$ transported back to $w_0$ along paths from $w_0$ to the points of evaluation. All paths are piecewise smooth and compact, and we take the tuples up to simultaneous unitary conjugation.

\begin{lemma}\label{lem:separation}
These tuples distinguish points of $\cH$.
\end{lemma}

\begin{proof}
For each finite tuple, the unitary isomorphisms between the fibers at $w_0$ that intertwine its entries form a closed set. If all finite tuples agree up to conjugation, these sets have the finite intersection property. By compactness a single isomorphism intertwines all the matrices, and the loop identities ensure that its extension by parallel transport is independent of the path. The resulting unitary isomorphism preserves the fields and their growth filtrations and, after multiplication by a constant scalar of modulus $1$ to normalize the determinant, belongs to the weighted gauge group by Appendix~\ref{app:quotient}.
\end{proof}

\begin{corollary}\label{cor:Dzero-continuous}
In type $D_0$ the bijection $\cN\colon\cM\to\cH$ is continuous.
\end{corollary}

\begin{proof}
Along a convergent sequence of monopoles, the projected fields vary continuously in local frames on compact subcylinders by Lemma~\ref{lem:closedPauli}. At any fixed $w\in\C^*$, we recover $B=w+w^{-1}-\tfrac a2\tr((P_sx|_{\wh E_s})^2)$ by~\eqref{eq:curve}, so the base values converge. By Lemma~\ref{lem:proper}, every subsequence of the transforms has a convergent subsequence. In a Hitchin slice the finite tuples vary continuously by interior elliptic regularity and continuous dependence of parallel transport on the connection. Their limits therefore agree up to simultaneous unitary conjugation with the tuples of the transform of the limiting monopole. By Lemma~\ref{lem:separation}, every subsequential limit is that transform, so the full sequence converges.
\end{proof}

To compare derivatives along compact paths with derivatives in the weighted Coulomb slice, write the reduced connection as
\[
 \mathcal D=(\wh\nabla_r,\wh\nabla_t,iX_1,iX_2).
\]
Then $d_{\mathcal D}f=(\wh\nabla_r f,\wh\nabla_t f,[iX_1,f],[iX_2,f])$.

\begin{lemma}\label{lem:detect}
A smooth $L^2$ solution of the linearized Hitchin equations in Coulomb gauge on $\wh X_n$ is determined by the derivatives of the tuples with scalar commutant, taken modulo simultaneous unitary conjugation. A continuous map from a smooth manifold to $\cH$ is smooth if it admits local representatives depending smoothly on the parameters on compact subsets of $\wh X_n$.
\end{lemma}

\begin{proof}
Every matrix commuting with the full collection at $w_0$ extends by parallel transport to a parallel endomorphism commuting with the fields. Irreducibility forces this endomorphism to be scalar, and finite dimensionality of the matrix space implies that some finite tuple already has scalar commutant. On such tuples $\PU(2)$ acts freely, so a local slice for conjugation determines frames up to scalars. We evaluate all further entries in these frames and call the resulting entries normalized. On a Coulomb slice these entries are smooth by interior elliptic regularity and smooth dependence of parallel transport on the connection.

Suppose all normalized derivatives of a variation vanish. Then every matrix $\mathsf B$ in the collection has derivative $[Z,\mathsf B]$ for one skew-Hermitian matrix $Z$ determined modulo scalars by the initial tuple. Indeed, adjoining any further entry leaves only the same scalar freedom in the infinitesimal conjugation. For a path $\gamma$ from $w_0$ to $w'$ with transport $\mathsf T_\gamma$, set
\[
 f(w')=\dot{\mathsf T}_\gamma\mathsf T_\gamma^{-1}
       +\mathsf T_\gamma Z\mathsf T_\gamma^{-1}.
\]
For two such paths the commutator identity for the loop with transport $\mathsf T_{\gamma'}^{-1}\mathsf T_\gamma$ proves path independence. Varying a short terminal segment yields $\delta\wh\nabla=-\wh\nabla f$, while the identities for the transported fields imply $\delta(iX_j)=[f,iX_j]$. The variation is therefore $-d_{\mathcal D}f$, with $d_{\mathcal D}^*d_{\mathcal D}f=0$ by the Coulomb condition.

At each puncture, including $w=c_*$ in type $D_3$, use cylindrical coordinates $(l,\vartheta)$ with $l$ the negative logarithm of the local radius. By conformal invariance of the Dirichlet integral and parallel transport in $l$,
\[
 \|f(l,\cdot)\|_2\le\|f(l_0,\cdot)\|_2+
 (l-l_0)^{1/2}\|\wh\nabla_l f\|_{L^2(l\ge l_0)}.
\]
Dividing by $\sqrt l$ and letting first $l$ and then $l_0$ tend to infinity, we obtain $\|f(l,\cdot)\|_2=o(\sqrt l)$. Choose a cutoff $\vartheta_N$ equal to $1$ up to $l=N$, zero past $2N$, with derivative bounded by $C/N$ on each end. Testing the equation against $\vartheta_N^2f$ yields
\[
 \|\vartheta_N d_{\mathcal D}f\|_2^2\le 4\|f\dd\vartheta_N\|_2^2=o(1).
\]
Thus the variation vanishes, proving the first claim by linearity.

On a finite-dimensional Coulomb slice we can now choose real and imaginary parts of normalized entries whose differentials form a basis of the cotangent space. These functions define local coordinates, and by continuity the map takes values locally in one such chart. In these coordinates smooth dependence on the parameters follows from the transport equations along compact paths.
\end{proof}

\subsection{The mixed curvature}
Recall from~\eqref{eq:singmixed} that~$\mathfrak b_\ell(M)$ pairs the monopole variation~$M=\delta D_s$ with the operator variation~$\mathsf e_\ell$ in the~$\ell$th parameter direction. These directions are ordered as~$(r,t,\upsilon_1,\upsilon_2)$ in the proof of Corollary~\ref{cor:projected}.
\begin{proposition}\label{prop:horizontal}
On every open subset of $\cM$ on which the normalized projected solutions define a continuous map to $\cH$, the map is smooth. Its horizontal differential is represented by the four components in~\eqref{eq:singmixed} and intertwines $(I_3,I_1,I_2)$ with $(I,J,K)$.
\end{proposition}

\begin{proof}
As the monopole varies in a slice, projections of compactly supported spinors yield smooth local frames on compact subsets of $\wh X_n$ by Lemma~\ref{lem:closedPauli}. Since the flat twist and the scalar Higgs correction are independent of the monopole, smoothness follows from Lemma~\ref{lem:detect}.

For a horizontal variation $h=(\alpha,\psi)$, the linearized Bogomolny equation and the Coulomb condition are
\[
 \mathfrak B(h)=\operatorname{curl}_\nabla\alpha-\nabla\psi-i[\phi,\alpha]=0,\qquad
 \nu_0(h)=\operatorname{div}_\nabla\alpha-i[\phi,\psi]=0 .
\]
Substitution of~\eqref{eq:monmetric} gives $\mathfrak B(I_jh)=\mathbf e_j\nu_0(h)+\mathbf e_j\times\mathfrak B(h)$ and $\nu_0(I_jh)=-\mathfrak B_j(h)$. For $q_j=i\sigma_j$ we have
\[
 q_jq_k=-\delta_{jk}-\sum_a\epsilon_{jka}q_a,\qquad
 M(h)=-\psi-\sum_j q_j\alpha_j,\qquad M(I_jh)=M(h)q_j .
\]
As $G_s$ commutes with the spin matrices, the effect on~\eqref{eq:singmixed} is to replace $\mathsf e_\ell$ by $\mathsf e_\ell q_j^\dagger$. Writing $\mathfrak b_\ell=\mathfrak b_\ell(M(h))$, we obtain for $j=1,2,3$ the respective quadruples
\[
 (\mathfrak b_3,-\mathfrak b_4,-\mathfrak b_1,\mathfrak b_2),\qquad
 (\mathfrak b_4,\mathfrak b_3,-\mathfrak b_2,-\mathfrak b_1),\qquad
 (-\mathfrak b_2,\mathfrak b_1,-\mathfrak b_4,\mathfrak b_3).
\]
With $\gamma=\mathfrak b_1\dd r+\mathfrak b_2\dd t$ and $\dot\Psi=-i\mathfrak b_3\dd r+i\mathfrak b_4\dd t$, these are the actions of $J,K,I$ in~\eqref{eq:hmetric}.

Choose a frame parallel in the monopole direction for the projected connection and extend it in the two auxiliary directions by $\mathsf U_{\boldsymbol\upsilon}$ as in Corollary~\ref{cor:projected}. In this frame the mixed curvature is the derivative of the reduced connection. Both this variation and its transform under $I$ satisfy the linearized anti-self-duality equations of Corollary~\ref{cor:projected}. For the latter variation, linearizing $F_{12}+F_{34}=0$ yields $\sum_\ell[\mathcal D_\ell,\mathfrak b_\ell]=0$, the Coulomb condition for the original variation.

The variation is square integrable by Corollary~\ref{cor:mixed-green}. Its trace satisfies two scalar Cauchy--Riemann systems, so the corresponding harmonic one-forms extend across the punctures by the $L^2$ bound and Laurent expansion. Since these forms vanish on the sphere, the variation is trace free. In the parallel frame the mixed curvature and the quotient derivative induce identical derivatives of every normalized transport tuple, so their horizontal representatives agree by Lemma~\ref{lem:detect}.
\end{proof}

\subsection{A vertical deformation on a smooth spectral curve}
The map $\cN\colon\mathcal U\to\mathcal U_H$ is continuous by Corollary~\ref{cor:Dzero-continuous} and Proposition~\ref{prop:ordinary}, hence smooth by Proposition~\ref{prop:horizontal}. To compute the metric factor, we pair a variation of the spectral line bundle with a variation of the base coordinate using the holomorphic symplectic forms
\[
 \Omega_M=\omega_1^M+i\omega_2^M,\qquad \Omega_H=\omega_J^H+i\omega_K^H .
\]

The function $B_*$ on $\mathcal U$ is smooth by Lemma~\ref{lem:closedPauli} and Proposition~\ref{prop:singcircle}, since the characteristic polynomial at a fixed $w\in\wh X_n$ determines $B_*$ in~\eqref{eq:F}. Its image contains $\mathcal B^\circ$ by Section~\ref{sec:scatter}. By Sard's theorem we may choose a regular value in $\mathcal B^\circ$, a monopole over it and a real horizontal variation $h$ there with $\dd B_*(h)=1$. With $F_w$ and $F_x$ denoting the partial derivatives of $F$, the form
\[
 \varpi=-\frac{\dd x}{F_w}=\frac{\dd w}{F_x}
\]
generates the canonical bundle of the smooth compactification $\Sigma$ of~\eqref{eq:F} by adjunction for a curve of bidegree $(2,2)$. In type $D_0$ the form $\varpi$ equals $a\,\dd x/Y$ since $B=aB_*$.

For $j=x,w$ let $\iota_j$ be the deck involution of $p_j$. We choose a smooth nonnegative function $\gamma_\Sigma\not\equiv 0$ supported away from the ramification points and the fibers over the marked points of both projections, including their points at infinity. The support must also be disjoint from the images of this finite set under either involution and, in type $D_0$, under their product. Set
\begin{equation}\label{eq:vertical}
 \eta=\gamma_\Sigma\overline\varpi,\qquad
 \eta_j=\tfrac12(\eta-\iota_j^*\eta),\qquad
 \int_\Sigma\varpi\wedge\eta\ne0 .
\end{equation}
The integral is strictly positive after multiplication by $i$. For each projection $p_j$, the invariant form $\eta-\eta_j$ vanishes near the ramification points and descends to a smooth $(0,1)$-form on the sphere, hence is $\dbar$-exact. In particular $\eta_x$ and $\eta_w$ represent the same Dolbeault class, each with trace zero for its own projection, whether or not the involutions commute. In type $D_0$ the involutions $(x,w)\mapsto(x,w^{-1})$ and $(x,w)\mapsto(-x,w)$ commute and both negate $\varpi$, so averaging $\gamma_\Sigma$ over their group allows us to take $\eta_x=\eta_w$.

For a monopole variation $k=(\alpha,\psi)$ and a Hitchin variation $k'$ we use the complex components
\begin{equation}\label{eq:slots}
\begin{aligned}
 C_k&=\delta_k\nabla_{\bar x}=-\tfrac i2(\alpha_1+i\alpha_2),&
 W_k&=\delta_k T=-\psi-i\alpha_3,\\
 A_{k'}^{0,1}&=\delta_{k'}\wh\nabla^{0,1},&
 \Lambda_{k'}&=\delta_{k'}\spH .
\end{aligned}
\end{equation}
The direct image $p_{j*}\eta_j$ denotes diagonal multiplication by the forms on the local sheets, extended by zero off their support.

\begin{lemma}\label{lem:vertical}
There is a real tangent vector $\ell$ to the fiber of $B_*$ such that the horizontal representatives of $\ell$ and $\ell'=\dd\cN(\ell)$ differ in~\eqref{eq:slots} from
\[
 \big(U(x,\chi)(p_{x*}\eta_x)_{\bar x}U(x,\chi)^{-1},0\big),
 \qquad (p_{w*}\eta_w,0),
\]
respectively, by infinitesimal complex gauge transformations with bounded generators.
\end{lemma}

\begin{proof}
For small real $\tau_{\mathrm{var}}$, add $\tau_{\mathrm{var}} U(x,\chi)(p_{x*}\eta_x)_{\bar x}U(x,\chi)^{-1}$ to $\nabla_{\bar x}$, keeping $T$ fixed. The perturbation is periodic since its initial value commutes with $V$, and it commutes with $T$ by transport. In the spectral splitting this amounts to tensoring the scattering line bundle with the trivial smooth line bundle equipped with $\dbar+\tau_{\mathrm{var}}\eta_x$. On $\wh X_n$ add $\tau_{\mathrm{var}} p_{w*}\eta_w$ to $\wh\nabla^{0,1}$, keeping $\spH$ fixed. The perturbation commutes with $\spH$, so the holomorphicity equation persists and the Hitchin spectral line bundle is tensored with the line bundle defined by $\dbar+\tau_{\mathrm{var}}\eta_w$. Both perturbations have compact support and trace zero, hence preserve the filtrations and determinants.

On $X$ we recover the real fields from the Chern connection of $\nabla_{\bar x}$ for the fixed metric and the decomposition of the coefficient of $T$ into skew-Hermitian and Hermitian parts. The implicit function argument in the proof of Lemma~\ref{lem:family-source} applies to this smooth compactly supported deformation of commuting operators, since the two diagonal blocks are invertible on the same extended trace-free domain. The corresponding assertion on the Hitchin side follows from Lemma~\ref{lem:family-target}. In both cases the gauges depend smoothly on $\tau_{\mathrm{var}}$, equal the identity at zero and have bounded infinitesimal generators. The derivatives of the resulting solution curves in the Coulomb slices at zero are horizontal.

Since $\eta_x-\eta_w$ is $\dbar$-exact, the auxiliary holomorphic line bundles are isomorphic for every $\tau_{\mathrm{var}}$. The divisor twists in~\eqref{eq:dictionary} and~\eqref{eq:filteredtwist} are fixed on the fiber, so the two curves correspond under $\cN$. Differentiating at zero proves the lemma.
\end{proof}

\subsection{Comparison of the symplectic pairings}

\begin{proposition}\label{prop:localmetric}
The map $\cN\colon\mathcal U\to\mathcal U_H$ is a diffeomorphism satisfying~\eqref{eq:mainmetric}.
\end{proposition}

\begin{proof}
Both spaces have quaternionic dimension one by Section~\ref{sec:spaces}, Lemma~\ref{lem:proper} and Proposition~\ref{prop:ordinary}. By Proposition~\ref{prop:horizontal} the images of a real unit vector and its three rotations are mutually orthogonal and have equal norms. Thus the metric and the three forms pull back with the same smooth factor $a_{\mathrm{met}}=\frac14|\dd\cN|^2$. Since the forms are closed, $\dd a_{\mathrm{met}}\wedge\omega_3^M=0$. The factor is therefore locally constant, as wedging with $\omega_3^M$ in dimension four is an isomorphism from one-forms to three-forms. If it vanished on a component, the map would be constant there, contradicting injectivity. Hence $\cN$ is a bijective local diffeomorphism onto the connected manifold $\mathcal U_H$, and therefore a diffeomorphism with a single positive factor.

Write $h=(\alpha,\psi)$ and $h'=\dd\cN(h)$. Relative to $\dd x_1\wedge\dd x_2\wedge\dd\chi$ and $\dd r\wedge\dd t$, respectively, the integrands of $\Omega_M(h,\ell)$ and $\Omega_H(h',\ell')$ are obtained from~\eqref{eq:monmetric} and~\eqref{eq:hmetric} by antisymmetrizing the expressions
\[
\begin{aligned}
 \tr\big((\alpha_1+i\alpha_2)W_\ell\big)&=2i\tr(C_h W_\ell),\\
 4i\tr\big((A_{h'}^{0,1})_{\bar s}(\delta_{\ell'}\Psi)_s\big)
 &=-4\tr\big((A_{h'}^{0,1})_{\bar s}(\Lambda_{\ell'})_s\big),
\end{aligned}
\]
where we subtract the term with the variations interchanged in each row. In the second row we used $(\delta_{\ell'}\Psi)_s=i(\Lambda_{\ell'})_s$, since $\Phi=i\spH$ and $\Psi=\Phi+\Phi^\dagger$. With $\dd x\wedge\dd\bar x=-2i\,\dd x_1\wedge\dd x_2$ and $\dd\bar s\wedge\dd s=2i\,\dd r\wedge\dd t$, we obtain
\begin{align}
 \Omega_M(h,\ell)&=-\int_X\tr(C_h W_\ell-C_\ell W_h)\,\dd x\wedge\dd\bar x\wedge\dd\chi,\label{eq:om}\\
 \Omega_H(h',\ell')&=2i\int_{\wh X_n}
 \tr(A_{h'}^{0,1}\wedge\Lambda_{\ell'}-A_{\ell'}^{0,1}\wedge\Lambda_{h'}).\label{eq:oh}
\end{align}

The compactly supported representatives of Lemma~\ref{lem:vertical} can be used for $\ell,\ell'$ in these integrals. For a bounded complex gauge generator $Z$ the linearized equation $[\nabla_{\bar x},W_h]=[T,C_h]$ gives
\[
 \tr\big(C_h[T,Z]-[\nabla_{\bar x},Z]W_h\big)
 =\partial_\chi\tr(C_hZ)-\partial_{\bar x}\tr(W_hZ).
\]
We integrate using cutoffs whose gradients have bounded $L^2$ norm on $N<\rho<2N$ at infinity and $L^2$ norm $O(\epsilon^{1/2})$ on $\epsilon<\rho_{\mathrm D}<2\epsilon$ near each singularity. On the dual surface the gauge term inside the integral in~\eqref{eq:oh} is $-\dbar\tr(Z\Lambda_{h'})$ by linearized holomorphicity. The cylindrical cutoffs of Lemma~\ref{lem:detect} have gradients of $L^2$ norm $O(N^{-1/2})$. All errors tend to zero by Cauchy--Schwarz and square integrability of the variations.

At fixed $x$, differentiation of the circle transport gives
\[
 \delta_h V=-V\int_0^{2\pi} U(x,\chi)^{-1} W_h(\chi)U(x,\chi)\,\dd\chi .
\]
On a sheet in the support of $\eta_x$ let $\Pi(\chi)$ be its spectral projector transported by $U(x,\chi)$. Then
\[
 (\delta_h\log w)|_x=-\int_0^{2\pi}\tr(\Pi(\chi)W_h(\chi))\,\dd\chi .
\]
In the local spectral splitting for $p_w\colon\Sigma\to\PP^1_w$ along the support of $\eta_w$, the diagonal entries of $\Lambda_{h'}$ are the derivatives of the eigenvalue one-forms at fixed $w$. For the compactly supported representatives, $W_\ell=0$ and $\Lambda_{\ell'}=0$. Using $\tr(A_{\ell'}^{0,1}\wedge\Lambda_{h'})=-\tr(\Lambda_{h'}\wedge A_{\ell'}^{0,1})$ and taking traces sheet by sheet in~\eqref{eq:om} and~\eqref{eq:oh}, we obtain
\begin{align*}
 \Omega_M(h,\ell)&=-\int_\Sigma(\delta_h\log w)|_x\,\dd x\wedge\eta_x,\\
 \Omega_H(h',\ell')&=2i\int_\Sigma(\delta_{h'}\lambda)|_w\wedge\eta_w .
\end{align*}
Since $F_{B_*}=w$, $\dd B_*(h)=1$ and $x_{\mathrm{av}}$ is fixed, implicit differentiation gives
\[
 (\delta_h\log w)|_x\,\dd x=-\frac{\dd x}{F_w}=\varpi,\qquad
 (\delta_{h'}\lambda)|_w=-\beta\frac{w}{F_x}\dd\log w=-\beta\varpi .
\]
Integration against $\varpi$ has the same nonzero value for $\eta_x$ and $\eta_w$ by~\eqref{eq:vertical} and Stokes' theorem. Consequently
\begin{equation}\label{eq:constant}
 a_{\mathrm{met}}=\frac{\Omega_H(h',\ell')}{\Omega_M(h,\ell)}
                =2i\beta=\frac1{2\pi}.
\end{equation}
\end{proof}

In type $D_0$ the domain $\mathcal U$ includes the two nodal fibers. Theorem~\ref{thm:global} in this case follows from Propositions~\ref{prop:lattice}, \ref{prop:horizontal} and~\ref{prop:localmetric} and Corollary~\ref{cor:Hcomplete}.

\begin{remark}
For $D_0$ the skew-Hermitian convention with pairing $-2\tr$ and integration over the full circle $\{x\}\times S^1$ gives $2g_M$. For $a>0$ the characteristic equations agree with~\cite[(2)]{MW} upon setting $C^2=1/a$ and $K=B$ in the notation of Maldonado and Ward. With $\gamma=\delta\wh\nabla$ and $\varphi=2\Phi/\dd s$ we have $2\gamma_{\bar s}=\gamma_r+i\gamma_t$ and
\[
 4\tr(\gamma_{\bar s}\gamma_{\bar s}^\dagger)
 =-\tr(\gamma_r^2+\gamma_t^2),\qquad
 \tr((\delta\Psi_r)^2+(\delta\Psi_t)^2)
 =\tr(\delta\varphi\,\delta\varphi^\dagger).
\]
Thus the squared norm in~\cite[(7)]{MW} is $g_H/2$ on common horizontal variations. By~\eqref{eq:constant} the exact relation is $2g_M=8\pi\,\cN^*(g_H/2)$, in agreement with the asymptotic comparison following~\cite[(11)]{MW}.
\end{remark}

\section{Extension over the full base}\label{sec:global}

In types $D_1,D_2,D_3$ we extend the isometry over the full base $\mathcal B$, with $\dd u/\dd B_*=-\beta^2$ as in Section~\ref{sec:spaces}. The omitted fibers over $\mathcal B\setminus\mathcal B^\circ$ may be smooth, since Definition~\ref{def:ordinary} also excludes the values $-(x^{(j)})^2$. A dimension bound ensures that deleting these fibers leaves intrinsic distances unchanged, so completeness of $\cH$ yields a distance-preserving extension. To prove surjectivity, we approach each point of $\cH\setminus\mathcal U_H$ along an algebraic arc and apply stable reduction to the inverse scattering data with their flags.

\subsection{Spectral sheaves and flags}

\begin{lemma}\label{lem:small-bad}
The curves~\eqref{eq:positive} are reduced and connected of arithmetic genus one, and only finitely many are singular. Each fiber of $B_*\colon\cM\to\mathcal B$ is covered by the images of countably many smooth maps from manifolds of real dimension at most two.
\end{lemma}

\begin{proof}
By the calculation following Definition~\ref{def:ordinary}, the quartic $R(x)=(x^2+B_*)^2-4J_*P(x)$ has four simple roots for all but finitely many $B_*$. For every $B_*$, both points over infinity are smooth, and the double cover is reduced by generic separability and flatness over $\PP^1_x$. The decomposition $p_{x*}\cO_{\mathcal Y_{B_*}}=\cO\oplus\cO(-2)$ gives connectedness and the arithmetic genus.

For an invertible spectral sheaf, the quotient by $W$ at a root $x_0$ of $P$ is isomorphic to $\C\{x-x_0\}/(P)$. This cyclic module has a unique full flag on which $x-x_0$ lowers the filtration by one step. To classify the other stalks, take a local coordinate $v$ centered at a zero of $R$ of order $m$. Dividing $2W-(x^2+B_*)\Id$ by a holomorphic square root of the unit $R/v^m$ gives a traceless matrix $S$ with $S^2=v^m\Id$. For the largest integer $j$ such that $v^j$ divides $S$, we have $2j\le m$. The reduction of $S/v^j$ modulo $v$ is nonscalar, being nonzero and traceless. A cyclic vector for this reduction lifts to a vector which, together with its image under $S/v^j$, forms a basis. Hence the module is free of rank one over the algebra generated by $S/v^j$ with relation $(S/v^j)^2=v^{m-2j}\Id$. The quotient of this algebra by the original one has length $j$.

The spectral sheaf is therefore the direct image of a line bundle on one of finitely many partial normalizations $Y'$, with $\chi(\cO_{Y'})$ equal to the sum of the local integers $j$. If $Y'$ is connected and $j>0$ at some point, then $h^1(\cO_{Y'})=0$. If $Y'$ is disconnected, each component maps with degree one to the normal base $\PP^1_x$ and hence is isomorphic to it, so again $h^1(\cO_{Y'})=0$. By the exponential sequence, the line bundles on $Y'$ occur in countably many families of dimension $h^1(\cO_{Y'})$. For each Chern class we tensor a representative by exponentials of linear combinations of cocycles representing a basis of $H^1(\cO_{Y'})$.

The polynomial $P$ has at most one multiple root $x_0$, at which $\mathcal Q(E)_{x_0}$ has length at most three and can be generated by at most two elements. In the noncyclic case, multiplication by $x-x_0$ thus induces a nilpotent operator $N_{x_0}$ of Jordan type $(1,1)$ or $(2,1)$. In the first case the flags form a projective line. In the second, the two conditions $F_1=\operatorname{im}N_{x_0}$ and $F_2=\ker N_{x_0}$ define projective lines that meet in one point and together exhaust the flags. A varying flag therefore contributes at most one complex parameter, and only when the line bundles on $Y'$ form a discrete family.

Since the finite maps $Y'\to\PP^1_x$ are flat, the direct images of the line bundles are locally free on the product of the base curve with the parameter space. For an invertible spectral sheaf, the unique flag varies holomorphically, its steps being powers of the maximal ideal on the finite divisor tensored with the spectral line bundle. Otherwise the steps of the flags in each chart form subbundles of the constant family of stalks $\mathcal Q(E)_{x_0}$. On a reducible curve the only saturated invariant line subbundles come from the subsheaves supported on the individual components. Their degrees depend only on the multidegree and the partial normalization, since the subsheaf on either component of $Y'$ is the restriction of the line bundle twisted by the ideal of the scheme-theoretic intersection with the other component. The dimensions in~\eqref{eq:degree-positive} are constant in locally trivial families with fixed flags. Stratifying the flag charts by the dimensions of intersections with the two induced subspaces thus covers the stable objects by smooth parameter spaces of complex dimension at most one. The families yield smooth maps into $\cM$ by Lemma~\ref{lem:family-source}.
\end{proof}

\begin{lemma}\label{lem:targetarcs}
Every Hitchin fiber over $\mathcal B\setminus\mathcal B^\circ$ is covered by the images of countably many smooth maps from manifolds of real dimension at most two. Each point of such a fiber lies on an algebraic family of filtered Higgs bundles over a smooth pointed curve germ, with all other members in $\mathcal U_H$.
\end{lemma}

\begin{proof}
We first bound the dimensions of the fibers using spectral sheaves. For the prescribed polar divisor $D_H$, the line bundle $K_H=K_{\PP^1}(D_H)$ has degree two. The spectral curve in $K_H$ is defined by $\lambda^2=q_H(\zeta)\,\dd\zeta^2$. By the prescribed leading coefficients, the section of $K_H^2$ on the right is nonzero for every $u$, so the cover is reduced. The section has four zeros counted with multiplicity, one of which in type $D_1$ is a simple zero at the ramified pole. Over $\mathcal B^\circ$ the cover is birational to the smooth curve~\eqref{eq:positive} and hence smooth, since its arithmetic genus is one. As in Lemma~\ref{lem:positive}, the action of $\spH$ makes the bundle a module over $\cO\oplus K_H^{-1}$. The corresponding torsion-free sheaf has rank one on each component, and direct image with multiplication recovers the Higgs bundle.

At an unramified wild pole the two leading eigenvalues are distinct, whereas at the ramified pole the spectral curve is smooth with simple ramification. In both cases the prescribed parabolic weights on the eigenline bundles determine the filtration, by descent from the double cover in the ramified case. At a tame pole with distinct graded residues, the labeled eigenvalue determines the flag even when the two weights coincide. If both graded residues vanish, the residue matrix has square zero and, when nonzero, has a unique invariant line. For the zero matrix every flag is allowed, but the spectral sheaf cannot be locally free there, since a free stalk would give the regular module of the dual numbers on the fiber.

For fixed $u$, we apply the local calculation of Lemma~\ref{lem:small-bad} to this double cover, using $1/\zeta$ at infinity. Invertible spectral sheaves vary in one-dimensional families and determine all flags. On a nontrivial connected partial normalization $Y'$ we have $h^1(\cO_{Y'})=0$ and $\chi(\cO_{Y'})=1$, so the length calculation permits at most one point where the spectral sheaf fails to be locally free. For a disconnected partial normalization, both tame flags may vary, but the components carry independent scalar automorphisms. For a stable object, at least one flag line has nonzero projections to both summands, since otherwise the filtered Higgs bundle would split. By adjusting the ratio of the scalars in local bases, we can take this line to be spanned by $(1,1)$, leaving at most one parameter up to isomorphism. As on the monopole side, stability is constant after stratification by the multidegrees and the incidences of the invariant subbundles with the flags. Integer changes of extension at a pole with distinct eigenvalues can be made in the labeled eigenspaces throughout each family. The corresponding adapted solutions vary smoothly in local Coulomb slices by Lemma~\ref{lem:family-target}.

We construct the curve germ by comparing the dimension of a parameter space with that of its fibers over the omitted values. Choose $k$ large enough that the underlying bundle $E_H$ at the given point satisfies $H^1(E_H(k-1))=0$ and $E_H(k)$ is globally generated. Set $N=h^0(E_H(k))$ and fix a basis of $H^0(E_H(k))$. We work on the open subset of the Quot scheme of $\cO^N$ where the quotient is locally free, its twist by $\cO(-1)$ has vanishing first cohomology, and the quotient map induces an isomorphism on global sections. The kernel of the chosen quotient is $\cO(-1)^{N-2}$, since its zeroth and first cohomology vanish. The tangent and obstruction groups are the zeroth and first cohomology of $E_H(k+1)^{\oplus(N-2)}$, so at the chosen point the scheme is smooth of dimension $(N-2)(N+2)=N^2-4$.

For the universal bundle twisted back by $\cO(-k)$, adding a trace-free Higgs field with values in $K_H$ increases the local dimension by at least $\chi(\End_0 E_H\otimes K_H)=9$. To see this, twist the sheaf of fields by a sufficiently large effective divisor, obtaining a vector bundle of sections by cohomology and base change. Vanishing on the divisor recovers the original fields and imposes at most as many equations as the rank of the bundle of restrictions. The difference of the two ranks is the Euler characteristic above.

If there are $j$ tame poles, we include $u$ and one flag at each of these $j$ points as additional parameters. Invariance of each flag and the fixed eigenvalue on it impose two scalar equations per pole. The resulting quadratic differential already agrees with $q_H(\zeta)\,\dd\zeta^2$ at the tame poles, so equality everywhere imposes at most $5-j$ more equations since $K_H^2\simeq\cO(4)$. At an unramified wild pole the leading eigenvalues are distinct. In an \'etale neighborhood of the chosen point we can order the two branches by their leading coefficients, and equality of the quadratic differentials then fixes the labeled polar parts by expansion of the two square roots. At the ramified pole the simple zero forces a cyclic stalk and the required formal type. Each local component of the incidence scheme therefore has dimension at least
\[
 N^2-4+9+1+j-2j-(5-j)=N^2+1.
\]

For fixed $u$, consider all spectral sheaves and flags, without imposing stability, together with a basis of sections. On the open set with the required generation and vanishing properties the sections form a vector bundle of rank $N$ by base change. For a connected partial normalization the common scalar on the line bundle acts freely on the basis without changing the quotient presentation, leaving at most $1+N^2-1=N^2$ parameters. For two disjoint components we allow both flags to vary, and the independent scalars on the components act simultaneously on the flags and the basis. The action on the basis is free because the sections generate the bundle. The bound is therefore $2+N^2-2=N^2$ even for objects with nonscalar automorphisms. These counts hold on local transverse slices in the bundles of bases.

It follows that the locus over the finite set $\mathcal B\setminus\mathcal B^\circ$ is covered by countably many holomorphic images of complex dimension at most $N^2$. Fix a reduced component through the chosen point. In a local embedding of the incidence scheme in $\C^M$, a suitable linear projection gives local coordinates near a smooth point of the component. Since the component has dimension at least $N^2+1$, the projections of the countably many holomorphic images have measure zero by Sard's theorem. The locus over $\mathcal B\setminus\mathcal B^\circ$ thus has strictly smaller dimension on the component.

General local hyperplanes through the chosen point cut the component down to a curve and its intersection with the omitted fibers down to dimension zero. We obtain the required algebraic family by normalizing a branch through the point and pulling back the universal objects. The determinant identification extends locally, since the relative Hom line bundle between the two determinants has degree zero on every projective line fiber and evaluation from its direct image is an isomorphism. At a tame pole with distinct graded residues, any required change of extension uses the labeled eigenspaces. When the graded residues vanish, the incidence data already include the flag. Away from the marked point the objects are stable by irreducibility of their spectral curves.
\end{proof}

\subsection{Stable reduction on the monopole side}

For the reference section $\chi=2\pi\sigma_0$ of Lemma~\ref{lem:positive}, all weights $1-\tilde\theta_j$ in~\eqref{eq:degree-positive} lie in $(0,1)$. This strict bound controls the change of degree under elementary modifications in the special fiber.

\begin{lemma}\label{lem:arc-reduce}
Let~$R_0$ be the local ring of a smooth complex algebraic curve at a closed point, and let~$B_*\in R_0$. If the geometric generic fiber of~\eqref{eq:positive} is smooth, every flagged object of Lemma~\ref{lem:positive} with the prescribed data over $\operatorname{Frac}(R_0)$ extends over $R_0$ with stable special fiber.
\end{lemma}

\begin{proof}
We first extend the spectral action and the filtration at infinity. Let~$\varepsilon$ be a uniformizer of $R_0$. Extending the splitting of the generic direct image into line bundles on $\PP^1_{\operatorname{Frac}(R_0)}$ yields an initial lattice $\mathcal E$ on $\PP^1_{R_0}$. We enlarge this lattice to $\mathcal E+W\mathcal E(-2)$ inside $\mathcal E[1/\varepsilon]$. By the quadratic relation, $W(\mathcal E+W\mathcal E(-2))\subset(\mathcal E+W\mathcal E(-2))(2)$. The double dual of the enlarged lattice is locally free on the regular surface $\PP^1_{R_0}$ and inherits multiplication by $W$. We again denote this bundle by $\mathcal E$. The trace and determinant of multiplication agree with the prescribed sections on the generic fiber and hence everywhere. In the coordinate $\xi=1/x$ at infinity, the discriminant
\[
 (1+B_*\xi^2)^2-4J_*\xi^4P(1/\xi)
\]
of $\xi^2W$ has a unique square root congruent to $1$ modulo $\xi$ in $R_0[[\xi]]$. The two spectral idempotents therefore split the formal completion along infinity and commute with reduction, so the prescribed filtration levels extend on the respective summands. Over a small analytic neighborhood of the marked parameter, the same square root is holomorphic near the infinity section.

We next extend the flags. On~$\C_x$ the torsion quotient $\mathcal Q(\mathcal E)=\mathcal E/W\mathcal E$ is annihilated by $P$ and hence finite over $R_0$. Since the determinant remains nonzero modulo $\varepsilon$, multiplication by $W$ remains injective after reduction. Thus the quotient has no $\varepsilon$-torsion and is free over $R_0$. Only the affine roots of $P$ contribute to this quotient. The additional zero of $x^{-2}W$ at infinity has order $4-n$ and lies on the branch of charge $n-2$. In the summand over each root of $P$, intersecting the generic flag steps with the free module extends the flag by direct summands over $R_0$. The lowering relations persist by saturation, and the total degree of the special fiber is unchanged.

If the special fiber $E$ is unstable, choose a saturated invariant line subbundle $K\subset E$ with $D(K)>0$ and set $Q=E/K$. Viewing $Q$ as a sheaf supported on the special fiber, we form the locally free invariant kernel $\mathcal E_{\mathrm{new}}$ of $\mathcal E\to Q$. In a local basis lifting one adapted to $K$, the modification multiplies the complementary vector by $\varepsilon$. The special fiber $E_{\mathrm{new}}$ of the modified bundle fits into
\begin{equation}\label{eq:reduce-lines}
 0\longrightarrow Q\longrightarrow E_{\mathrm{new}}\longrightarrow K\longrightarrow0,
\end{equation}
where the first arrow is multiplication by $\varepsilon$ on lifts.

To check strictness of~\eqref{eq:reduce-lines} for the flags, apply the snake lemma to multiplication by $W$ on the modification sequence. Since $W$ is injective on $Q$, we have
\[
 \mathcal Q(\mathcal E_{\mathrm{new}})=\ker\big(\mathcal Q(\mathcal E)\longrightarrow\mathcal Q(Q)\big).
\]
For each $i$, the intersection of this kernel with $F_i\mathcal Q(\mathcal E)$ is the saturated extension of the generic step, since the quotient of the kernel by the intersection embeds in the free module $\mathcal Q(\mathcal E)/F_i\mathcal Q(\mathcal E)$. By definition of the quotient flag, the image of $F_i\mathcal Q(\mathcal E)$ in $\mathcal Q(Q)$ is $F_i\mathcal Q(Q)$. Tensoring the resulting exact sequence $0\to F_i\mathcal Q(\mathcal E_{\mathrm{new}})\to F_i\mathcal Q(\mathcal E)\to F_i\mathcal Q(Q)\to0$ with $R_0/(\varepsilon)$ and using the associated long exact sequence of $\operatorname{Tor}$ groups, we obtain
\[
 0\longrightarrow F_i\mathcal Q(Q)\longrightarrow F_i\mathcal Q(E_{\mathrm{new}})\longrightarrow F_i\mathcal Q(K)\longrightarrow0.
\]
The choice of $\varepsilon$ identifies the left term with $\operatorname{Tor}_1^{R_0}(F_i\mathcal Q(Q),R_0/(\varepsilon))$, and the connecting map multiplies a lift by $\varepsilon$, as in~\eqref{eq:reduce-lines}. The right term is the kernel of $F_i\mathcal Q(E)\to F_i\mathcal Q(Q)$ on the original special fiber. At infinity the two spectral projectors preserve the extensions. Thus the outer terms of~\eqref{eq:reduce-lines} retain their degrees and $D(Q)=-D(K)<0$.

We compare the destabilizing degrees before and after modification. Suppose~$K'\subset E_{\mathrm{new}}$ is a saturated invariant line subbundle with $D(K')>0$. The composite $K'\to K$ is nonzero, since otherwise saturation would force $K'=Q$. This map intertwines multiplication by $W$, so the two line bundles have the same eigenvalue and the same filtration level at infinity. Set $\ell=\deg K-\deg K'\ge0$ and $T_{\mathrm{aff}}=(K/K')|_{\C_x}$. Applying the snake lemma to multiplication by $W$ on the affine restriction of $0\to K'\to K\to K/K'\to0$ yields
\[
 0\longrightarrow\ker(W|_{T_{\mathrm{aff}}})\longrightarrow\mathcal Q(K')
 \longrightarrow\mathcal Q(K)\longrightarrow\coker(W|_{T_{\mathrm{aff}}})\longrightarrow0 .
\]
The middle map respects the increasing flags. At a root $x_0$ of $P$, write $k_{x_0}$ for the dimension of the kernel of this map on stalks. Each step then satisfies $\dim F_i\mathcal Q(K')_{x_0}\le\dim F_i\mathcal Q(K)_{x_0}+k_{x_0}$. For the weights $1>a_1>\cdots>a_m>0$ at $x_0$, ordered as in Lemma~\ref{lem:positive}, we have
\[
 \sum_{i=1}^m a_i\dim(F_i/F_{i-1})=a_m\dim F_m+\sum_{i<m}(a_i-a_{i+1})\dim F_i .
\]
Thus the weighted sum increases by at most $a_1 k_{x_0}$ from $K$ to $K'$. Since $\sum_{x_0}k_{x_0}\le\operatorname{length} T_{\mathrm{aff}}\le\ell$, formula~\eqref{eq:degree-positive} implies
\[
 D(K')-D(K)\le -\ell+\ell\max_j(1-\tilde\theta_j)\le0 .
\]
Equality forces $\ell=0$ and equality of the dimensions at every step, hence an isomorphism of line bundles preserving the filtrations in both directions.

It remains to prove termination. If the modifications continued indefinitely, the successive degrees $D(K)$ would form a non-increasing sequence bounded below by $0$ and contained in finitely many translates of $\Z$, hence eventually constant. Starting at that stage, denote the successive lattices by $\mathcal E_j\subset\mathcal E_0$. At each local ring along the special fiber, lift a basis $e_1,e_2$ in which $e_1$ generates the initial destabilizing subbundle modulo $\varepsilon$. For $j\ge1$, the lattice $\mathcal E_j$ has a basis
\[
 e_1+\mathfrak t_j e_2,\quad \varepsilon^j e_2,\qquad \mathfrak t_1=0,\qquad \mathfrak t_{j+1}\equiv \mathfrak t_j\pmod{\varepsilon^j}.
\]
The new destabilizing subbundle maps isomorphically onto the preceding one, so in this basis it is the graph of a scalar modulo $\varepsilon$. Adding $\varepsilon^j$ times a lift of the scalar to $\mathfrak t_j$ gives the next basis. The images of $\mathcal E_j$ in $\mathcal E_0/\varepsilon^j\mathcal E_0$ therefore form compatible invariant line subbundles, on which multiplication defines compatible sections of $\cO(2)$ on $\PP^1_{R_0/(\varepsilon^j)}$. Their three coefficients determine a polynomial of degree at most two over $\C[[\varepsilon]]$ satisfying~\eqref{eq:positive}. Its existence would make the discriminant a square over $\C((\varepsilon))[x]$, whereas its four geometric roots are distinct. The process therefore terminates with a semistable special fiber, which is stable by Lemma~\ref{lem:positive}.
\end{proof}

\begin{lemma}\label{lem:arc-lift}
For each family in Lemma~\ref{lem:targetarcs}, applying $\cN^{-1}\colon\mathcal U_H\to\mathcal U$ away from the marked point yields a family that extends smoothly in $\cM$ across that point, after a finite change of parameter if necessary.
\end{lemma}

\begin{proof}
Let $R_0$ be the local ring at the marked point and $\mathbb K$ its fraction field. The pulled-back universal Higgs bundle defines a spectral line bundle over $\mathbb K$. The change of variables
\[
 W=a_*A(x)w,\qquad \lambda=\beta(x-x_{\mathrm{av}})\,\dd\log w
\]
is birational over $\mathbb K$ and extends to an isomorphism of the smooth projective curves over that field. We pull back the line bundle and undo the twists in~\eqref{eq:filteredtwist}, whose marked divisors are algebraic over $\mathcal B^\circ$. To label individual points if necessary, we normalize the parameter curve in a finite extension of $\mathbb K$ and take the local ring at a point above the marked point.

The passage from the initial section to the reference section of Lemma~\ref{lem:positive} is algebraic over the same field by Lemma~\ref{lem:sl-pic}. For $P_j^{\mathrm{tw}}=(x^{(j)},0)$ in the $(x,W)$ coordinates, the line bundle after tensoring with the abelian monopole and changing the section is
\[
 L_{\mathrm{sl}}\otimes p_x^* I_{\mathrm{tw}}\otimes
 \cO\Big(\sum_j(\theta_j^{\sigma_0}-\theta_j^\sigma)P_j^{\mathrm{tw}}\Big).
\]
Each forward crossing adds the point $P_j^{\mathrm{tw}}$, repeated according to the unique flag even when several singularities have the same projection. By Proposition~\ref{prop:ordinary} the resulting line bundle represents $\cN^{-1}$ in the model with positive modifications.

By Lemma~\ref{lem:arc-reduce}, the direct image of this line bundle, the action of $W$ and the flags uniquely determined on the generic fiber extend over the resulting local ring. The bundles, morphisms and flags are of finite presentation and hence spread out over a neighborhood of the marked point. By properness of the projective line over the parameter curve, we can shrink the neighborhood to ensure local freeness. After further shrinking, the isomorphisms over the fraction field extend over the punctured neighborhood, since their finitely many coefficients and those of their inverses are regular there. The central object is stable by construction, and the remaining spectral curves are smooth and integral. After tensoring by the inverse abelian monopole, we obtain the desired smooth extension by Lemma~\ref{lem:family-source}.
\end{proof}

\subsection{Distances and the projected connection}

\begin{proof}[Completion of the proof of Theorem~\ref{thm:global}]
We use $g_M/(2\pi)$ on $\cM$. By Proposition~\ref{prop:ordinary}, $\mathcal U$ and $\mathcal U_H$ are connected open four-manifolds. Lemmas~\ref{lem:targetarcs} and~\ref{lem:family-target} imply that $\mathcal U_H$ is dense in the smooth manifold $\cH$, so $\cH$ is connected of real dimension four. On the monopole side the real dimension is four by the deformation theory in Section~\ref{sec:spaces}. The finitely many omitted fibers have measure zero by Lemma~\ref{lem:small-bad}, so $\mathcal U$ is dense and $\cM$ is connected as well.

In either manifold $\mathcal P$, the intrinsic distance over $\mathcal B^\circ$ equals the restriction of the Riemannian distance. Join two points over $\mathcal B^\circ$ by a smooth path of length arbitrarily close to their distance in $\mathcal P$. Using a smooth orthonormal frame along the path, perturb it by the exponential map with a small vector in a ball $B\subset\R^4$ multiplied by a smooth function of time that vanishes at both endpoints and is positive in the interior. For $B$ small enough, the evaluation map $\mathsf E\colon B\times(0,1)\to\mathcal P$ is a submersion in the vector variable.

For any map $\mathsf F\colon S\to\mathcal P$ covering part of an omitted fiber in Lemma~\ref{lem:small-bad} or~\ref{lem:targetarcs}, the product map $\mathsf E\times\mathsf F$ is therefore transverse to the diagonal $\Delta_{\mathcal P}\subset\mathcal P\times\mathcal P$. Its inverse image of $\Delta_{\mathcal P}$ is a smooth manifold of dimension at most $4+1+2-4=3$, whose projection to $B$ has measure zero by Sard's theorem. Since there are only countably many such projections, arbitrarily small parameters avoid them all. The resulting paths stay over $\mathcal B^\circ$ and converge in $C^1$ to the original path.

By Propositions~\ref{prop:ordinary} and~\ref{prop:localmetric}, $\cN\colon\mathcal U\to\mathcal U_H$ therefore preserves the distances measured in the two moduli spaces. Since $g_H$ is complete by Lemma~\ref{lem:family-target}, there is a unique distance-preserving extension $\overline{\cN}\colon\cM\to\cH$.

For any point of $\cH\setminus\mathcal U_H$, take the family in Lemma~\ref{lem:targetarcs}. By Lemma~\ref{lem:family-target}, the associated solutions converge in a local Coulomb slice to a representative of the prescribed point. After the change of parameter in Lemma~\ref{lem:arc-lift}, if needed, the inverse family on the punctured disk converges in $\cM$. By continuity, $\overline{\cN}$ sends this limit to the given point. Thus $\overline{\cN}$ is surjective and hence a smooth Riemannian isometry by the Myers--Steenrod theorem. The identities for the ordered complex structures extend by continuity, as does the affine relation between the two base maps.

To compare $\overline{\cN}$ with the Dirac transform at a given monopole, take a sequence in $\mathcal U$ converging to it and choose representatives in local Coulomb slices on both sides. Fix a single basepoint $w_0\in\wh X_n$ for the entire sequence and its limit. At $w_0$, the projections $P_s$ vary continuously with the monopole by Lemma~\ref{lem:closedPauli}, so their ranges admit a continuous local unitary frame, obtained by projecting and orthonormalizing a basis at the limit. For the Hitchin representatives we likewise choose a continuous unitary frame at $w_0$. On compact subsets of $\wh X_n$ the projected connections and compressed multiplication operators depend smoothly on the monopole in local frames by the same lemma, and the scalar normalizations are independent of the monopole. Each tuple in Lemma~\ref{lem:separation} involves only finitely many compact paths, so its holonomies and the field values transported back to $w_0$ converge. The corresponding matrices on the Hitchin side converge by interior regularity. Since the tuples agree up to simultaneous unitary conjugation on $\mathcal U$, compactness of the unitary group gives the same conclusion for their limits.

As in the proof of Lemma~\ref{lem:separation}, the finite intersection property gives a single unitary isomorphism at the basepoint intertwining all the matrices. Parallel transport extends it to a unitary isomorphism of solutions on $\wh X_n$, which we multiply by a constant scalar of modulus $1$ if necessary to normalize the determinant. The Hermitian metrics determine the growth filtrations, so the isomorphism preserves them even at a tame pole where the residue matrix vanishes and the parabolic flag is extra data. Consequently the normalized Dirac transform, with its growth filtration, represents $\overline{\cN}$ on each omitted fiber and is the limit of transforms from $\mathcal U$ in the weighted quotient topology of $\cH$.

The normalized projected solutions now define a continuous map to $\cH$ on all of $\cM$. By Proposition~\ref{prop:horizontal}, the mixed curvature~\eqref{eq:singmixed} is the $L^2$ horizontal representative of the differential on every fiber. This completes the proof in types $D_1,D_2,D_3$.
\end{proof}

Proposition~\ref{prop:four-cycle} illustrates the role of the flags when all three Dirac singularities in type $D_3$ have the same planar projection. In that example the gluing parameters and flags describe the four rational components of a fiber of type $I_4$.

\section{Periods and realization}\label{sec:periods}

For an integral two-cycle $\Gamma$ in $\cM$ we use the normalized periods
\begin{equation}\label{eq:normalizedperiods}
 (r_\Gamma,Q_\Gamma)=\frac{1}{8\pi^3}\int_\Gamma(\omega^M_3,\omega^M_1+i\omega^M_2)
 =\frac{1}{4\pi^2}\int_{\cN_*\Gamma}(\omega^H_I,\omega^H_J+i\omega^H_K).
\end{equation}
The second equality follows from~\eqref{eq:mainmetric}. We use $\spH=-i\Phi$ and the order $(I,J,K)$ of~\cite[(2.1)--(2.3) and Section~3.1]{Cao}. In these conventions the alternating pairing of $\delta\wh\nabla^{0,1}$ with $\delta\spH$ in~\eqref{eq:oh} has coefficient $2i$, as in~\cite[(4.17) and Corollary~4.4]{Cao}. We transport the integral bases from the Hitchin side, with $F_{\mathrm{fib}}$ the class of a smooth fiber of the scattering map oriented by $I_3$.

\subsection{Integral markings}
We use real lifts of the angular parameters in both types $D_2$ and $D_3$. In $D_2$ we write $X_{\mathrm c}=1+\theta_y-\theta_d$ and $Y_{\mathrm s}=\theta_y+\theta_d$, and in $D_3$ we use $Y_0,X_{\mathrm c},Y_1$ from~\eqref{eq:angles}.

\begin{lemma}\label{lem:monopoleperiods}
The class $F_{\mathrm{fib}}$ has periods $(1,0)$ and generates the radical of the intersection form on $H_2(\cM;\Z)$. In type $D_0$ it generates the entire group. In the other types it extends to an integral basis with the periods in Table~\ref{tab:monopoleperiods}. The intersection matrices on the additional generators are $(-4)$, $-2\Id_2$ and the negative Cartan matrix of type $A_3$, in the order $D_1,D_2,D_3$.
\end{lemma}

\begin{table}[htbp]
\centering \caption{Periods in the spectral coordinates, with $2i\beta=1/(2\pi)$.}\label{tab:monopoleperiods}
\begin{tabular}{@{}cccc@{}}
\toprule
Type & Class & $r_\Gamma$ & $Q_\Gamma/(2i\beta)$\\
\midrule
$D_1$ & $\Gamma$ & $-1-2\theta_y$ & $-2y$\\
\addlinespace
$D_2$ & $\Gamma_1$ & $X_{\mathrm c}$ & $y-d$\\
      & $\Gamma_2$ & $Y_{\mathrm s}$ & $y+d$\\
\addlinespace
$D_3$ & $\Gamma_0$ & $Y_0$ & $y-z$\\
      & $\Gamma_{\mathrm c}$ & $X_{\mathrm c}$ & $z-d$\\
      & $\Gamma_1$ & $Y_1$ & $J_*-y-z$\\
\bottomrule
\end{tabular}
\end{table}

\begin{proof}
In type $D_0$,~\eqref{eq:D0} has the normalization of~\cite[Section~6.5]{Cao}. Multiplication of $\spH$ by a scalar $\upsilon$ with $|\upsilon|=1$ and $\upsilon^2p_0=|p_0|$ makes the two equal coefficients positive, fixes $\omega_I^H$ and rotates the other two forms. In this normalization a smooth fiber generates integral second homology and has Hitchin periods $(4\pi^2,0,0)$ by~\cite[(6.20)]{Cao}. Its self-intersection is zero. The orientation is preserved by $\cN$, so~\eqref{eq:normalizedperiods} gives the stated periods for every $a$.

For $n>0$ we reduce the leading coefficients to the positive values in~\cite[Table~3]{Cao}. Multiplying $\spH$ by a scalar $\upsilon$ of modulus $1$ preserves $g_H$ and $\omega^H_I$ and, by~\eqref{eq:oh}, multiplies $\omega^H_J+i\omega^H_K$ by $\upsilon$. A change of coordinate $\zeta'=\varrho\zeta$ preserves the ordered triple by conformal invariance of the $L^2$ pairing of one-forms. In $D_1$ the new coefficients are $\upsilon\varrho p$ and $\upsilon^2 b_H/\varrho$. Taking $\upsilon^3 p b_H=|p b_H|$ and $\varrho=(\upsilon p)^{-1}$ makes them $1$ and $|p b_H|$. In $D_2$ they are $\upsilon\varrho p_0$ and $\upsilon p_\infty/\varrho$. For $h_{\mathrm{sp}}=p_0p_\infty$ take $\upsilon^2h_{\mathrm{sp}}=|h_{\mathrm{sp}}|$ and $\varrho=\sqrt{|h_{\mathrm{sp}}|}/(\upsilon p_0)$. In $D_3$ we keep the three poles in place and take $\upsilon p=|p|$. The weights stay unchanged in all three cases. Each labeled residue is multiplied by $\upsilon$, so dividing the complex periods by $\upsilon$ on returning to the original triple restores the formulas in the original residues.

In $D_3$ we first impose the closed alcove condition
\begin{equation}\label{eq:periodalcove}
 Y_0,X_{\mathrm c},Y_1\ge0,\qquad Y_0+X_{\mathrm c}+Y_1\le1 .
\end{equation}
We transport the bases of~\cite[Propositions~6.2 and~6.3, Sections~6.8.2--6.8.3]{Cao} through these isometries and $\cN$. By~\eqref{eq:normalizedperiods} the fiber periods are $(1,0)$. In $D_1$ the weight $1+\theta_y$ and the residue $-\beta y$ give $(r_\Gamma,Q_\Gamma)=(-1-2\theta_y,-4i\beta y)$ by~\cite[(6.68)]{Cao}. In $D_2$ the real periods are $\alpha^H_0+\alpha^H_\infty-1$ and $\alpha^H_0-\alpha^H_\infty$, with $(\alpha^H_0,\alpha^H_\infty)=(1+\theta_y,1-\theta_d)$. The complex periods in~\cite[(6.69)]{Cao} become
\[
 2i(m_\infty-m_0)=2i\beta(y-d),\qquad -2i(m_0+m_\infty)=2i\beta(y+d).
\]
Changing $\theta_y$ by $1$ in $D_1$ changes the marked class by $-2F_{\mathrm{fib}}$. In $D_2$ shifts $n_0,n_\infty$ of the first weights $\alpha^H_0,\alpha^H_\infty$ change the marked classes by $(n_0+n_\infty)F_{\mathrm{fib}}$ and $(n_0-n_\infty)F_{\mathrm{fib}}$, respectively, when transported back to the initial space~\cite[Sections~6.6.4 and~6.7.4]{Cao}.

In $D_3$ we have $1-2\alpha^H_i=Y_i$ for $i=0,1$ and $\alpha^H_\infty=1-\theta_d+K_{\mathrm{ang}}/2$. Thus $\alpha^H_0+\alpha^H_1+\alpha^H_\infty-1=X_{\mathrm c}$. In the chain order of~\cite[(6.70)]{Cao}, the complex periods are
\[
 \big(4ic_0,2i(m-c_0-c_1),4ic_1\big)=2i\beta\big(y-z,z-d,J_*-y-z\big).
\]

To construct a marking for arbitrary admissible angles in $D_3$, we first show that an isometry of monopole moduli spaces can change which point carries negative charge. Let $\mathcal J$ be the set of three labeled points, with subscripts $y,z,d$ distinguishing the labels even when their planar coordinates agree. For $j\in\mathcal J$ let $L_j^{\mathrm{Dir}}$ be the positive Dirac line bundle with scattering function $x-x^{(j)}$. For a positive point $j$, tensoring by $L_d^{\mathrm{Dir}}\otimes (L_j^{\mathrm{Dir}})^{-1}$ changes the local charge pairs at $d$ and $j$ by $(1,1)$ and $(-1,-1)$ respectively, making $d$ positive and $j$ negative. The determinant line bundle acquires the square of the same tensor factor. Both scattering roots acquire the factor $(x-d)/(x-x^{(j)})$, so $a_*,c_*,J_*,B_*$ stay unchanged and the new denominator in the trace is $a_*(x-x^{(j)})$. The local charge calculation remains valid if $x^{(j)}=d$.

The two angular holonomy parameters~$A_1,A_2$ increase by $\theta_d-\theta_j$ modulo $\Z$. In particular $A_1$ becomes $1/2-\theta_j$ and $A_2$ becomes the sum of the two new positive angles modulo $\Z$. The traceless adjoint connection, commutators and horizontal variations are unchanged, and tensoring by the dual line bundle inverts the construction. Hence this isometry preserves the ordered triple and the oriented fiber class.

Choose real lifts $a\le b\le c\le a+1$ of the three angles. For each cyclic choice
\[
 (t_z,t_y,t_d)=(a,b,c),\quad(b,c,a+1),\quad(c,a+1,b+1)
\]
the last angle belongs to the negative point. With $Y_0=t_y-t_z$, $X_{\mathrm c}=1+t_z-t_d$ and $Y_1=k-t_y-t_z$, the inequalities~\eqref{eq:periodalcove} hold precisely when $k\in[t_z+t_y,t_z+t_d]$. The three intervals are
\[
 [a+b,a+c],\qquad[b+c,1+a+b],\qquad[1+a+c,1+b+c].
\]
After shifting the last interval by $-1$, the three intervals cover $[a+b,1+a+b]$. Hence one of the original intervals contains an integer $k$. The translation $\chi\mapsto\chi-\pi k$ of all three points preserves the centered angular holonomy because the leading summand has charge two once all modifications are positive. It acts isometrically on horizontal variations and preserves the triple $(I_3,I_1,I_2)$. Away from the projected points the circle transport changes by conjugation, so its meromorphic trace and determinant are unchanged. By~\eqref{eq:endmodel} the angular parameters in the new coordinates satisfy $A_1^{\mathrm{new}}\equiv A_1-k/2\equiv 1/2-(t_d-k/2)$ and $A_2^{\mathrm{new}}\equiv A_2$ modulo $\Z$. The lifts $t_j-k/2$ therefore satisfy~\eqref{eq:angles} with $K_{\mathrm{ang}}=0$ and leave all three real periods unchanged. The use of closed intervals allows equal angles at distinct projections.

To return to the original labels, write $\mathbf u_j$ for the coordinate vectors of $\Z^{\mathcal J}$ indexed by the three points. The three vectors
\[
 \mathbf u_y-\mathbf u_z,\qquad
 \mathbf u_z-\mathbf u_d,\qquad -\mathbf u_y-\mathbf u_z
\]
have the required Gram matrix for the negative Euclidean form. They form a basis of $\Lambda_3$ since their determinant has absolute value two and their coordinate sums are even. The marking in the alcove sends these vectors in the auxiliary labels to the three classes modulo $F_{\mathrm{fib}}$. We transport this marking back along the isometries, indexing the coordinates by the original points. For $\mathbf v\in\Lambda_3$ the periods of its class modulo the fiber satisfy
\[
 r(\mathbf v)\equiv\sum_j v^{(j)}\theta_j\pmod{\Z},\qquad
 Q(\mathbf v)=2i\beta\sum_j v^{(j)}(x^{(j)}-J_*/2).
\]
The common shift of angles contributes $-(k/2)\sum_j v^{(j)}\in\Z$. Taking the basis in the original labels and adding integral multiples of $F_{\mathrm{fib}}$ to its lifts gives the real periods in Table~\ref{tab:monopoleperiods}.

When $\theta_y+\theta_z\in\Z$, admissibility forces $c_1\ne0$. Passing from $Y_1=0$ to $Y_1=1$ increases $K_{\mathrm{ang}}$ by $1$ and changes the weights of~\eqref{eq:flatline} at $1,\infty$ by $1/2,-1/2$, respectively. These choices define different flat twists. The quotient periods above are unchanged, and the change in the third real period in the table is accounted for by adding $F_{\mathrm{fib}}$ to the lift.
\end{proof}

\subsection{The positions of the Dirac singularities}
We write $\mathcal J$ for the set of all singularity labels in each type and $\mathbf u_j$ for the corresponding coordinate vectors. Thus $\Lambda_n$ in Theorem~\ref{thm:periods} is the sublattice of $\Z^{\mathcal J}$ consisting of vectors with even coordinate sum. We use the negative Euclidean pairing on this lattice. The fiber periods imply that $Q$ and $r\bmod\Z$ descend to the quotient by $\Z F_{\mathrm{fib}}$.

\begin{proposition}\label{prop:positions}
There is an isometry $\Lambda_n\to H_2(\cM;\Z)/\Z F_{\mathrm{fib}}$ under which
\begin{equation}\label{eq:allperiods}
 r(\mathbf v)\equiv\sum_j v^{(j)}\theta_j\pmod{\Z},\qquad
 Q(\mathbf v)=2i\beta\sum_j v^{(j)}\bigl(x^{(j)}-\epsilon_3J_*/2\bigr).
\end{equation}
The exclusions in~\eqref{eq:excluded} are equivalent to nonvanishing of the period pair on every class of square $-2$. For $n\ge1$, with $J_*$ and this labeled marking fixed, $Q$ determines the planar projections. The real periods modulo $\Z$ determine the circular coordinates up to simultaneous translation by half a period.
\end{proposition}

\begin{proof}
For $n=0$ the quotient vanishes. For $n=1,2$ use the bases $-2\mathbf u_y$ and $(\mathbf u_y-\mathbf u_d,\mathbf u_y+\mathbf u_d)$, respectively. Each spans a sublattice of index two in the corresponding coordinate lattice and has the Gram matrix of Lemma~\ref{lem:monopoleperiods}. Mapping these vectors to the corresponding rows of Table~\ref{tab:monopoleperiods} gives~\eqref{eq:allperiods}. The proof of the lemma treats $n=3$.

A vector in $\Lambda_n$ has square $-2$ precisely when it is of the form $\pm\mathbf u_i\pm\mathbf u_j$ for $i\ne j$. Some lift has zero periods exactly when its complex period is zero and its real period is integral. For the difference of coordinate vectors this means that the two points agree. For their sum it means that their sum in $\C\times\R/\Z$ equals $(\epsilon_3 J_*,0)$. This is the nonvanishing condition in~\cite[Sections~6.7.1 and~6.8.3]{Cao} for $D_2,D_3$. The other two lattices have no roots.

Evaluation on $2\mathbf u_j$ determines $x^{(j)}$ and $2\theta_j\bmod\Z$. If two sets of angles have the same real periods modulo $\Z$, their differences are all equal by evaluation on $\mathbf u_i-\mathbf u_j$. Thus the common difference is $0$ or $1/2$ modulo $\Z$, and either shift preserves the periods modulo $\Z$ by the parity condition.
\end{proof}

\subsection{The end and the inverse period map}

\begin{proof}[Proof of Theorem~\ref{thm:periods}]
Completeness follows from Theorem~\ref{thm:global}, Lemma~\ref{lem:family-target} and Corollary~\ref{cor:Hcomplete}. For $D_3$ we use the isometry to the space in the closed alcove constructed in Lemma~\ref{lem:monopoleperiods}. It preserves $J_*$ and $B_*$, so the two Hitchin base coordinates differ by a constant. The four spectral parameters controlling the ends are
\[
\begin{array}{ll}
 D_0:\ h_0=p_0p_\infty=\beta^4 J_*, & D_1:\ \lambda_0=p b_H=\beta^3 J_*/2,\\
 D_2:\ h_{\mathrm{sp}}=p_0p_\infty=\beta^2 J_*/4,& D_3:\ p=\beta J_*/2 .
\end{array}
\]
We orient the lift of the separating circle in~\cite[Section~7.1, (7.8)]{Cao} so that the period $Z_A$ of $\lambda$ along it satisfies $Z_A\sim2\pi i\sqrt u$ on a sector. We take $R_{\mathrm{end}}=2|Z_A|\sim4\pi\sqrt{|u|}$. We can read off the additive constant of the end directly from the scattering curve. For $t_B^2=B_*$ and $x=t_B\check x$, the branch points of the double cover of $\PP^1_{\check x}$ are the zeros of
\[
 (\check x^2+1)^2-4J_* t_B^{-\nu}\prod_j (\check x-x^{(j)}/t_B),\qquad \nu=4-n.
\]
Near $\check x=\pm i$ the leading quadratic term of $(\check x^2+1)^2$ is $-4(\check x\mp i)^2$. The squared separation of the two roots there is therefore $-4J_*(\pm i)^n t_B^{-\nu}(1+o(1))$. For a cross ratio $\lambda_{\mathrm{cr}}$ with these two small differences in the numerator, the denominator tends to $\pm4$, so $\lambda_{\mathrm{cr}}^2\sim J_*^2 B_*^{-\nu}$. We denote by $\tau_{\mathrm{fib}}$ the period ratio of the smooth spectral curve in a symplectic basis adapted to the vanishing cycle. The Legendre formula
\[
 j=256\frac{(1-\lambda_{\mathrm{cr}}+\lambda_{\mathrm{cr}}^2)^3}
 {\lambda_{\mathrm{cr}}^2(1-\lambda_{\mathrm{cr}})^2}
\]
and $j(\tau_{\mathrm{fib}})=e^{-2\pi i\tau_{\mathrm{fib}}}+O(1)$ give
\[
 \Ima\tau_{\mathrm{fib}}=\frac{\nu}{\pi}\log R_{\mathrm{end}}+
 \frac{1}{\pi}\log\frac{16}{|J_*|}+o(1),
 \qquad R_{\mathrm{end}}\sim\sqrt{|B_*|}.
\]
This agrees with~\cite[(7.3), (7.5)--(7.7)]{Cao} since
\[
 16\pi^4|h_0|=8\pi^3|\lambda_0|=4\pi^2|h_{\mathrm{sp}}|=\pi|p|/2=|J_*|/16
\]
when the four leading parameters are evaluated at the same $J_*$. A constant translation of the base coordinate and the rotations of the spectral field used above preserve the leading radial asymptotics. By the comparison of the $L^2$ and semiflat metrics in~\cite[Theorem~1.3, Section~7.1 and Table~3]{Cao}, the metric $g_M/(2\pi)$ has the same $\nu$ and $\kappa_0$, with $L_{\mathrm{end}}=1$. In particular the area of a regular fiber is $4\pi^2$ for $g_M/(2\pi)$ and $8\pi^3$ for $g_M$.
For $D_0$ we have $J_*=a^{-2}$ and hence $\kappa_0=4v+\pi^{-1}\log16$.

To construct a right inverse, we first choose the leading coefficients. In type $D_0$ we take
\[
 v=\tfrac14(\kappa_0-\pi^{-1}\log16),\qquad b=1/2.
\]
Then $p_0=p_\infty>0$ and there are no further periods to prescribe. For the other three types the positive leading parameters in~\cite[Table~3]{Cao} are obtained by taking
\begin{equation}\label{eq:inverseleading}
\begin{array}{c|ccc}
 & \text{leading parameter} & a_* & c_* \\ \hline
 D_1 & \lambda_0=e^{-\pi\kappa_0}/(8\pi^3) & \lambda_0/\beta^2 & 2/\beta\\
 D_2 & h_{\mathrm{sp}}=e^{-\pi\kappa_0}/(4\pi^2) & 2\sqrt{h_{\mathrm{sp}}}/\beta & 2\sqrt{h_{\mathrm{sp}}}/\beta\\
 D_3 & p=2e^{-\pi\kappa_0}/\pi & 2p/\beta & 1 .
\end{array}
\end{equation}
For these choices $J_*=16\,i^{4-n}e^{-\pi\kappa_0}$ in all four types. The constants $v_1+ib_1=-\log a_*$ and $v_2+ib_2=\log c_*$ are defined modulo $2\pi i\Z$.

Write $(r,Q)$ for the prescribed periods on $\Z\mathbf f\oplus\Lambda_n$, where $\mathbf f$ maps to the oriented fiber class. The restrictions of $r$ and $Q$ to $\Lambda_n$ have unique real-linear extensions $\widetilde r,\widetilde Q$ to $\R^{\mathcal J}$. In the spectral coordinates of~\eqref{eq:allperiods} we set
\begin{equation}\label{eq:inverse-lattice}
 \theta_j=\widetilde r(\mathbf u_j)\bmod\Z,\qquad
 x^{(j)}=\epsilon_3J_*/2+\frac{\widetilde Q(\mathbf u_j)}{2i\beta}.
\end{equation}
Nonvanishing on the classes of square $-2$ implies~\eqref{eq:excluded}. For this right inverse choose angle representatives in~$[0,1)$ in~$D_1,D_2$. In~$D_3$ choose~$\theta_d\in[0,1)$ and lift the positive angles to~$(\theta_d-1,\theta_d]$. Order them as~$\theta_z\le\theta_y$, breaking ties by label and permuting the lattice coordinates with the labels. This gives the cyclic order in Definition~\ref{def:physical}. Choose~$Y_1\in[0,1)$ in~\eqref{eq:angles}, so that~$Y_1=0$ when~$\theta_y+\theta_z$ is integral.

We recover $Q$ and $r\bmod\Z$ by Proposition~\ref{prop:positions}. Choose a homomorphic lift $\mathfrak s$ of the quotient marking to $H_2(\cM;\Z)$, possible since $\Lambda_n$ is free. If $r^{\mathrm{act}}$ denotes the real period on $H_2(\cM;\Z)$, then $m(\mathbf v)=r(\mathbf v)-r^{\mathrm{act}}_{\mathfrak s(\mathbf v)}$ is integral. Replacing $\mathfrak s(\mathbf v)$ by $\mathfrak s(\mathbf v)+m(\mathbf v)F_{\mathrm{fib}}$ preserves all pairings and gives the prescribed real periods exactly. Since~$r^{\mathrm{act}}_{F_{\mathrm{fib}}}=1$, the corrected lift is independent of the initial lift~$\mathfrak s$. This constructs the right inverse for markings by lattice isometries fixing the oriented fiber class. In particular, the marking is purely homological and requires no choice of diffeomorphism preserving a chart at infinity.

For an individual metric we use the end coordinates and marking of the Hitchin realization theorem. We specify the lifts corresponding to the normalized parameters of~\cite[Table~3]{Cao}. For periods given in the standard end coordinates, the conversion to the spectral coordinates used in Table~\ref{tab:monopoleperiods} is
\[
 Q_\Gamma=e^{i\pi t_{\mathrm{end}}/\nu}Q_\Gamma^{\mathrm{model}},\qquad
 (t_{\mathrm{end}}(D_1),t_{\mathrm{end}}(D_2),t_{\mathrm{end}}(D_3))=(1/2,0,1/2).
\]
To verify the rotation of the complex periods, write $Z=-2iZ_A\sim4\pi\sqrt u$ on the double cover of the end. Since $B_*\sim16\pi^2u$ and $J_*=16i^\nu e^{-\pi\kappa_0}$, the Legendre formula gives
\[
 e^{2\pi i\tau_{\mathrm{fib}}}\sim\frac{J_*^2}{256 B_*^\nu},\qquad
 \Rea\tau_{\mathrm{fib}}=t_{\mathrm{end}}-\frac{\nu}{\pi}\arg Z+o(1)
\]
with the indicated lifts of the constant term modulo $\Z$. Passing to $e^{-i\pi t_{\mathrm{end}}/\nu}Z$ removes the constant. The spectral expression for the holomorphic symplectic form is linear in the differentials of the spectral periods~\cite[(4.21) and Section~7.1]{Cao}. Thus the model form acquires the same factor, and the inverse rotation acts on $Q_\Gamma^{\mathrm{model}}$ as displayed.

In type $D_3$ we move the real periods into the alcove~\eqref{eq:periodalcove} by the affine Weyl action of~\cite[Section~6.8.4]{Cao}. The same change of marking acts on the complex periods, which vanish on the fiber.

In $D_1$ all $(r_\Gamma,Q_\Gamma)\in\R\times\C$ are allowed, and we take
\[
 \theta_y=-\tfrac12(r_\Gamma+1),\qquad y=-Q_\Gamma/(4i\beta).
\]
For $D_2$ let $Q_j=Q_{\Gamma_j}$ for $j=1,2$. The two equations for the angles and the two for the projections in Table~\ref{tab:monopoleperiods} have the solution
\[
 (\theta_y,\theta_d)=\tfrac12(X_{\mathrm c}+Y_{\mathrm s}-1,\,1-X_{\mathrm c}+Y_{\mathrm s}),\qquad
 (y,d)=\frac{1}{4i\beta}(Q_1+Q_2,Q_2-Q_1).
\]
For $D_3$ write $Z_j=Q_{\Gamma_j}/(2i\beta)$ for $j=0,\mathrm c,1$. We choose
\begin{equation}\label{eq:inverseDthree}
 \begin{aligned}
 \theta_y&=(Y_0-Y_1)/2,&\theta_z&=-(Y_0+Y_1)/2,&\theta_d&=1+\theta_z-X_{\mathrm c},\\
 y&=(J_*-Z_1+Z_0)/2,&z&=y-Z_0,&d&=z-Z_{\mathrm c}.
 \end{aligned}
\end{equation}
In~\eqref{eq:inverseDthree} the differences between successive terms of $(\theta_z,\theta_y,\theta_d,1+\theta_z)$ are $Y_0,1-X_{\mathrm c}-Y_0,X_{\mathrm c}$. All are nonnegative by~\eqref{eq:periodalcove}, and $K_{\mathrm{ang}}=0$. The two equalities $y-z=Z_0$ and $J_*-y-z=Z_1$ recover the graded residues, while $z-d=Z_{\mathrm c}$ recovers the remaining complex period. In particular, if $c_i=0$ for $i=0$ or $1$, then $0<Y_i<1$ by the nonzero period condition on translates of $\Gamma_i$.

Before reduction modulo $\Z$, the angles above differ from the real lifts $\widetilde r(\mathbf u_j)$ in~\eqref{eq:inverse-lattice} by $-1/2$ in $D_1$ and by $(-1/2,1/2)$ in $D_2$. In each case this is a common half-period translation modulo $\Z$. It shifts the real periods of the lifts by integers and is separate from the gauge action. In $D_3$ we apply the same Weyl action to both sets of periods. Before reduction modulo $\Z$, the angles agree with $\widetilde r(\mathbf u_j)$ except that $\theta_d$ is larger by $1$. In each case the difference and sum conditions in~\eqref{eq:excluded} follow by evaluating the periods on the roots as in Proposition~\ref{prop:positions}.

In the three singular cases we choose the lifts $A_1,A_2$ of Definition~\ref{def:physical}, the determinant with scattering function $c_*C/(a_*A)$ and the dipoles in~\eqref{eq:dipoles}. These choices give the exact rows of Table~\ref{tab:monopoleperiods}, with the integral shifts of the real periods already included. In type $D_3$ we undo the change of marking by the inverse reflections.

By~\cite[Theorem~1.1, Sections~6.5 and~9.1--9.2]{Cao}, every smooth $\operatorname{ALG}^*$ gravitational instanton of index $4-n$ is, up to homothety and hyperk\"ahler rotation, isometric to a Hitchin moduli space of type $D_n$ with these normalized parameters. For $D_0$ the choice $b=1/2$ realizes the prescribed positive coefficients. In the remaining types~\eqref{eq:inverseleading} and the formulas for the points give precisely the filtered Hitchin parameters in~\cite[Table~2, (6.68)--(6.70)]{Cao}. Pullback by $\cN$ now gives the required monopole metric by Theorem~\ref{thm:global}.
\end{proof}

\subsection{An example with three coincident projections}
\begin{proposition}\label{prop:four-cycle}
In type $D_3$ the scattering map has a fiber of type $I_4$ for $y=z=d=J_*/2$, $B_*=-J_*^2/4$, $(Y_0,X_{\mathrm c},Y_1)=(1/4,1/4,1/4)$ and $K_{\mathrm{ang}}=0$. In the model with positive modifications of Lemma~\ref{lem:positive}, the flags give four families of stable objects, each parametrized after completion by a projective line. Their incidence graph is a cycle of length four. For the metric $g_M/(2\pi)$ each component has area $\pi^2$.
\end{proposition}
\begin{proof}
For these parameters $m=c_0=c_1=u=0$, with lifts $(\theta_z,\theta_y,\theta_d)=(-1/4,0,1/2)$. Writing $T_{\mathrm{loc}}=x-J_*/2$, we obtain the equation $(\zeta-1)T_{\mathrm{loc}}(T_{\mathrm{loc}}-J_*\zeta)=0$ in the original coordinates. Here $W=J_*T_{\mathrm{loc}}\zeta$ contracts the component $T_{\mathrm{loc}}=0$ to one point. In the model of Lemma~\ref{lem:positive} the equation becomes
\[
 (W-T_{\mathrm{loc}}^2)(W-J_* T_{\mathrm{loc}})=0.
\]
Write $\Sigma_H,\Sigma_L$ for the two components in that order and $N_0,N_1$ for their transverse intersections at $T_{\mathrm{loc}}=0,J_*$, respectively. On the reference section $\chi=-3\pi/4$ the ordered angles are $(\tilde\theta_z,\tilde\theta_y,\tilde\theta_d)=(1/8,3/8,7/8)$. After tensoring, the limiting angular holonomies of the two summands at $\chi=0$ have normalized arguments $0$ and $3/4$ modulo $\Z$. Passing to the reference section adds $3/4$ and $3/8$, respectively, so we may take the growth exponents to be $(-3/4,-1/8)$. Formula~\eqref{eq:degree-positive} then gives $\deg E=-1$.

Let $(d_H,d_L)$ be the degrees on $\Sigma_H,\Sigma_L$ of the line bundle on the partial normalization, and $g$ the number of nodes still glued. Euler characteristics give $d_H+d_L=g-1$. The two saturated invariant line subbundles have degrees $d_H-g,d_L-g$, since a section supported on one component must vanish at every remaining gluing point. They are the only candidates for destabilization. Their degrees in~\eqref{eq:degree-positive} are
\[
 d_H-g-\tfrac14+s_H,\qquad d_L-g-\tfrac38+s_L ,
\]
where $s_H,s_L$ are the sums of the weights $(7/8,5/8,1/8)$ at the respective steps of their intersection flags. If $N_0$ is glued, the quotient is $\C[T_{\mathrm{loc}}]/(T_{\mathrm{loc}}^3)$, and the two subbundles give ideals $(T_{\mathrm{loc}})$ and $(T_{\mathrm{loc}}^2)$ by their lengths. Substituting $(s_H,s_L)=(3/2,7/8)$ in the stability inequalities leaves only $(d_H,d_L)=(0,1)$ with a gluing ratio in $\C^*$ when both nodes are glued, and no stable object when only $N_0$ is glued.

If $N_0$ is separated, write $f_H,f_L$ for the two local generators on $\Sigma_H,\Sigma_L$, and set $e=T_{\mathrm{loc}} f_H$. The quotient has basis $e,f_H,f_L$ with multiplication by $T_{\mathrm{loc}}$ sending $f_H$ to $e$ and annihilating $e$ and $f_L$. The two possible families of flags are
\[
 \begin{aligned}
 \mathsf U(c)&=(\langle e\rangle,\langle e,f_H+c f_L\rangle),\\
 \mathsf V(c)&=(\langle e+c f_L\rangle,\langle e,f_L\rangle),
 \end{aligned}
 \qquad c\in\PP^1,\qquad \mathsf U(\infty)=\mathsf V(0).
\]
The two subspaces to intersect with the flags are $\langle e,f_H\rangle$ and $\langle f_L\rangle$. For $g=1$ normalize the gluing at $N_1$ to $1$. The weighted sums and the allowed degree $d_H$, with $d_L=-d_H$, are as follows.
\[
\begin{array}{c|cc|c}
 \text{flag}&8s_H&8s_L&d_H\\ \hline
 \mathsf U(0)&12&1&-1\\
 \mathsf U(c),\ c\in\C^*&8&1&-1,0\\
 \mathsf U(\infty)=\mathsf V(0)&8&5&0\\
 \mathsf V(c),\ c\in\C^*&6&5&0\\
 \mathsf V(\infty)&6&7&0
\end{array}
\]
For $g=0$ the relation $d_H+d_L=-1$ and the same weighted sums leave only $(d_H,d_L)=(-1,0)$ with $\mathsf U(c)$ for $c\in\C^*$. The two scalar automorphisms on the normalization identify all these flags, giving a single point.

To check the closures, keep the gluing at $N_1$ equal to $1$ and write the other relation as $\ell(0)=\lambda_{\mathrm{gl}} k(0)$ for sections $(k,\ell)$ on $\Sigma_H,\Sigma_L$ of degrees $(0,1)$. As $\lambda_{\mathrm{gl}}\to0$, the new generators at $N_0$ are $f_H=(1,\lambda_{\mathrm{gl}})$ and $f_L=(0,T_{\mathrm{loc}})$. In the quotient,
\[
 T_{\mathrm{loc}}f_L=0,\qquad T_{\mathrm{loc}}^2 f_H=-\lambda_{\mathrm{gl}} J_* f_L .
\]
The cyclic flag therefore tends to $\mathsf V(\infty)$ in multidegree $(0,0)$. At the other end, as $\lambda_{\mathrm{gl}}^{-1}\to0$, we use $f_H=(T_{\mathrm{loc}},0)$ and $f_L=(\lambda_{\mathrm{gl}}^{-1},1)$. The relations $T_{\mathrm{loc}}^2f_H=0$ and $J_*T_{\mathrm{loc}} f_L=\lambda_{\mathrm{gl}}^{-1}(J_*-T_{\mathrm{loc}})f_H$ show that the flag tends to $\mathsf U(0)$ in multidegree $(-1,1)$. For $\mathsf U(c)$ with $c\in\C^*$, rescaling the $\Sigma_L$ coordinate by $c^{-1}$ changes the flag to $\mathsf U(1)$ and the gluing relation at $N_1$ to $\ell(N_1)=c^{-1}k(N_1)$. In multidegree $(0,0)$ the limit as $c\to0$ imposes $k(N_1)=0$. In multidegree $(-1,1)$ the limit as $c\to\infty$ imposes $\ell(N_1)=0$. Both yield the unique object with both nodes separated. These are flat families, as the moving gluing condition is a surjective linear form on the two fibers even at its limiting value. The four completed parameter lines therefore form the indicated cycle.

By Theorem~\ref{thm:global} this is the type $I_4$ fiber of~\cite[Section~6.8.1]{Cao}, so the four intersections are transverse. The normalized real periods of the components are $Y_0,X_{\mathrm c},Y_1,1-X_{\mathrm c}-Y_0-Y_1$ by~\cite[Section~6.8.2]{Cao}. Each equals $1/4$, hence each area is $4\pi^2/4=\pi^2$.
\end{proof}

\appendix
\section{Adapted solutions and the Hitchin metric}\label{sec:appendix}

To prove Lemma~\ref{lem:family-target} we use the weighted estimates, Fredholm theory and analytic existence theorem of Biquard and Boalch~\cite{BB} for diagonal local models. When $c_i=0$, the distinct weights allow us to treat both zero and nonzero nilpotent residues as perturbations of the same model. We check the local metric construction, recovery of the flag and estimates for unitary gauges in this case. Ramified poles require an equivariant double cover. In $D_0$ stability on the sphere $w=h^2$ can fail at $B=\pm2$, so we establish weighted regularity using an auxiliary cover of genus one.

\subsection{Stability and the polar models}
In $D_0,D_1$ the pole of $\lambda^2$ at infinity has odd order, ruling out a meromorphic eigenvalue. In $D_2,D_3$ the associated graded of a strictly semistable pair would be a sum of two invariant line bundles of parabolic degree zero. In $D_2$ the summand with the first eigenvalue at zero would have $m_0=\pm m_\infty$, with $\alpha^H_0+\alpha^H_\infty$ integral for the plus sign or $\alpha^H_0-\alpha^H_\infty$ integral for the minus sign. By~\eqref{eq:D2} either choice contradicts~\eqref{eq:excluded}. In $D_3$ consider the summand with the first eigenvalue at infinity and let $S\subset\{0,1\}$ consist of the tame points where it has the second label. The residue theorem and integrality of its degree require
\[
 m-c_0-c_1+2\sum_{i\in S}c_i=0,\qquad
 X_{\mathrm c}+\sum_{i\in S}Y_i\in\Z .
\]
For $S=\varnothing,\{0\},\{1\},\{0,1\}$ the first left-hand side divided by $\beta$ takes the values $z-d,y-d,J_*-y-d,J_*-z-d$, respectively. In each case the two conditions contradict~\eqref{eq:excluded}.

We work on the original sphere in $D_2,D_3$ and with invariant fields and gauges on the sphere $\zeta=h^2$ in $D_0,D_1$. The deck involution exchanges the two eigenline bundles at both poles in $D_0$ and at infinity in $D_1$. Write $\tau=h$ at zero and $\tau=1/h$ at infinity. Where the involution exchanges generators $e_+,e_-$ of weight $1/2$, the invariant generators
\[
 e_++e_-,\qquad \tau(e_+-e_-)
\]
have weights $1/4,3/4$ downstairs. Their exterior product is $-2\tau e_+\wedge e_-$. Rescaling $e_+$ and $e_-$ by a square root of an even, nowhere-vanishing holomorphic function, we arrange that $e_+\wedge e_-$ equals $\tau$ times a parallel frame of norm $1$ for the parabolic determinant. At zero in $D_1$ the pullback has a pole of order three and both weights double. The degrees of the extensions upstairs are therefore $-4+2=-2$ in $D_0$ and $-4+1=-3$ in $D_1$, canceling the respective weight sums. For fixed polar data we may use a single smooth bundle with fixed determinant and deck action. Since $\SU(2)$ is connected and simply connected, determinant-preserving unitary identifications near the poles extend over the compact complement downstairs, and we pull back these identifications.

At poles with distinct polar eigenvalues we reduce the weights to $[0,1)$ by integer shifts of the eigenline generators, undoing the shifts on the labeled eigenline bundles to recover the chosen extension. At $h=0$ in $D_1$ we keep the pullback action, so multiplication by $h^j$ changes the deck character by $(-1)^j$.

For a reduced weight $\alpha$ and residue $\lambda_{\Phi}$ of $\Phi=i\spH$, the flat model of~\cite[(1.9)--(1.11)]{BB} has exponent $\mu_{\mathrm{fl}}$ and weight $b_{\mathrm{fl}}$ satisfying $\mu_{\mathrm{fl}}=b_{\mathrm{fl}}+2\lambda_{\Phi}$, $\Rea\mu_{\mathrm{fl}}\equiv\alpha\bmod\Z$, $0\le b_{\mathrm{fl}}<1$. In the flat model frame of~\cite[(1.6)]{BB} the unitary angular coefficient is $i\Rea\mu_{\mathrm{fl}}$. Multiplying the frame by $e^{-iN\arg \upsilon}$, where $\upsilon$ is the local coordinate and $N=\Rea\mu_{\mathrm{fl}}-\alpha\in\Z$, gives the coefficient $i\alpha$. At $h=0$ in $D_1$ the character in the frame of~\cite[(1.6)]{BB} is therefore $(-1)^N$ times the character $(-1)^j$ in the model frame for the reduced weight.

In $D_3$ we multiply $\Phi$ by a single scalar of modulus $1$ chosen so that the two eigenvalues of the residue of the resulting field have distinct imaginary parts at every tame pole with $c_i\ne0$. This rotation preserves the equations and norms, ensures distinct flat exponents even for equal weights and can be reversed afterwards. At $c_i=0$ the distinct weights already separate the exponents, and we use the diagonal model with zero Higgs residue.

\subsection{Weighted spaces}
We use the domains of~\cite[Sections~2--3]{BB} with a smooth background metric on the curve, flat in the chosen coordinates near the poles and invariant under the involution when a cover is used. Write $\varrho=|\upsilon|$ and let $\nabla^0$ be the unitary model derivative. Let $k$ be the pole order of the diagonal Higgs model at a wild pole and set $k=1$ at every tame point, even for $c_i=0$. Locally we use
\[
 L^p_\sigma=\{f:\varrho^{-\sigma-2/p}f\in L^p\},\qquad
 W_j=\{f:\varrho^{-\kappa(j-l)}(\nabla^0)^l f\in L^2_{-2+\epsilon},\ 0\le l\le j\},
\]
where $\epsilon>0$ is small, $\kappa=1$ on diagonal entries and $\kappa=k$ off the diagonal. We use the usual Sobolev spaces elsewhere. The equations take values in $W_0$ and the variations of $(\wh\nabla,\Psi)$ belong to $W_1$. By the Hardy and trace estimates in~\cite[(3.3)--(3.4)]{BB}, the full gauge domain consists of $W_2$ with independent constant diagonal values cut off near the poles. The unitary gauge group consists of determinant-one unitary transformations in this domain, with the required equivariance. Its Lie algebra is the corresponding trace-free skew-Hermitian subspace. Where the involution exchanges the eigenline bundles it negates the trace-free diagonal generator, so the Lie algebra has no constant term there.

On an annulus $\varrho\asymp \varrho_0$ the derivatives of order $l$ of a $W_2$ remainder have $L^2$ norm bounded by $C\varrho_0^{1+\epsilon-l}$ for $0\le l\le2$. After rescaling, Sobolev embedding bounds the remainder pointwise by $C\varrho^\epsilon$. Complex gauges and their inverses are therefore bounded and preserve the growth filtration. The embeddings and product estimates of~\cite[Lemmas~2.1, 3.1 and~3.5]{BB} imply $W_1\subset L^2$, $W_1\cdot W_1\subset W_0$ and smoothness of the equation maps and gauge actions, including the complex gauge action on Dolbeault pairs.

For the off-diagonal part of the gauge Laplacian at a tame pole, the squares of the indicial roots are
\[
 (j+2\alpha^H_i-1)^2+16|c_i|^2,\qquad j\in\Z .
\]
The angular derivative contributes the shifted frequency, with integer changes of the weights absorbed into $j$. In the cylindrical metric the radial and angular commutators with $\Psi$ contribute the squares of $4\Ima c_i$ and $4\Rea c_i$, respectively, before rotation of $\Phi$. The sum is rotation invariant. We choose $\epsilon<1$ below all positive indicial roots. When $c_i=0$ this requires $\epsilon<\min(2\alpha^H_i,1-2\alpha^H_i)$, possible since $0<\alpha^H_i<1/2$.

\subsection{Filtered Higgs bundles and weighted solutions}
Our filtered Higgs bundles are good in the sense of Mochizuki, since the irregular parts split after the specified pullbacks and the remaining singularities are logarithmic. The parabolic degree is zero, so by~\cite[Proposition~2.22 and Theorem~4.1]{Wild} every stable pair has a unique adapted harmonic metric with the prescribed determinant, and the prolongation of any adapted solution is polystable. To compare this correspondence with the weighted quotient we first construct reference metrics.

In holomorphic eigenframes near the wild poles and the tame poles with distinct residue eigenvalues, the diagonal metric with the prescribed powers of $\varrho$ solves the equations since the connection is flat and the Higgs field diagonal. At a tame pole with $c_i=0$ we use a holomorphic frame adapted to the flag. Passing to the associated unitary frame, we write the Higgs field relative to $\dd\upsilon/\upsilon$. The entry into the flag is $O(\varrho^{1-2\alpha^H_i})$, while the reverse entry is $O(\varrho^{2\alpha^H_i})$ because the corresponding one-form was regular in the holomorphic frame. The diagonal entries are $O(\varrho)$, and these bounds persist under differentiation in $\log\varrho$ and $\arg\upsilon$. A term of order $\varrho^{\sigma_*}$ in these units contributes at most a constant times
\[
 \int_0^{\varrho_0}\varrho^{2(\sigma_*-\epsilon)-1}\,\dd \varrho
\]
to the squared $W_1$ norm. By the choice of $\epsilon$, both a nonzero nilpotent residue and the zero residue are allowed in the same affine space about the diagonal model.

Under the dilation $\upsilon=\varrho_0\upsilon'$ and the constant diagonal rescaling identifying the model metrics, the perturbation on the unit disk has $W_1$ norm $O(\varrho_0^{\min(2\alpha^H_i,1-2\alpha^H_i)})$. At the model, the derivative of the real moment map in a self-adjoint gauge variable vanishing on the outer boundary is, up to sign, the Dirichlet Laplacian. Its inverse allowing diagonal limits at the puncture is bounded by~\cite[Lemma~4.4]{BB}. For small $\varrho_0$ the implicit function theorem therefore yields a positive definite Hermitian gauge transformation in the weighted domain solving the real equation. Cutting off its logarithm on an interior annulus, where it is smooth, we obtain a metric solving the equations on a smaller disk and having bounded contracted curvature after smooth extension over the compact complement.

Conversely, for a weighted solution we apply~\cite[Lemma~7.1]{BB} to its $\dbar$-operator. In the unitary model frame the normalizing gauge, after a constant diagonal adjustment, is $1+O(\varrho^{\epsilon'})$, with off-diagonal entries $O(\varrho^{k-1+\epsilon'})$ for some $0<\epsilon'<\epsilon$. Its commutator with the polar field is $O(\varrho^{-1+\epsilon'})$. In the resulting holomorphic frame with weights $a_1,a_2\in[0,1)$, let $\Theta_{jl}\dd\upsilon$ be the $(j,l)$ entry of the Higgs field after subtraction of the diagonal model. Then $\varrho^{a_j-a_l}\Theta_{jl}\in L^2_{-1+\epsilon''}$ for $0<\epsilon''<\epsilon'$. The Laurent expansion permits at most a simple pole, and then only if $a_j>a_l$.

At a tame point this allows a strictly weight-increasing term in the residue in addition to the graded action. When $c_i=0$, the two distinct parabolic weights distinguish the flag line by its growth order even if the residue matrix vanishes. For distinct graded eigenvalues a triangular residue is diagonalized by a flag-preserving basis change. At a wild pole, holomorphic diagonalization of $\upsilon^k\spH/\dd \upsilon$ removes any such off-diagonal term without changing the labeled polar parts. The off-diagonal change is $O(\upsilon^{k-1})$, so the correction to the eigenvalues is regular. The growth filtration recovers the extension, with the original integer shifts restored. On the double cover it is preserved by the involution, so taking invariants gives the required extension downstairs.

The comparison of analytic and parabolic degrees in~\cite[Lemma~7.5]{BB} uses the extension of invariant subbundles and their induced parabolic weights. At~$c_i=0$ the additional residue term lies in~$W_1$ in the unitary frame. For each invariant subbundle the analytic degree can be computed using only the unitary connection and the orthogonal projection onto the subbundle~\cite[Section~6]{BB}. Thus the strictly weight-increasing residue term leaves the degree comparison unchanged. Hence filtered stability implies analytic stability and conversely.

On a curve where the wild polar parts split, our reference metric has bounded contracted curvature as required in~\cite[Section~9]{BB}. We can therefore apply the analytic Dolbeault correspondence of~\cite[Theorem~6.1]{BB} to obtain a solution in the weighted complex gauge orbit of each stable pair of parabolic degree zero on that curve. The logarithm of the ratio of determinant metrics is bounded and harmonic, so a constant rescaling fixes the determinant. Uniqueness of the adapted metric proves weighted regularity directly in $D_2,D_3$.

In $D_1$ the quadratic extension defined by the eigenvalues is unramified over zero since $p\ne0$ in~\eqref{eq:D1}, whereas $\C(h)/\C(\zeta)$ ramifies there. The eigenvalue remains quadratic on the cover for every $u$, so the pullback is stable even without equivariance. For an invariant reference metric the Hermitian gauge transformation relating it to the solution is invariant by uniqueness. At infinity the two invariant generators descend with the prescribed parabolic weights.

In $D_0$ the expression $w+w^{-1}-B$ becomes $(h\mp h^{-1})^2$ on $w=h^2$ at $B=\pm2$, so irreducibility downstairs no longer implies stability on this cover. For each $B$ take an auxiliary double cover branched at the poles and at two additional points where the eigenvalues are distinct. It has genus one and defines a quadratic extension different from the eigenvalue extension, which is unramified at the extra points. The pulled-back filtered pair is therefore stable.

On the auxiliary cover we take the same eigenline extensions of weight $1/2$ at the poles and the usual pullback elsewhere. The determinant still has degree $-2$. The adapted solution downstairs pulls back smoothly off the poles, even at the extra branch points, since Hitchin's equations are identities of forms preserved by holomorphic pullback. To check adaptedness at either pole, express $e_\pm$ in the invariant generators above with coefficients $1/2$ and $\pm1/(2\tau)$. For $\varrho=|\tau|$ their norms are $O(\varrho^{1/2-\delta'})$ for every $\delta'>0$, while $\|e_+\wedge e_-\|=\varrho$. The smaller singular value is therefore at least $c_{\delta'}\varrho^{1/2+\delta'}$, as required.

By uniqueness, the weighted solution on the auxiliary cover has precisely this pullback metric. Over each polar disk both covers have the form $q=\tau^2$, so they are locally isomorphic with their involutions, eigenline extensions and diagonal reference metrics. The Hermitian gauge transformation relating the reference metric to the pullback on $w=h^2$ thus has the same weighted regularity near both poles. It is smooth elsewhere and invariant since both metrics are invariant.

\subsection{The gauge Laplacian and the Coulomb slice}
At a solution $\mathcal A=(\wh\nabla,\Psi)$, let
\[
 D_{\mathcal A}f=(\wh\nabla f,[\Psi,f]),\qquad
 \mathcal L_{\mathcal A}=D_{\mathcal A}^*D_{\mathcal A}
\]
be the infinitesimal unitary action and its Laplacian. First include the scalar summand and all diagonal cutoff constants on the unramified model, before imposing equivariance. By~\cite[Lemma~5.1]{BB}, $\mathcal L_{\mathcal A}$ on this full domain with values in $W_0$ is Fredholm of index zero. Every element of the domain is bounded and therefore lies in the dual $L^2_{-\epsilon}$ of $W_0$ under the unweighted integral pairing. For two elements $f,g$ of the domain,
\[
 \langle\mathcal L_{\mathcal A}f,g\rangle
   =\langle D_{\mathcal A}f,D_{\mathcal A}g\rangle .
\]
This follows by integration by parts with logarithmic cutoffs whose Dirichlet energies tend to zero at each pole, since $D_{\mathcal A}f,D_{\mathcal A}g$ are square integrable.

The pairing embeds the kernel into the annihilator of the range. Since the index is zero this is an isomorphism, compatible with the trace decomposition and deck action. A nonzero invariant trace-free kernel element would be parallel and commute with the Higgs field. Its eigenspaces would extend by the growth filtration and split the filtered pair downstairs, contradicting stability. Every invariant trace-free right-hand side therefore annihilates the full kernel by orthogonality. Solving on the full domain, averaging over the deck group and removing the trace yields the inverse on the invariant trace-free subspace, even if the trace-free kernel on the full cover in $D_0$ is nontrivial. The inverse is bounded and depends smoothly on the solution by openness of invertibility.

With the signs and order of the moment map components chosen as in the hyperk\"ahler quotient, the linearized equations are $D_{\mathcal A}^*S^*$ for $S\in\{I,J,K\}$, by integration by parts as in~\cite[Section~5]{BB}. Gauge equivariance at a solution gives $D_{\mathcal A}^*S D_{\mathcal A}=0$. Together with the quaternion relations this yields a right inverse for the linearized equations and Coulomb condition
\[
 (f_S)_{S\in\{1,I,J,K\}}\longmapsto
 \sum_{S\in\{1,I,J,K\}} S D_{\mathcal A}\mathcal L_{\mathcal A}^{-1}f_S .
\]
The kernel injects into the first cohomology of the full deformation complex, since a horizontal exact form has zero norm by integration by parts. It is finite dimensional by~\cite[Lemma~5.2]{BB}. The Coulomb slice is smooth by the implicit function theorem, and the stabilizer is central by stability downstairs.

\subsection{The quotient topology and smooth dependence}\label{app:quotient}

Let $\mathcal A_{\mathrm m}$ be a smooth reference pair equal to the diagonal model on the polar disks and invariant in $D_0,D_1$, with infinitesimal gauge action $D_{\mathrm m}$. Suppose that $a_j,\widetilde a_j$ converge in $W_1$ and that unitary transformations $g_j$ of class $W^{2,2}_{\mathrm{loc}}$ on the punctured curve intertwine $\mathcal A_{\mathrm m}+a_j$ and $\mathcal A_{\mathrm m}+\widetilde a_j$. In the identity $D_{\mathrm m}g_j=g_j\widetilde a_j-a_j g_j$ the right-hand side is bounded in $L^4_{-1+\epsilon/2}$ by unitarity and weighted Sobolev embedding.

Locally $D_{\mathrm m}g=(\nabla^0g,[\Psi_{\mathrm m},g])$ with $\Psi_{\mathrm m}$ the model field. For a one-form $\Upsilon$ define $(\mathcal K\Upsilon)_{\mu\nu}=[(\Psi_{\mathrm m})_\mu,\Upsilon_\nu]$. Near a pole the $W_1$ norm of $\Upsilon$ is equivalent to the sum of the $W_0$ norms of $\varrho^{-1}\Upsilon$, $\nabla^0\Upsilon$ and $\mathcal K\Upsilon$, by separation of the leading eigenvalues at wild poles. Multiplying the intertwining identity by $\varrho^{-1}$, differentiating it and taking its commutator with $\Psi_{\mathrm m}$ now bound $D_{\mathrm m}g_j$ in $W_1$, since
\[
 L^4_{-1+\epsilon/2}\cdot L^4_{-1+\epsilon/2}\subset W_0 .
\]

These bounds control the full gauge norm. For the diagonal entries the weighted trace estimate gives constant limits from the $L^4_{-1+\epsilon/2}$ bound on the derivative. Subtract these limits and apply the Hardy estimate with $\varrho^{-1}\nabla^0 g_j$ in $W_0$. For the off-diagonal entries at a wild pole the model commutator controls $\varrho^{-k}(g_j)_{\mathrm{off}}$. In particular $\varrho^{-k}[\Psi_{\mathrm{m}},g_j]\in W_0$ controls $\varrho^{-2k}(g_j)_{\mathrm{off}}$ in $W_0$. At a tame pole the commutator controls $\varrho^{-1}(g_j)_{\mathrm{off}}$ when the graded residues are distinct. If $c_i=0$, the off-diagonal angular covariant derivative has a spectral gap since $2\alpha^H_i-1\notin\Z$. Integrating the circle estimate with the radial weight bounds $\varrho^{-2}(g_j)_{\mathrm{off}}$ in $W_0$ by the $W_0$ norm of $\varrho^{-1}\nabla^0 g_j$. In particular, every smooth unitary intertwiner of two configurations in this affine space lies in the full weighted domain. It belongs to the gauge group if it preserves the determinant and respects the prescribed deck action.

Interior compactness, boundedness of the diagonal limits and the uniform $O(\varrho^\epsilon)$ bound on the remainders yield a uniformly convergent subsequence. The intertwining identity then implies convergence of $D_{\mathrm{m}}g_j$ first in $L^4_{-1+\epsilon/2}$, then in $W_1$ by the product estimates just proved. The gauge estimates applied to differences give convergence in the full gauge norm. The argument respects the determinant and the deck action. A unitary isomorphism between solutions with the same determinant has constant determinant, so we can always normalize it by a constant scalar of modulus $1$.

In $D_1$ we fix the character of the deck involution on each eigenline over $h=0$. If a unitary gauge transformation $g$ relates two invariant solutions upstairs, stability on the cover implies that the transform of $g$ under the involution differs from $g$ by a scalar. At $h=0$ the limiting gauge and the deck action are both diagonal on the two distinct leading eigenlines, so this scalar equals $1$. Thus $g$ is invariant and the invariant quotient injects into the quotient upstairs. In $D_0$ we use properness for the invariant group directly.

Properness and the central stabilizer make the slices quotient charts in all four cases. Away from the poles the equations and the Coulomb condition form an elliptic first-order system. Interior elliptic estimates and bootstrapping give smooth dependence of the representatives in every local $C^k$ norm. The operator $1-D_{\mathcal A}\mathcal L_{\mathcal A}^{-1} D_{\mathcal A}^*$ on infinitesimal solutions is the smooth horizontal projection. The horizontal kernel is preserved by $I,J,K$, and the constant two-forms descend as closed forms by the moment map identity. The resulting hyperk\"ahler structure is~\eqref{eq:hmetric}, with $I$ induced by the Dolbeault pair $(\dbar_{\wh\nabla},\Phi)$. For $D_0,D_1$ the integral on the cover is divided by two, by conformal invariance of the pairing on one-forms.

In a holomorphic family the local eigenframes at poles with distinct leading eigenvalues can be chosen holomorphically in the parameters. At a tame pole with $c_i=0$, holomorphic frames adapted to the flag exist even where the residue matrix vanishes. The associated unitary frames depend smoothly on the parameters. For generators exchanged by the involution, the ratio of their exterior product to the central one in a determinant trivialization is an even holomorphic unit. Rescaling both by its inverse square root preserves equivariance. A determinant-preserving connection in the parameter directions extends the local identifications over the compact complement. In $D_0,D_1$ we average this connection over the involution, keeping the equivariant identifications on the polar disks. Since all parameter derivatives satisfy the same growth estimates there, the integrable pairs vary smoothly in the affine space with variations in $W_1$.

After applying a fixed weighted complex gauge taking the central pair to its solution, we act by $\exp(i f)\exp(g)$ for small trace-free skew-Hermitian $f,g$ in the gauge domain. The two infinitesimal actions are $I D_{\mathcal A} f$ and $D_{\mathcal A} g$. The derivative of the real moment map and Coulomb condition in these variables is diagonal with entries $\pm\mathcal L_{\mathcal A}$. By the implicit function theorem, the family admits smooth local representatives in the slice. For compactly supported integrable perturbations of a solution we start at the identity. In particular, the derivative of the perturbed pair differs from the horizontal representative by the action of a bounded infinitesimal complex gauge.

\subsection{Completeness in types \texorpdfstring{$D_1,D_2,D_3$}{D1, D2, D3}}\label{app:complete}

The horizontal projections define a connection on the principal bundle of solutions over $\cH$, with structure group the unitary gauge group modulo its center. For a unit-speed geodesic of finite length $T$, choose horizontal lifts on the compact intervals $[0,t_0]$ with $t_0<T$ and a common initial value. By uniqueness these lifts define a curve of solutions $\mathcal A(t)=\mathcal A(0)+a(t)$ on $[0,T)$. In $D_1$, averaging test sections over the deck group ensures horizontality in all gauge directions. Since the determinant is fixed, $\dot a=\partial_t(\wh\nabla+\Psi)$ is a trace-free endomorphism-valued one-form. Let $\mathcal D_t$ be the differential induced by the flat connection $\wh\nabla+\Psi$ and $\mathfrak D_t=\mathcal D_t+\mathcal D_t^*$, with the unweighted formal adjoint. The linearized equations and the Coulomb condition give, as in~\cite[(5.9)--(5.10)]{BB},
\[
 \mathfrak D_t\dot a=0,\qquad
 \|\dot a\|_2^2=\begin{cases}2& D_1,\\1&D_2,D_3.\end{cases}
\]

To control the $W_1$ norm of the lift, we first show that every endomorphism-valued one-form $\Upsilon\in W_1$ satisfies
\begin{equation}\label{eq:interp}
 \|\Upsilon\|_{L^4_{-1+\epsilon/2}}^2\le C\|\Upsilon\|_2\|\Upsilon\|_{W_1}.
\end{equation}
On an annulus $U_{r_0}=\{r_0<\varrho<2r_0\}$ we apply the two-dimensional interpolation inequality to $|\Upsilon|$ and use Kato's inequality to obtain
\[
 \int_{U_{r_0}} \varrho^{2-2\epsilon}|\Upsilon|^4
 \le C\|\Upsilon\|_{L^2(U_{r_0})}^2\,r_0^{2-2\epsilon}
 \big(\|\nabla^0\Upsilon\|_{L^2(U_{r_0})}^2+r_0^{-2}\|\Upsilon\|_{L^2(U_{r_0})}^2\big).
\]
Summing over dyadic annuli and using the same interpolation on the compact complement proves~\eqref{eq:interp}.

For the operator at the initial solution we claim that there is a constant $C$ depending on this solution such that
\begin{equation}\label{eq:initial}
 \|\Upsilon\|_{W_1}\le C\big(\|\mathfrak D_0 \Upsilon\|_{W_0}+\|\Upsilon\|_2\big).
\end{equation}
For the local estimate at the reference pair we follow~\cite[Corollary~4.2]{BB}. Denote the reference operator by $\mathfrak D_{\mathrm m}$ and first take $\Upsilon$ compactly supported in a punctured disk. For the diagonal entries and all tame entries, use $\ell'=-\log \varrho$, $\vartheta=\arg \upsilon$ and the coframe $\dd \ell',\dd\vartheta$. In one matrix entry the model differential is the exterior derivative with connection form $u'\dd \ell'+(v'+i\alpha')\dd\vartheta$, where $u',v',\alpha'$ are real constants. On the $j$th Fourier mode multiply the scalar output by $-\varrho^2$ and take the coefficient of the two-form in $\dd \ell'\wedge\dd\vartheta$. In these coordinates the matrix of $\mathfrak D_{\mathrm m}$ is
\[
 \partial_{\ell'}+
 \begin{pmatrix}
  -u'&i(j+\alpha')-v'\\
  -i(j+\alpha')-v'&u'
 \end{pmatrix}.
\]
The norms $\|\Upsilon\|_{W_1}$ and $\|\mathfrak D_{\mathrm m}\Upsilon\|_{W_0}$ are equivalent to the cylindrical $H^1$ and $L^2$ norms with weight $e^{\epsilon \ell'}$, respectively. Conjugation by this weight shifts the two eigenvalues $\pm\sqrt{(u')^2+(v')^2+(j+\alpha')^2}$ by $-\epsilon$. The choice of $\epsilon$ keeps the shifted eigenvalues away from zero even for the diagonal mode $j=0$. Since they grow in absolute value like $|j|$ as $|j|\to\infty$, Fourier transformation in $\ell'$ bounds the weighted $H^1$ norm.

On an off-diagonal entry at a wild pole let $\psi_{\mathrm m}$ be the difference of the two diagonal real one-forms of $\Psi_{\mathrm m}$. For $\widetilde\Upsilon=\varrho^{1-\epsilon}\Upsilon$ on this entry, expanding the square gives
\[
 \|\mathfrak D_{\mathrm m} \widetilde\Upsilon\|_2^2
 =\|\nabla^0 \widetilde\Upsilon\|_2^2+\||\psi_{\mathrm m}|\widetilde\Upsilon\|_2^2
    +O\!\left(\int \varrho^{-k-1}|\widetilde\Upsilon|^2\right).
\]
The model unitary connection is flat. The exterior and interior multiplication identities cancel the first-order cross terms, leaving only first derivatives of $\psi_{\mathrm m}$ in the error. Since $|\psi_{\mathrm m}|\asymp \varrho^{-k}$ with $k\ge2$, the potential absorbs the remainder and the squared $L^2$ norm of $[\mathfrak D_{\mathrm m},\varrho^{1-\epsilon}]\Upsilon$, bounded by $C\|\varrho^{-1}\widetilde\Upsilon\|_2^2$, on a sufficiently small disk. This controls the wild part of the $W_1$ norm. Since $\varrho^{-1}\Upsilon\in W_0$, cutoffs at the puncture approximate $\Upsilon$ in $W_1$. A partition of unity and interior elliptic estimates give~\eqref{eq:initial} for the reference pair, with the $L^2$ term controlling all cutoff errors on fixed annuli.

The difference between the initial and reference operators is multiplication by a fixed $W_1$ coefficient. By H\"older's inequality and~\eqref{eq:interp}, $\|(\mathfrak D_0-\mathfrak D_{\mathrm m})\Upsilon\|_{W_0}$ is bounded by $C\|\Upsilon\|_2^{1/2}\|\Upsilon\|_{W_1}^{1/2}$, which can be absorbed in the estimate.

Since $\mathfrak D_0\dot a=(\mathfrak D_0-\mathfrak D_t)\dot a$ is bilinear in $a,\dot a$ and $\|a(t)\|_2\le\sqrt{2}\,T$, the two estimates give
\[
 \|\dot a\|_{W_1}\le C_T\big(1+\|a\|_{W_1}^{1/2}\|\dot a\|_{W_1}^{1/2}\big)
 \le \tfrac12\|\dot a\|_{W_1}+C'_T(1+\|a\|_{W_1}).
\]
By Gronwall's inequality, $a$ and hence $\dot a$ remain bounded in $W_1$ up to time $T$. The lift converges in $W_1$ to a solution with the same determinant and symmetry. Its polar data follow from the local analysis above, and stability rules out a reducible limit. In a smooth quotient chart at the limit, unit speed bounds the coordinate velocity and the geodesic equation bounds the acceleration. The velocity therefore has a limit and the geodesic extends. This proves Lemma~\ref{lem:family-target}.

\end{document}